\documentclass[11pt]{article}
\usepackage[hmargin=0.85in, vmargin=0.9in, a4paper]{geometry}
\usepackage{amsmath,amssymb,amsthm,mathtools}
\usepackage{xcolor}
\usepackage{hyperref}
\usepackage[capitalise]{cleveref}
\usepackage{enumerate}

\hypersetup{colorlinks=true,linkcolor=blue,citecolor=red,urlcolor=blue}
\newcommand{\sharedthm}[2]{\newtheorem{#1}[theorem]{#2}\AddToHook{env/#1/begin}{\crefalias{theorem}{#1}}}
\newtheorem{theorem}{Theorem}[section]
\sharedthm{proposition}{Proposition}
\sharedthm{corollary}{Corollary}
\sharedthm{lemma}{Lemma}
\theoremstyle{definition}
\newtheorem{assumption}{Assumption}
\sharedthm{definition}{Definition}
\sharedthm{example}{Example}
\theoremstyle{remark}
\sharedthm{remark}{Remark}

\crefname{assumption}{Assumption}{Assumptions}

\newcommand{\R}{\mathbb{R}}
\newcommand{\E}{\mathbb{E}}
\newcommand{\Prob}{\mathbb{P}}
\newcommand{\F}{\mathcal{F}}
\newcommand{\M}{\mathcal{M}}
\newcommand{\Cc}{\mathcal{C}}
\newcommand{\Lw}{\mathcal{L}}
\newcommand{\Zn}{\mathcal{Z}}
\newcommand{\Rr}{\mathcal{R}}
\newcommand{\Jb}{\mathbf{J}}
\newcommand{\Lop}{\mathcal{A}}
\DeclareMathOperator{\tr}{tr}

\title{\textbf{Stochastic differential equations with coupled boundary conditions: solution paths, conditioned laws and their simulation}}
\author{
Hamza Ruzayqat\thanks{Corresponding author. Email: \mbox{hamza.ruzayqat@colorado.edu}}\\[2pt]
{\normalsize Department of Applied Mathematics}\\
{\normalsize University of Colorado Boulder}
\and
Elsiddig Awadelkarim\\[2pt]
{\normalsize CEMSE Division}\\
{\normalsize King Abdullah University of Science and Technology}
}
\date{}

\begin{document}
\maketitle

\begin{abstract}
We study how many solutions a stochastic differential equation has under a boundary condition that couples its initial and terminal values, such as periodicity. We construct the stochastic flow conditioned on the endpoints of one path and deduce a Rice formula for expected sums over all solutions, for multiplicative and degenerate noise. Under conditions of H\"ormander type, suitably weighted solutions recover on average the diffusion conditioned on the boundary condition. For elliptic equations on a torus, the expected number of periodic solutions is then comparable to a mean expansion factor of the flow. For volume-preserving flows in dimension at least two, under a condition on pairs of points, the number itself grows for typical noise at the exponential rate of the expansion factor. For elliptic equations we estimate these expectations by guided proposals with bounded likelihood ratios. We also count equilibria of an elastic line in a random potential.

\medskip
\noindent\textbf{MSC2020 subject classifications.} Primary 60H10, 37H10; secondary 60H07, 60J60, 60G60, 37C35, 37H15, 65C05.

\end{abstract}

\section{Introduction}\label{sec:intro}

Let $W$ be an $n$-dimensional Brownian motion on a complete probability space $(\Omega,\F,\Prob)$. In this article we consider the Stratonovich stochastic differential equation (SDE)
\begin{equation}\label{eq:sde}
dX_t=a(X_t)\,dt+\sigma(X_t)\circ dW_t,\qquad t\in[0,T],
\end{equation}
in $\R^d$, with smooth coefficients $a\colon\R^d\to\R^d$ and $\sigma\colon\R^d\to\R^{d\times n}$, a time horizon $T>0$ and the two-point boundary condition
\begin{equation}\label{eq:bc}
h(X_0,X_T)=0,
\end{equation}
where $h\colon\R^d\times\R^d\to\R^k$ is continuous and $1\le k\le d$. Since neither endpoint is given, the initial value of a solution depends upon the whole path of $W$. As a result the solution is not adapted, and the stochastic integral has to be understood in an anticipating sense.

The basic example is the periodic condition $X_0=X_T$, whose solutions start at the fixed points of the stochastic flow over the time $T$. For linear SDEs one obtains the periodic processes of Kwakernaak \cite{Kwakernaak1975}, for example periodic Ornstein-Uhlenbeck processes, which model closed contours in shape analysis \cite{HobolthJensen2000}. For nonlinear systems with weak noise, periodic points appear in trace formulas, which expand the trace of the transition operator around the periodic orbits of the noiseless system \cite{CvitanovicDettmannMainieriVattay1998}. Conditions at both ends also arise in second-order equations with Dirichlet data \cite{CapiettoPriola2009} and in optimality systems of control problems \cite{ZeitouniDembo1990}.

There are two natural ways to impose \eqref{eq:bc}. In the first one we solve the equation path by path. Let $\varphi_t(z)$ be the stochastic flow of \eqref{eq:sde}, i.e.~the solution at time $t$ that starts at $z$. For every root $z$ of the random shooting map $H(z)=h(z,\varphi_T(z))$, the path $\varphi_\cdot(z)$ satisfies the boundary condition, and we call it a \emph{solution path}. There may be none or many of them. In the second one we start \eqref{eq:sde} from a prior $X_0\sim\mu_0$ independent of $W$ and interpret \eqref{eq:bc} as conditioning on the event $\{h(X_0,X_T)=0\}$. Since this event has probability zero, we define the \emph{conditioned law} $Q$ as the limit as $\varepsilon\downarrow0$ of the law of the diffusion given $|h(X_0,X_T)|\le\varepsilon$, which is an explicit mixture of bridges with a normalizing constant $\Zn$. In this article we study both objects, the relation between them and their simulation.

Our main question is how many solution paths there are, and what can be said about them on average. For the periodic condition, the solution paths are the periodic orbits of the flow when the noise is repeated with period $T$. For a single map, the growth of the number of periodic points with the period is a classical subject, and this number can grow faster than any exponential \cite{Kaloshin2000}. For stochastic flows we are only aware of formal arguments on this number \cite{Ovchinnikov2016}. Our main theorems determine its growth for uniformly elliptic SDEs whose coefficients are $2\pi$-periodic in each coordinate. Then $\varphi_T$ induces a random diffeomorphism $\bar\varphi_T$ of the torus $\mathbb T^d=\R^d/2\pi\mathbb Z^d$, and we denote by $\mathrm{Fix}(\bar\varphi_T)$ the set of its fixed points. Let $J_T(x)$ be the Jacobian matrix of $\varphi_T$ at $x$. For a matrix $M$ with the singular values $s_1(M),\dots,s_d(M)$, let $e(M)\coloneqq\prod_{i=1}^d\max\{1,s_i(M)\}$, which is the largest factor by which $M$ expands volumes of some dimension, and let
\begin{equation}\label{eq:expansion}
\mathcal E_\omega(T)\coloneqq\frac1{(2\pi)^d}\int_{\mathbb T^d}e\big(J_T(x)\big)\,dx,\qquad\mathcal E(T)\coloneqq\E\left[\mathcal E_\omega(T)\right].
\end{equation}
We call $\mathcal E_\omega(T)$ the \emph{expansion factor} of the flow and $\mathcal E(T)$ its mean. Under a condition of H\"ormander type there is a constant $C\ge1$ with $C^{-1}\mathcal E(T)\le\E[\#\mathrm{Fix}(\bar\varphi_T)]\le C\,\mathcal E(T)$ for all $T\ge2$, and the limit $\chi\coloneqq\lim_{T\to\infty}\frac1T\log\E[\#\mathrm{Fix}(\bar\varphi_T)]$ exists and is at least the sum $\chi_+$ of the positive Lyapunov exponents of the flow (\Cref{thm:growth}). This mean could be dominated by rare paths of the noise. If the flow preserves volume and $d\ge2$, and under a condition on pairs of points, we prove that
\begin{equation*}
\frac1T\log\#\mathrm{Fix}(\bar\varphi_T)\longrightarrow\chi_{\mathrm{typ}}\coloneqq\lim_{T\to\infty}\frac1T\log\mathcal E_\omega(T)\qquad\text{in probability as}\ T\to\infty,
\end{equation*}
where $\chi_{\mathrm{typ}}$ is not random and $0<\chi_+\le\chi_{\mathrm{typ}}\le\chi$ (\Cref{thm:typical}). For typical noise, the number of periodic solutions thus grows exponentially at the rate of the expansion factor. These two theorems rely on the following results for the general problem \eqref{eq:sde}-\eqref{eq:bc}.
\begin{enumerate}[(i)]
\item We construct the law of the whole flow given that the path from $x$ ends in $y$ and prove its continuity in $(x,y)$, also for drifts of linear growth and degenerate noise (\Cref{lem:jacbridge}).
\item If $k=d$ and $\partial_yh$ is invertible on $\{h=0\}$, this continuity leads to a Rice formula. It expresses expected sums over all solution paths by the transition density $p_T$ of \eqref{eq:sde} and by the Jacobian matrix $\partial_zH$ of $H$, through the conditional expectation of $|\det\partial_zH|$ (\Cref{thm:main}).
\item Let $\mu_0$ have a continuous density $m$ with compact support, near which $\{h=0\}$ is bounded. Under a H\"ormander condition for the flow and its Jacobian matrix, the solution paths recover $Q$ on average if they carry the weights $m(z)/|\det\partial_zH(z)|$ (\Cref{thm:nonatomic}).
\end{enumerate}

As an application we consider the equilibria of an elastic line in a random potential. In the physics literature, a Rice formula is used to show that their mean number grows exponentially with the length of the line, at a rate given by a generalized Lyapunov exponent \cite{FyodorovLeDoussalRossoTexier2018}. We compute the rate for the stable equilibria, which was left open there, and obtain a sharper bound for the force above which a long line has no equilibrium (\Cref{prop:line}).

We also prove existence for multiplicative and possibly degenerate noise when the terminal value enters $h$ through a bounded map, under a solvability or a degree condition (\Cref{thm:exist}). Without the boundedness there may be no solution, and with it there may be many (\Cref{prop:sharp}). The solution is unique if the Jacobian matrix of $H$ has a bounded inverse (\Cref{thm:uniq}), which is a strong assumption for multiplicative noise. Under affine conditions, a large class of elliptic SDEs with periodic coefficients has at least three solution paths with positive probability, for every $T>0$ (\Cref{prop:nonunique}). The process $\varphi_\cdot(\zeta)$ is a solution for every random root $\zeta$ of $H$ by \cite[Theorem~3.3.1]{Nualart2006}, and no other solutions are controlled by $W$ in the sense of rough paths (\Cref{prop:controlled}). The Rice formula determines the law of the number of solution paths in an example (\Cref{cor:three}), describes several solution paths together (\Cref{cor:several}), and extends to separated conditions and to $k<d$ (\Cref{prop:coarea}).

Without a H\"ormander condition, the weighted solution paths recover at most $Q$, and the missing part, which we call the \emph{defect}, is the part of $Q$ on which the determinant vanishes (\Cref{prop:tube}). For constant coefficients the defect can be partial or total (\Cref{prop:const,ex:loops}). For Brownian motion with the periodic condition, for example, there is almost surely no solution path, whereas $Q$ is the law of a Brownian loop. We also show that $Q$ is the law of the solution of an adapted guided equation, whose drift depends on the initial value, and that for linear SDEs the law of the unique solution is the conditioned law under a flat prior (\Cref{prop:linear}). For the periodic condition on the torus, the expected sum of the weights $|\det(I_d-J_T)|^{-1}$ over the fixed points is the trace of the transition operator, up to the defect (\Cref{cor:trace}), and under the assumptions of \Cref{thm:typical} the sum itself converges to one as $T\to\infty$.

Finally, we estimate these quantities by guided proposals. For multiplicative noise, the weights of the usual Gaussian proposals can have infinite variance, even if the noise coefficient varies by ten percent only (\Cref{prop:infinite}), and so can those of the proposals with the drift $(y-X_t)/(T-t)$ and the noise coefficient of the equation (\Cref{prop:standard}). We construct proposals with bounded likelihood ratios, for which the bound also holds after a discretization on any time grid (\Cref{thm:guided,lem:kernels}). For additive and possibly degenerate noise, the bridges of a linear SDE serve as proposals (\Cref{prop:additive}). The resulting estimators of the expected number of solution paths, of $\Zn$ and of other expected sums over the solution paths have finite variance, and they use neither the transition density nor the roots of $H$ (\Cref{cor:estimator}). We compare them in numerical examples with a direct simulation of all solution paths and with other proposals (\Cref{tab:numerics}).

We next compare these results with the literature. Rice formulas express the expected number of zeros of a random field by the joint law of the field and its derivative \cite{AdlerTaylor2007,AzaisWschebor2009}. They hold at almost every level in great generality \cite{Zahle1984}. At a fixed level they are known, with and without weights, for non-Gaussian fields of class $C^1$, provided that the conditional law of the field given its value at one point depends continuously on this value; see \cite[Theorems~2.1 and~6.1]{ArmentanoAzaisLeon2023} and, for random maps that meet a given submanifold, \cite[Theorems~5 and~29]{Stecconi2022}. Our formula is of this type, and the main step for the flow of \eqref{eq:sde} is to prove this continuity. Conditional expectations of the derivative of a flow given the path of one point are studied in \cite{ElworthyYor1993,ElworthyLeJanLi2010}, whereas we condition on the endpoint of this path. For stationary random symplectic maps, the density of the fixed points is studied by means of a Rice formula in \cite[Section~4]{PelayoRezakhanlou2025}. For two-point problems there are older formulas of this kind. Goldsheid, Molchanov and Pastur \cite[Lemmas~1 and~3]{GoldsheidMolchanovPastur1977} write sums over the eigenvalues of a random Schr\"odinger operator on an interval, under separated boundary conditions, as integrals over the energy with a Dirac function, and combine them with the transition density of a Markov process.

Pathwise solutions of linear SDEs with affine boundary conditions were constructed by Ocone and Pardoux \cite{OconePardoux1989linear}. For nonlinear drifts and a constant diffusion matrix, Nualart and Pardoux \cite{NualartPardoux1991} proved existence and uniqueness under monotonicity conditions. In dimension one, Donati-Martin \cite{DonatiMartin1991} treated multiplicative noise with affine boundary conditions, and Alabert, Ferrante and Nualart \cite{AlabertFerranteNualart1995} treated conditions $X_0=\psi(X_T)$ with $\psi$ nonincreasing; see \cite[Section~3.3]{Nualart2006} for an account. For nonlinear SDEs in $\R^d$ with multiplicative noise we are aware of three results. Zeitouni and Dembo \cite{ZeitouniDembo1990} consider a general condition $h(X_0,X_T)=0$, define solutions through the generalized Stratonovich integral, as we do, and prove existence for the optimality systems of control problems. They note that existence is open in general, and their method gives no uniqueness in general. Garnier \cite{Garnier1995} proves existence and uniqueness for affine boundary conditions by invariant imbedding. Lejay and Marty \cite{LejayMarty2023} consider rough differential equations (RDEs) with bounded coefficients and the affine condition $h_0X_0+h_TX_T=c$ with $h_0+h_T$ invertible, which excludes the periodic condition. They prove existence for every time horizon by a degree argument, uniqueness for times that are short depending on the driving path, and that the number of solutions is finite for almost every $c$. For a second-order equation with Dirichlet data and multiplicative noise, Luo and Walsh \cite{LuoWalsh2002} show by examples that the problem may have no solution, exactly one or several.

The law of a unique solution has been studied mainly through the Markov field property, i.e.~the property that, for $0\le s<t\le T$, the solution on $[s,t]$ and the solution on $[0,T]\setminus(s,t)$ are conditionally independent given $(X_s,X_t)$. In dimension one, under the assumptions of Nualart and Pardoux, the solution is a Markov field if and only if the drift is affine \cite[Theorems~4.3 and~4.4]{NualartPardoux1991}, and there are similar results for nonlinear conditions and for multiplicative noise \cite{AlabertFerranteNualart1995,DonatiMartin1991}. These proofs rely on Kusuoka's change of variables formula on Wiener space \cite{Kusuoka1982}. For Hill's operator $-d^2/dx^2+q$ with a white noise potential $q$ of period one, Cambronero and McKean \cite{CambroneroMcKean1999} map $q$ to a periodic solution $p$ of the Riccati equation $q=\kappa+p'+p^2$ with $\int_0^1p\,dx\ge0$. On the event that $\kappa$ does not exceed the ground state eigenvalue, this change of variables transforms white noise into circular Brownian motion, i.e.~a Lebesgue mixture of Brownian bridges, up to an explicit Jacobian factor \cite[Sections~1.4 and~2]{CambroneroMcKean1999}. The description of periodic solutions by bridges and a Jacobian therefore goes back to their work, and we extend it to SDEs in $\R^d$ with multiplicative noise and general couplings.

On Wiener space, limits of laws conditioned on tubes are the surface measures of Airault and Malliavin \cite{AiraultMalliavin1988}. Diffusion bridges and the conditioning of a functional such as $X_T$ to a given law \cite{Baudoin2002} are classical, and mixtures of bridges are the reciprocal processes of Bernstein and Jamison \cite{LeonardRoellyZambrini2014}. In these works either the initial value is given, or the joint law of the endpoints or its marginals are prescribed. In our setting the constraint couples $X_0$ and $X_T$ path by path, and the endpoint law of the conditioned process is determined by $h$ and the prior. For the simulation of diffusions with a fixed endpoint $y$, proposals with the drift $(y-X_t)/(T-t)$ and the noise coefficient of the equation were studied by Delyon and Hu \cite{DelyonHu2006}, and in discrete time by Durham and Gallant \cite{DurhamGallant2002}. Guided proposals were introduced in \cite{SchauerVdMvZ2017}, and other methods are based on forward-reverse representations \cite{BayerSchoenmakers2014}, coupling \cite{BladtFinchSorensen2016} and exact rejection sampling \cite{BeskosPapaspiliopoulosRoberts2006,BlanchetJinLiu2026}. For bridges on the flat torus and on manifolds see \cite{JensenMallastoSommer2019,CorstanjeVdMeulenSchauerSommer2024}.

This article is structured as follows. In \Cref{sec:setting} we define solutions, flow solutions and the conditioned law, and \Cref{sec:exuniq} contains the results on existence and uniqueness. The solution paths, the conditioned law and the application are studied in \Cref{sec:law}, and \Cref{sec:sim} is devoted to the guided proposals and to numerical results.

\section{Problem setting}\label{sec:setting}
We fix the notation and define the solutions of the boundary value problem (BVP) \eqref{eq:sde}-\eqref{eq:bc} and the conditioned law.

\subsection{Notation}\label{sec:notation}
We denote by $B_\rho(x)$ the open ball of radius $\rho$ around $x\in\R^d$, with $B_\rho=B_\rho(0)$, by $|B_\rho|$ its Lebesgue measure, by $\|A\|$ the operator norm of a matrix $A$, and by $I_d$ the identity matrix. For vectors $u\in\R^p$ and $v\in\R^q$ we denote by $u\otimes v\coloneqq uv^{\top}$ the $p\times q$ matrix with entries $u_iv_j$, and by $\mu\otimes\nu$ the product of two measures $\mu$ and $\nu$. We write $\partial F$ for the Jacobian matrix of a map $F$ and $\partial_zF$ for the one with respect to the variables $z$, for instance $\partial_xh$ and $\partial_yh$. The Lie bracket of two $C^1$ vector fields $v$ and $w$ on $\R^d$ is $[v,w]\coloneqq(\partial w)v-(\partial v)w$. For $j\in\mathbb N\cup\{\infty\}$, $C^j_b(\R^p;\R^q)$ is the space of $C^j$ maps that are bounded together with their derivatives up to order $j$. We identify the torus $\mathbb T^d=\R^d/2\pi\mathbb Z^d$ with the cube $[0,2\pi)^d$. Let $\sigma_j$ be the $j$-th column of $\sigma$ and $\Sigma=\sigma\sigma^{\top}$. The It\^o drift of \eqref{eq:sde} is $b\coloneqq a+\frac12\sum_{j=1}^n(\partial\sigma_j)\sigma_j$, and its generator is $\Lop\phi\coloneqq\frac12\tr(\Sigma\nabla^2\phi)+b\cdot\nabla\phi$. Let $\Cc=C([0,T];\R^d)$ be equipped with the uniform norm, let $(X_t)_{t\in[0,T]}$ be the coordinate process on $\Cc$, and let $\F_t=\sigma(X_s,s\le t)$, so that $\F_T$ is the Borel $\sigma$-field of $\Cc$. We write a.s.\ for almost surely, a.e.\ for almost every, $\Rightarrow$ for weak convergence of probability measures on $\Cc$, and $\Lw(Y)$ for the law of $Y$. The constraint set is $\M=\{(x,y):h(x,y)=0\}$, with slices $\M_x=\{y:h(x,y)=0\}$. Finally, a hat as in $\hat Q$ and $\hat\Prob^{x\to y}$ marks laws of a path together with the Jacobian of the flow, the letter $\mathfrak F$ marks laws of the whole flow, and a circle as in $\Prob^\circ$ marks the proposals of \Cref{sec:sim}.

\subsection{Pathwise solutions}\label{sec:solutions}

We first impose \eqref{eq:bc} path by path and define solutions.

\begin{definition}\label{def:sol}
A solution of the BVP \eqref{eq:sde}-\eqref{eq:bc} is a continuous process $X$ on $(\Omega,\F,\Prob)$ such that, for every $t\in[0,T]$, $\sigma(X)$ is Stratonovich integrable on $[0,t]$ in the sense of \cite[Definition~3.1.1]{Nualart2006} and, a.s.,
\begin{equation}\label{eq:int}
X_t=X_0+\int_0^ta(X_s)\,ds+\int_0^t\sigma(X_s)\circ dW_s,\qquad h(X_0,X_T)=0.
\end{equation}
\end{definition}

This is the solution concept of \cite[Definition~2.2]{ZeitouniDembo1990}. The null set in \eqref{eq:int} may depend on $t$.

\begin{assumption}\label{ass:flow}
$a\in C^2(\R^d;\R^d)$ has bounded derivatives of order one and two, and $\sigma_j\in C^3_b(\R^d;\R^d)$ for $j=1,\dots,n$.
\end{assumption}

Under \Cref{ass:flow}, \eqref{eq:sde} with $X_0=z$ is the It\^o equation $dX^z_t=b(X^z_t)\,dt+\sigma(X^z_t)\,dW_t$, where $b$, defined in Section~\ref{sec:notation}, is of class $C^2$ with bounded derivatives of order one and two. By \cite[Theorem~4.6.5]{Kunita1990}, there exist a version $\varphi_t(z)$ of the solutions $X^z$ and a set $\Omega_0$ of full measure on which $(t,z)\mapsto\varphi_t(z)$ is continuous, each $\varphi_t$ is a $C^1$-diffeomorphism of $\R^d$, and $\partial_z\varphi_t(z)$ is continuous in $(t,z)$. The shooting map is
\begin{equation*}
H(z)\coloneqq h\left(z,\varphi_T(z)\right),\qquad z\in\R^d,
\end{equation*}
and we write $H_\omega$ if we consider it for a fixed $\omega$.

\begin{definition}\label{def:flow}
Let \Cref{ass:flow} hold. A \emph{flow solution} of the BVP is a solution of the form $X=\varphi_\cdot(\zeta)$, where $\zeta$ is an $\R^d$-valued random variable.
\end{definition}

By the following result, one can start the flow at any random initial value.

\begin{theorem}[{\cite[Theorem~3.3.1]{Nualart2006}}]\label{thm:subst}
Let \Cref{ass:flow} hold, and let $\zeta$ be an $\R^d$-valued random variable. Then, for every $t\in[0,T]$, $\sigma(\varphi_\cdot(\zeta))$ is Stratonovich integrable on $[0,t]$, and the integral equation in \eqref{eq:int} holds a.s.\ for $X=\varphi_\cdot(\zeta)$. Consequently, $\varphi_\cdot(\zeta)$ is a flow solution of the BVP if and only if $H(\zeta)=0$ a.s.
\end{theorem}

Flow solutions thus correspond to random roots of $H$. When $\sigma$ is constant, there are no other solutions by the next remark. For multiplicative noise, we show in \Cref{prop:controlled} that a solution is a flow solution if and only if it is controlled by $W$ in the sense of rough paths.

\begin{remark}[constant noise]\label{rem:allsol}
Let $\sigma$ be constant. By continuity, every solution $X$ of the BVP satisfies a.s.\ $X_t=X_0+\int_0^ta(X_s)\,ds+\sigma W_t$ for all $t$, and the same equation holds a.s.\ for $\varphi_\cdot(z)$ and all $z$. By Gr\"onwall's lemma $X=\varphi_\cdot(X_0)$, so that every solution is a flow solution.
\end{remark}

To state the result for multiplicative noise, we fix $\alpha\in(\frac13,\frac12)$ and set $W_{s,t}\coloneqq W_t-W_s$. A continuous process $Y$ with values in a Euclidean space $E$ is controlled by $W$ if there exists a process $Y'$ with $\alpha$-H\"older paths and values in the linear maps from $\R^n$ to $E$ such that, a.s., $|Y_t-Y_s-Y'_sW_{s,t}|\le C_\omega|t-s|^{2\alpha}$ for all $s,t\in[0,T]$ \cite[Definition~4.6]{FrizHairer2020}. Let $\mathbb W_{s,t}\coloneqq\int_s^tW_{s,r}\otimes\circ dW_r$ be the Stratonovich lift of $W$, i.e.~the $n\times n$ matrix with entries $\int_s^tW^i_{s,r}\circ dW^j_r$, and let $\mathbf W\coloneqq(W,\mathbb W)$, which is an $\alpha$-H\"older rough path outside a null set \cite[Section~3.3]{FrizHairer2020}. For $E=\R^{d\times n}$, the rough integral $\int_0^tY\,d\mathbf W$ is the limit of the sums $\sum(Y_sW_{s,t}+Y'_s\mathbb W_{s,t})$ over partitions of $[0,t]$ with mesh tending to zero \cite[Theorem~4.10]{FrizHairer2020}. Here $Y$ need not be adapted.

\begin{lemma}\label{lem:avsum}
Let $Y$ be an $\R^{d\times n}$-valued process controlled by $W$. Then $Y$ is Stratonovich integrable on $[0,t]$ for all $t\in[0,T]$, and $\int_0^tY_s\circ dW_s=\int_0^tY\,d\mathbf W$ a.s.
\end{lemma}

\begin{proof}
Let $\{t_0<\dots<t_N\}$ be a partition of $[0,t]$ with mesh $\rho$, and let $\Delta_i\coloneqq t_{i+1}-t_i$. The Stratonovich integral is the limit in probability of the sums $\sum_i(\Delta_i^{-1}\int_{t_i}^{t_{i+1}}Y_s\,ds)W_{t_i,t_{i+1}}$ \cite[Definition~3.1.1]{Nualart2006}. We insert $Y_s=Y_{t_i}+Y'_{t_i}W_{t_i,s}+R_{t_i,s}$ with $|R_{s,t}|\le C_\omega|t-s|^{2\alpha}$. The contribution of $R$ tends to zero as $\rho\to0$, since $W$ is $\beta$-H\"older continuous for all $\beta<\frac12$. The other terms are those of the sums for the rough integral plus $\sum_iY'_{t_i}\xi_i$, where $\xi_i\coloneqq\Delta_i^{-1}\int_{t_i}^{t_{i+1}}W_{t_i,s}\,ds\otimes W_{t_i,t_{i+1}}-\mathbb W_{t_i,t_{i+1}}$. These matrices are independent and centered, because both terms have the mean $\frac12\Delta_iI_n$, and $\E|\xi_i|^2\le C\Delta_i^2$ by scaling. Hence $\Xi\coloneqq\max_j|\sum_{i<j}\xi_i|$ satisfies $\E[\Xi^2]\le C\rho t$ by Doob's inequality, and $\E[\sum_i|\xi_i|]\le Ct$. We divide $[0,t]$ into $N_\delta$ intervals of length at most $\delta$ and replace each $Y'_{t_i}$ by the value of $Y'$ at the left end of the interval that contains $t_i$. This shows that $|\sum_iY'_{t_i}\xi_i|\le2N_\delta\sup_{s\le t}|Y'_s|\,\Xi+C_\omega\,\delta^\alpha\sum_i|\xi_i|$, which tends to zero in probability when first $\rho\to0$ and then $\delta\to0$.
\end{proof}

\begin{proposition}[controlled solutions]\label{prop:controlled}
Let \Cref{ass:flow} hold. A solution $X$ of the BVP is a flow solution if and only if it is controlled by $W$. It is then controlled by $W$ with derivative $\sigma(X)$.
\end{proposition}

\begin{proof}
Outside a null set, for each $\xi\in\R^d$ the RDE $dY=a(Y)\,dt+\sigma(Y)\,d\mathbf W(\omega)$, $Y_0=\xi$, has a unique solution $Y^\xi(\omega)$ among the paths that are controlled by $W(\omega)$ with derivative $\sigma(Y^\xi)$, and it is continuous in $\xi$ \cite[Theorems~8.3 and~8.5 and Exercise~8.5]{FrizHairer2020}. For fixed $\xi$ we have $Y^\xi=\varphi_\cdot(\xi)$ a.s.\ \cite[Theorem~9.1]{FrizHairer2020}, and by continuity this holds a.s.\ for all $\xi$. Hence every flow solution is controlled by $W$ with derivative $\sigma(X)$. Conversely, let $X$ be a solution that is controlled by $W$. Then so is $\sigma(X)$ \cite[Lemma~7.3]{FrizHairer2020}, and by \Cref{lem:avsum} the integral equation in \eqref{eq:int} holds with the rough integral, for each $t$ a.s., and then for all $t$ by continuity. Since this integral is controlled by $W$ with derivative $\sigma(X)$ \cite[Theorem~4.10]{FrizHairer2020}, so is $X$. Applying \Cref{lem:avsum} once more with the corresponding derivative $\partial\sigma(X)\sigma(X)$ of $\sigma(X)$, we see that $X$ solves the RDE, and therefore $X=Y^{X_0}=\varphi_\cdot(X_0)$.
\end{proof}

Coutin, Friz and Victoir \cite{CoutinFrizVictoir2007} showed that rough path solutions with anticipating initial values are Stratonovich solutions, and \Cref{prop:controlled} provides the converse of their result. For integrands $F(W_s)$, where $F$ is a random one-form of class $C^2$ that may anticipate, the identity of \Cref{lem:avsum} is \cite[Exercise~5.4]{FrizHairer2020}. Uniqueness for the initial value problem with an anticipating initial value is also known in a class of Malliavin differentiable processes \cite[Theorem~3.3.2]{Nualart2006}. We do not know whether solutions that are not controlled by $W$ exist.

\subsection{Conditioned laws and guided equations}\label{sec:conditioned}

We now impose \eqref{eq:bc} by conditioning. The prior is a probability measure $\mu_0(dx)=m(x)\,dx$ on $\R^d$. For $x\in\R^d$, we denote by $\Prob^x$ the law on $\Cc$ of $\varphi_\cdot(x)$. Since $\varphi_\cdot(x)$ is continuous in $x$, the map $x\mapsto\Prob^x(B)$ is Borel for $B\in\F_T$, and $\Prob_{\mu_0}(B)\coloneqq\int_{\R^d}\Prob^x(B)\,m(x)\,dx$ is the law of the solution of \eqref{eq:sde} when $X_0\sim\mu_0$ is independent of $W$. Given $\varepsilon>0$, we define $E_\varepsilon\coloneqq\{|h(X_0,X_T)|\le\varepsilon\}$ and $Q_\varepsilon\coloneqq\Prob_{\mu_0}(\,\cdot\mid E_\varepsilon)$. The conditioned law of \eqref{eq:sde} given \eqref{eq:bc} is the weak limit $Q$ of $Q_\varepsilon$ as $\varepsilon\downarrow0$, provided that it exists. We remark that $Q$ depends upon the prior, and upon the function $h$ and not only upon its zero set. This is the paradox of Borel and Kolmogorov. We write $\E^x$, $\E_{\mu_0}$ and $\E_Q$ for the expectations under $\Prob^x$, $\Prob_{\mu_0}$ and $Q$. In \Cref{sec:guided} we show that $Q$ is the law of the solution of an adapted equation of the following type.

\begin{definition}\label{def:guided}
Let $q$ be a probability density on $\R^d$, and let $U\colon\R^d\times[0,T)\times\R^d\to[0,\infty)$ be Borel, such that $U(x;\cdot,\cdot)$ is positive and of class $C^{1,2}$ on $[0,T)\times\R^d$ for $q$-a.e.\ $x$. The guided equation with guiding function $U$ and initial density $q$ is
\begin{equation}\label{eq:guided}
dX_t=\left[a(X_t)+\Sigma(X_t)\nabla_z\log U(X_0;t,X_t)\right]dt+\sigma(X_t)\circ d\widetilde W_t,\qquad X_0\sim q(x)\,dx .
\end{equation}
A weak solution is a filtered probability space with an adapted Brownian motion $\widetilde W$ and a continuous adapted process $(X_t)_{t<T}$ with $X_0\sim q(x)\,dx$, such that \eqref{eq:guided} holds on $[0,t_1]$ for all $t_1<T$.
\end{definition}

The drift of \eqref{eq:guided} depends upon the initial value, which allows an adapted process to satisfy a condition that couples $X_0$ and $X_T$. The periodic Ornstein-Uhlenbeck process in dimension one solves such an equation by a result of Recoules \cite{Recoules1986}; see also \cite[Section~5]{RoellyThieullen2002}. For a mixture of bridges of a diffusion with additive noise, the equation is \cite[Proposition~3]{DeBortoliLiuChenTheodorouNie2023}, under the assumption that the conditional law of $X_T$ given $X_0$ has a density with respect to that of the diffusion. Under a condition $h(X_0,X_T)=0$ no such density exists.

\section{Existence and uniqueness}\label{sec:exuniq}

By \Cref{thm:subst}, existence and uniqueness of flow solutions concern the roots of $H$. We denote by $\deg$ the Brouwer degree \cite[Chapter~1]{Deimling1985}.

\begin{theorem}[existence]\label{thm:exist}
Let \Cref{ass:flow} hold. Let $g\colon\R^d\to\R^p$ be continuous and bounded, let $\mathcal K$ be the closed convex hull of $g(\R^d)$, and let $h(x,y)=\hat h(x,g(y))$ with a continuous map $\hat h\colon\R^d\times\mathcal K\to\R^k$. Then the BVP has a flow solution in each of the following two cases.
\begin{enumerate}[(A)]
\item There exists a continuous map $r\colon\mathcal K\to\R^d$ such that $\hat h(r(v),v)=0$ for all $v\in\mathcal K$. The initial value can then be chosen in $r(\mathcal K)$.
\item We have $k=d$, there exists $R>0$ such that $\hat h(z,v)\ne0$ for $|z|\ge R$ and $v\in\mathcal K$, and $\deg(\hat h(\cdot,v_0),B_R,0)\ne0$ for some $v_0\in\mathcal K$. Then a.s.\ every root of $H$ belongs to $B_R$.
\end{enumerate}
\end{theorem}

\begin{proof}
We fix $\omega\in\Omega_0$. In case (A), the map $v\mapsto g(\varphi_T(r(v)))$ is continuous from the compact convex set $\mathcal K$ into itself and has a fixed point $v$ by Brouwer's theorem. Then $z=r(v)$ satisfies $H_\omega(z)=\hat h(r(v),g(\varphi_T(z)))=\hat h(r(v),v)=0$. In case (B), we consider the maps $z\mapsto\hat h(z,(1-s)v_0+s\,g(\varphi_T(z)))$ for $s\in[0,1]$. They are continuous in $(s,z)$ and do not vanish for $|z|\ge R$, because $\mathcal K$ is convex. By homotopy invariance $\deg(H_\omega,B_R,0)=\deg(\hat h(\cdot,v_0),B_R,0)\ne0$, so that $H_\omega$ has a root in $B_R$. In both cases the roots in the compact set $r(\mathcal K)$, respectively $\bar B_R$, form a nonempty compact set, and we let $\zeta(\omega)$ be its smallest element in the lexicographic order. Its coordinates are measurable by induction, since $\{\zeta^i\le s\}$ is the event that the infimum of $|H_\omega(z)|+\sum_{l<i}|z^l-\zeta^l(\omega)|$ over a countable dense subset of the set of all $z$ in this compact set with $z^i\le s$ is zero. We conclude by \Cref{thm:subst}.
\end{proof}

In case (A) the boundary condition can be solved for the initial value, in a continuous way, once $g(X_T)$ is known, and case (B) replaces this requirement by a degree condition. A pathwise root together with a measurable selection is already used by Donati-Martin \cite[Th\'eor\`eme~3.1]{DonatiMartin1991} for affine conditions in dimension one with multiplicative noise, and Brouwer's fixed point theorem by Nualart and Pardoux \cite[Proposition~2.5]{NualartPardoux1991} for additive noise. The degree is used by Lejay and Marty \cite[Theorem~6]{LejayMarty2023} for bounded coefficients, whereas here $g$ is bounded and the drift may grow linearly, and in \cite[Proposition~9.4.1]{UstunelZakai2000} for shifts of the Wiener path. We next apply \Cref{thm:exist} to some common boundary conditions.

\begin{corollary}\label{cor:exist}
Let \Cref{ass:flow} hold, let $g\colon\R^d\to\R^p$ be continuous and bounded, and let $\mathcal K$ be the closed convex hull of $g(\R^d)$. A flow solution of the BVP exists in each of the following cases.
\begin{enumerate}[(i)]
\item $k=p=d$ and $h(x,y)=f(x)-g(y)$, where $f$ is a homeomorphism of $\R^d$. If $|f(z)|>\sup|g|$ for $|z|\ge R$, then a.s.\ every root of $H$ belongs to $B_R$.
\item $k=p=d$ and $h(x,y)=f(x)-g(y)$, where $f$ is continuous, $|f(z)|>\sup|g|$ for $|z|\ge R$, and $\deg(f,B_R,0)\ne0$. An example with $d=1$ is $f(x)=x^3-x$.
\item $k=d$ and $h(x,y)=A(g(y))f(x)-\gamma(g(y))$, where $f$ is a homeomorphism of $\R^d$, and $A\colon\mathcal K\to\R^{d\times d}$ and $\gamma\colon\mathcal K\to\R^d$ are continuous with $A(v)$ invertible for $v\in\mathcal K$.
\item $k=p<d$ and $h(x,y)=(x_1,\dots,x_k)-g(y)$. For every $c\in\R^{d-k}$ there is then a flow solution whose last $d-k$ initial coordinates are $c$.
\end{enumerate}
\end{corollary}

\begin{proof}
Cases (i), (iii) and (iv) follow from part (A) of \Cref{thm:exist} with $r(v)=f^{-1}(v)$, $r(v)=f^{-1}(A(v)^{-1}\gamma(v))$ and $r(v)=(v,c)$, respectively, and in case (i) we also have $|H(z)|\ge|f(z)|-\sup|g|>0$ for $|z|\ge R$. In case (ii) we apply part (B) with $\hat h(z,v)=f(z)-v$ and any $v_0\in\mathcal K$. Indeed, we have $|v|\le\sup|g|$ for $v\in\mathcal K$, so that $f(z)-sv\ne0$ for $|z|\ge R$ and $s\in[0,1]$, and hence $\deg(f-v_0,B_R,0)=\deg(f,B_R,0)$ by homotopy invariance.
\end{proof}

The boundedness of $g$ cannot be dropped, and it does not imply uniqueness.

\begin{proposition}[no solution and many solutions]\label{prop:sharp}
Let \Cref{ass:flow} hold.
\begin{enumerate}[(i)]
\item Let $\sigma\ne0$ be constant, let $h(x,y)=x-y$, and let either $a\equiv0$, or $\langle v,a(x)\rangle\ge\delta$ for all $x$, some unit vector $v$ and some $\delta>0$. Then the BVP has no solution.
\item Let $d=k=n=1$, $a\equiv0$, $\sigma\equiv1$ and $h(x,y)=x-A\sin y$ with $A\ge2\pi$. Then the BVP has at least $\lfloor A/\pi\rfloor$ flow solutions with distinct initial values.
\end{enumerate}
\end{proposition}

\begin{proof}
(i) By \eqref{eq:int} every solution satisfies $\sigma W_T=-\int_0^Ta(X_s)\,ds$ a.s. This is impossible for $a\equiv0$, since the Gaussian vector $\sigma W_T$ has the covariance matrix $T\Sigma\ne0$. In the second case we obtain $\langle\sigma^{\top}v,W_T\rangle\le-\delta T$ a.s., which contradicts $\E[W_T]=0$.

(ii) We have $H(z)=z-A\sin(z+W_T)$. With $\alpha_j\coloneqq\frac\pi2-W_T+2\pi j$, we see that $H(\alpha_j)<0<H(\alpha_j+\pi)$ whenever $-A-\pi<\alpha_j<A$. Since the points $\alpha_j$ have the spacing $2\pi$, this holds for at least $N\coloneqq\lfloor A/\pi\rfloor$ consecutive values of $j$. We denote by $j_0$ the smallest of them, which is a Borel function of $W_T$, and for $i=1,\dots,N$ we let $\zeta_i$ be the smallest root of $H$ in $[\alpha_{j_0+i-1},\alpha_{j_0+i-1}+\pi]$. These intervals are disjoint, $\zeta_i$ is measurable by continuity and compactness, and we conclude by \Cref{thm:subst}.
\end{proof}

For $a\equiv0$, part (i) is a case in which the invertibility condition of the linear theory \cite{OconePardoux1989linear} fails, and it is a first-order analogue of the resonant second-order equation in \cite[Proposition~3.3(ii)]{CapiettoPriola2009}. The conditioned law still exists in this case, as a law on loops; see \Cref{ex:loops}. In the second case of (i), the shooting map can have roots with positive probability, although the BVP has no solution because a solution has to satisfy \eqref{eq:int} a.s. An example is $a(x)=2+\sin x$ for $d=1$ and $\sigma=1$, by \Cref{cor:rice,thm:nonatomic}.

We turn to uniqueness, which in dimension one is known for monotone couplings. For the affine condition $h_0X_0+h_TX_T=c$ with $h_0h_T>0$ it goes back to \cite[Th\'eor\`eme~4.1]{DonatiMartin1991}; see also \cite[Theorem~3.3.5]{Nualart2006} and \cite[Theorem~3]{Garnier1995}. For $X_0=\psi(X_T)$ with $\psi$ nonincreasing it is proved in \cite[Theorems~3.1 and~5.1]{AlabertFerranteNualart1995}. In any dimension we use the following criterion.

\begin{theorem}[uniqueness]\label{thm:uniq}
Let \Cref{ass:flow} hold, let $k=d$ and let $h\in C^1(\R^{2d};\R^d)$. Suppose that a.s.\ $\partial_zH(z)$ is invertible for all $z$ and $C_\omega\coloneqq\sup_z\|\partial_zH_\omega(z)^{-1}\|<\infty$. Then a.s.\ $H$ is a $C^1$-diffeomorphism of $\R^d$, its root $\zeta$ is measurable with $|\zeta|\le C_\omega|H_\omega(0)|$, and $\varphi_\cdot(\zeta)$ is the unique flow solution. If $\sigma$ is constant, it is the unique solution. The hypothesis holds if there exists $c_0>0$ such that, a.s.,
\begin{equation}\label{eq:coerc}
\left\langle\partial_zH(z)\xi,\xi\right\rangle\ge c_0|\xi|^2,\qquad z,\xi\in\R^d,
\end{equation}
and then $C_\omega\le1/c_0$ and $\det\partial_zH\ge c_0^d$.
\end{theorem}

\begin{proof}
By the theorem of Hadamard and L\'evy \cite[Theorem~15.4]{Deimling1985}, a $C^1$ map of $\R^d$ whose Jacobian is invertible with a bounded inverse is a diffeomorphism. Since its inverse is Lipschitz continuous with constant $C_\omega$, we have $|\zeta|=|H_\omega^{-1}(0)-H_\omega^{-1}(H_\omega(0))|\le C_\omega|H_\omega(0)|$. The root is measurable, because $\{\zeta\in\bar B\}=\{\inf_{\bar B\cap\mathbb Q^d}|H|=0\}$ for all closed balls $\bar B$, and by \Cref{thm:subst} it is the initial value of the unique flow solution. For constant $\sigma$ all solutions are flow solutions by \Cref{rem:allsol}. We now assume \eqref{eq:coerc}. Then $|\partial_zH(z)\xi|\ge c_0|\xi|$, which implies that $C_\omega\le1/c_0$. Let $S\coloneqq\tfrac12(\partial_zH+\partial_zH^{\top})\ge c_0I_d$ and $N\coloneqq S^{-1/2}(\partial_zH-S)S^{-1/2}$. Since $N$ is skew-symmetric, its eigenvalues are imaginary and come in conjugate pairs, and hence $\det\partial_zH=\det S\,\det(I_d+N)\ge\det S\ge c_0^d$.
\end{proof}

For multiplicative noise, \eqref{eq:coerc} holds for instance if $d=1$ and $h(x,y)=x-\psi(y)$ with $\psi\in C^1$ nonincreasing, since then $\partial_zH\ge1$. When $\sigma$ is constant, the Jacobian of the flow solves $\partial_tJ=\partial a(\varphi_t(z))\,J$, so that $\|\partial_z\varphi_T(z)\|\le e^{\lambda_+T}$ with $\lambda_+\coloneqq\sup\{\langle\partial a(x)\xi,\xi\rangle:x\in\R^d,\ |\xi|=1\}$, and \eqref{eq:coerc} holds as soon as $\langle\partial_xh(x,y)\xi,\xi\rangle\ge(c_0+e^{\lambda_+T}\|\partial_yh(x,y)\|)|\xi|^2$ for all $x$, $y$ and $\xi$. For $d=1$ and $h(x,y)=x-\psi(y)$ this condition reads $e^{\lambda_+T}\sup|\psi'|<1$, which implies condition (H2i) of \cite[Proposition~2.2]{NualartPardoux1991}. For affine conditions with $h_0=I_d$ it reads $e^{\lambda_+T}\|h_T\|<1$, which is close to \cite[Corollary~2]{Garnier1995} and implies the condition of \cite[p.~1124]{NualartPardoux1991}. For multiplicative noise and affine conditions, Garnier \cite[Theorems~1 and~2]{Garnier1995} assumes a deterministic lower bound on $|\det(h_0+h_T\partial_z\varphi_t(z))|$ for all $t\in[0,T]$ and $z$, whereas \Cref{thm:uniq} concerns the inverse matrix at the time $T$ only, so that for $d\ge2$ neither assumption implies the other in general. Both of them exclude that $\det\partial_zH$ changes its sign, which for $d\ge2$ and multiplicative noise is a strong restriction. Indeed, uniqueness fails under affine conditions for a large class of such SDEs, for every $T>0$ (\Cref{prop:nonunique}).

\section{Solution paths and conditioned laws}\label{sec:law}

In this section we work under the following assumption, which allows drifts of linear growth and degenerate noise. From \Cref{sec:rice} on we assume that $k=d$, except in \Cref{sec:separated,sec:line}.

\begin{assumption}\label{ass:dens}
$a$ is smooth with bounded derivatives of all orders $j\ge1$, $\sigma_1,\dots,\sigma_n\in C^\infty_b(\R^d;\R^d)$, and \eqref{eq:sde} has a transition density $p_t(x,y)$ that is positive and smooth on $(0,\infty)\times\R^d\times\R^d$. For every compact set $K\subset\R^d$ and every $s\in(0,T]$, $p_t(x,y)$ and $p_t(y,x)$ are bounded for $t\in[s,T]$, $x\in K$ and $y\in\R^d$.
\end{assumption}

We say that \eqref{eq:sde} is uniformly elliptic if $a,\sigma_1,\dots,\sigma_n\in C^\infty_b(\R^d;\R^d)$ and there exists $\nu_0>0$ such that $\xi^{\top}\Sigma(z)\xi\ge\nu_0|\xi|^2$ for all $z,\xi\in\R^d$. Let $\mathfrak L$ be the smallest Lie algebra of vector fields on $\R^d$ that contains $\sigma_1,\dots,\sigma_n$ and is closed under $v\mapsto[v,a]$.

\begin{proposition}\label{prop:wider}
\begin{enumerate}[(i)]
\item If \eqref{eq:sde} is uniformly elliptic, then \Cref{ass:dens} holds, and there exist $C\ge1$ and $c>0$ such that, for $0<t\le T$ and $x,y\in\R^d$,
\begin{equation}\label{eq:aronson}
C^{-1}t^{-d/2}e^{-|x-y|^2/(ct)}\le p_t(x,y)\le C\,t^{-d/2}e^{-c|x-y|^2/t} .
\end{equation}
\item Let $a$ be smooth with bounded derivatives of all orders $j\ge1$, let $\sigma_1,\dots,\sigma_n\in C^\infty_b(\R^d;\R^d)$, and suppose that the vectors $v(x)$, $v\in\mathfrak L$, span $\R^d$ for all $x$. Then \eqref{eq:sde} has a smooth transition density, and \Cref{ass:dens} holds if this density is positive. This is the case if $\Sigma(x)$ is invertible for all $x$.
\end{enumerate}
\end{proposition}

\begin{proof}
Part (i) is classical, and \eqref{eq:aronson} is due to Aronson \cite{Aronson1968}, since $\Lop$ can be written in divergence form with bounded coefficients. For (ii), we note that the transition kernel solves $(2\partial_t-\Lop_x-\Lop_y^*)p=0$ in the sense of distributions on $(0,\infty)\times\R^d\times\R^d$, where $\Lop^*$ is the formal adjoint of $\Lop$. Its extension by zero to $t\le0$ solves this equation on $\R\times\{(x,y):x\ne y\}$, since $\varphi_t(x)\to x$ as $t\downarrow0$, locally uniformly in $x$. The operator satisfies H\"ormander's condition, because the first-order parts of $\Lop$ and $\Lop^*$ in Stratonovich form are $a$ and $-a$, up to combinations of the $\sigma_j$ with smooth coefficients. Hence $p$ is smooth, and $p_t(c,y)\to0$ as $t\downarrow0$, uniformly on compact subsets of $\{(c,y):c\ne y\}$. For $y\in K$ and $|c-y|\ge\delta$, the strong Markov property at the hitting time of the sphere $\{c':|c'-y|=\delta/2\}$ yields $p_t(c,y)\le\sup\{p_r(c',y):0<r\le t,\ |c'-y|=\delta/2\}$, which bounds $p_t(c,y)$ for $t\in[s,T]$, $c\in\R^d$ and $y\in K$. The bound on $p_t(x,\cdot)$ for $x\in K$ follows from \cite[Theorem~2.2.2, Proposition~2.1.5 and the proof of Theorem~2.3.3]{Nualart2006}, where by compactness the moments of the inverse Malliavin matrix are bounded uniformly in $x\in K$. If $\Sigma(x)$ is invertible for all $x$, then $p$ is positive by the strong maximum principle for the equation $\partial_tp_t(x,\cdot)=\Lop^*p_t(x,\cdot)$, since $\int p_t(x,y)\,dy=1$.
\end{proof}

\subsection{Bridges of the flow}\label{sec:tube}

For $0\le s\le t\le T$, we denote by $\varphi_{s,t}$ the flow of \eqref{eq:sde} from time $s$ to time $t$, so that $\varphi_t=\varphi_{0,t}$ and $\varphi_{s,u}=\varphi_{t,u}\circ\varphi_{s,t}$. Let $J_{s,t}(z)\coloneqq\partial_z\varphi_{s,t}(z)$ and $J_t\coloneqq J_{0,t}$, and let $\F^W_t$ be the $\sigma$-field generated by $W$ up to time $t$. The maps $\varphi_{t,u}$, $u\ge t$, are independent of $\F^W_t$, and $(\varphi_{t,t+s},J_{t,t+s})$ has the law of $(\varphi_s,J_s)$. We denote by $\mathfrak F$ the space of maps $f\colon[0,T]\times\R^d\to\R^d$ such that $f$ and $\partial_zf$ are continuous, equipped with the metric
\begin{equation*}
\mathsf d(f,g)\coloneqq\sum_{i\ge1}2^{-i}\min\Big\{1,\sup_{t\le T,\,|z|\le i}\big(|f_t(z)-g_t(z)|+\|\partial_zf_t(z)-\partial_zg_t(z)\|\big)\Big\}.
\end{equation*}
This is a complete separable metric space, and $\varphi$ is a random element of it. For $f\in\mathfrak F$, we write $f_\cdot(x)$ for the path of the point $x$ and $f_{\cdot\wedge t}$ for the map stopped at time $t$. The next theorem provides the law of the whole flow given that the path from $x$ ends in $y$, for all $x$ and $y$.

\begin{theorem}[bridges of the flow]\label{lem:jacbridge}
Under \Cref{ass:dens} there exist probability measures $\Prob^{x\to y}_{\mathfrak F}$ on $\mathfrak F$, $x,y\in\R^d$, with expectations $\E^{x\to y}_{\mathfrak F}$, that are weakly continuous in $(x,y)$ and satisfy, for all $x$ and all bounded Borel functions $G$ on $\mathfrak F$ and $g$ on $\R^d$,
\begin{equation}\label{eq:flowdis}
\E\left[G(\varphi)\,g(\varphi_T(x))\right]=\int_{\R^d}p_T(x,y)\,\E^{x\to y}_{\mathfrak F}[G]\,g(y)\,dy .
\end{equation}
Let $\hat\Prob^{x\to y}$ be the image of $\Prob^{x\to y}_{\mathfrak F}$ under $f\mapsto(f_\cdot(x),\partial_zf_T(x))$, with coordinates $(X,\Jb)$ on $\Cc\times\R^{d\times d}$, and let $\Prob^{x\to y}$ be the law of $X$ under $\hat\Prob^{x\to y}$. These laws are weakly continuous in $(x,y)$ as well. The same holds for every horizon $s\in(0,T]$ instead of $T$, with measures $\hat\Prob^{x\to y;s}$ on $C([0,s];\R^d)\times\R^{d\times d}$.
\begin{enumerate}[(i)]
\item $\Prob^{x\to y}$ is the bridge of \eqref{eq:sde}, i.e.~$X_0=x$ and $X_T=y$ a.s., and for $t<T$ and bounded $\F_t$-measurable $F$,
\begin{equation}\label{eq:bridgedens}
\E^{x\to y}[F]=\E^x\left[F\,\frac{p_{T-t}(X_t,y)}{p_T(x,y)}\right].
\end{equation}
\item Let $0<t<T$, and denote by $\Jb_1$ and $\Jb_2$ the matrix coordinates under $\hat\Prob^{x\to c;t}$ and $\hat\Prob^{c\to y;T-t}$. For all Borel $F\ge0$ on $\R^{d\times d}$,
\begin{equation}\label{eq:jacmarkov}
\hat\E^{x\to y}[F(\Jb)]=\int_{\R^d}\frac{p_t(x,c)\,p_{T-t}(c,y)}{p_T(x,y)}\iint F(\Jb_2\Jb_1)\,d\hat\Prob^{x\to c;t}\,d\hat\Prob^{c\to y;T-t}\,dc .
\end{equation}
\item For all $x$ and $y$ we have $\det\Jb\ne0$ a.s.\ under $\hat\Prob^{x\to y}$, and for every $p\ge1$, $\hat\E^{x\to y}[\|\Jb\|^p]$ is bounded for $(x,y)$ in compact sets.
\end{enumerate}
\end{theorem}

For a nondegenerate Wiener functional with values in $\R^d$, a conditional law of $W$ is defined for every value of the functional by Watanabe's composition with the Dirac measure \cite{Watanabe1987,Sugita1988}. Stochastic flows are studied in \cite{MalliavinNualart1993} outside sets of capacity zero, which are null sets for these laws, and bridges of hypoelliptic diffusions in \cite{Inahama2016}. For Markov processes, bridges and their weak continuity in the endpoint are constructed in \cite[Theorem~1 and Corollary~1]{ChaumontUribeBravo2011}. We need the conditional laws on $\mathfrak F$ together with their weak continuity in both endpoints, and we give a direct proof that uses only the bounds of \Cref{ass:dens}.

\begin{proof}
We let $r\coloneqq T/2$ and $\psi_s\coloneqq\varphi_{s,T}^{-1}$, and denote by $C$ constants that are locally uniform in $(x,y)$. By \cite[Theorem~4.2.10 and Corollary~4.6.6]{Kunita1990}, $s\mapsto\psi_{T-s}$ is the forward flow of the Stratonovich equation with the vector fields $-a$ and $\sigma_j$, driven by the Brownian motion $s\mapsto W_{T-s}-W_T$. Its It\^o drift is $b-2a$, so that its Jacobian solves a linear equation whose coefficients are bounded uniformly in the starting point, and therefore, for every $q\ge1$,
\begin{equation}\label{eq:backflow}
\sup\left\{\E\left[\|\partial_y\psi_s(y)\|^q+\|\partial_y\psi_s(y)^{-1}\|^q\right]:\ s\in[0,T],\ y\in\R^d\right\}<\infty .
\end{equation}

We first bound the density of $\varphi_T(x)$ on an event $A$. If $A\in\F^W_r$, then by the Markov property the measure $\Prob(A,\varphi_T(x)\in dy)$ has the density $\E[\mathbf 1_A\,p_{T-r}(\varphi_r(x),y)]\le C\,\Prob(A)$. If $A$ depends only on the increments of $W$ after time $r$, then it is independent of $\varphi_r(x)$, which has the density $p_r(x,\cdot)$. With the substitution $c=\psi_r(y)$ for each $\omega$, we then obtain for bounded Borel $g\ge0$ that
\begin{equation}\label{eq:cov}
\begin{aligned}
\E\left[\mathbf 1_A\,g(\varphi_T(x))\right]&=\int_{\R^d}p_r(x,c)\,\E\left[\mathbf 1_A\,g(\varphi_{r,T}(c))\right]dc\\
&=\int_{\R^d}g(y)\,\E\left[\mathbf 1_A\,p_r(x,\psi_r(y))\,|\det\partial_y\psi_r(y)|\right]dy ,
\end{aligned}
\end{equation}
so that $\Prob(A,\varphi_T(x)\in dy)$ has a density bounded by $C\,\Prob(A)^{1/2}$, by \eqref{eq:backflow} and the Cauchy-Schwarz inequality.

For $r\le t<T$, let $\nu^t_{x,y}$ be the law of the stopped flow $\varphi_{\cdot\wedge t}$ under the measure with density $p_{T-t}(\varphi_t(x),y)/p_T(x,y)$ with respect to $\Prob$. It is a probability measure on $\mathfrak F$ by the Chapman-Kolmogorov equation, and it is weakly continuous in $(x,y)$, since the flow is continuous in $x$ and $p_{T-t}(\cdot,y)$ is bounded for $y$ in compact sets. By the Markov property,
\begin{equation}\label{eq:nudis}
\E\left[G(\varphi_{\cdot\wedge t})\,g(\varphi_T(x))\right]=\int_{\R^d}p_T(x,y)\,\nu^t_{x,y}(G)\,g(y)\,dy
\end{equation}
for bounded Borel $G$ and $g$. Now let $G$ be bounded by $1$ and Lipschitz with constant $1$ on $\mathfrak F$, let $r\le t\le t'<T$, $\delta\in(0,1)$, $R\ge1$ and $K\in\mathbb N$, and consider the events
\begin{align*}
A_1&\coloneqq\Big\{\sup_{|z|\le K}\big(|\varphi_r(z)|+\|J_r(z)\|\big)>R\Big\},\\
A_2&\coloneqq\Big\{\sup_{|w|\le R,\ t\le s\le T}\big(|\varphi_{r,s}(w)-\varphi_{r,t}(w)|+\|J_{r,s}(w)-J_{r,t}(w)\|\big)>\delta/R\Big\}.
\end{align*}
Since $\varphi_s=\varphi_{r,s}\circ\varphi_r$ and $J_s=(J_{r,s}\circ\varphi_r)\,J_r$ for $s\ge r$, the flows stopped at $t$ and at $t'$ have distance at most $\delta+2^{-K}$ outside $A_1\cup A_2$. Moreover $A_1\in\F^W_r$, and $A_2$ depends only on the increments of $W$ after time $r$. It follows from \eqref{eq:nudis} and the two density bounds that
\begin{equation*}
p_T(x,y)\left|\nu^{t'}_{x,y}(G)-\nu^t_{x,y}(G)\right|\le(\delta+2^{-K})\,p_T(x,y)+C\,\Prob(A_1)+C\,\Prob(A_2)^{1/2}
\end{equation*}
for a.e.\ $y$, and then for all $y$ by continuity. Here $\Prob(A_1)\to0$ as $R\to\infty$, and for fixed $R$ and $\delta$ we have $\Prob(A_2)\to0$ as $t\uparrow T$, because the flow and its Jacobian are continuous on $[r,T]\times\R^d$. Since $p_T$ is bounded away from zero on compact sets, we can choose $\delta$ and $K$, then $R$ and finally $t$, and see that the laws $\nu^t_{x,y}$ form a Cauchy family as $t\uparrow T$ for the bounded Lipschitz metric, locally uniformly in $(x,y)$. Thus $\nu^t_{x,y}$ converges weakly to a probability measure $\Prob^{x\to y}_{\mathfrak F}$, which is weakly continuous in $(x,y)$ as a locally uniform limit. We obtain \eqref{eq:flowdis} for Lipschitz $G$ and continuous $g$ by letting $t\uparrow T$ in \eqref{eq:nudis}, and then for Borel functions by a monotone class argument. By the Markov property the image of $\nu^{t'}_{x,y}$ under $f\mapsto f_{\cdot\wedge t}$ is $\nu^t_{x,y}$ for $t\le t'<T$, and upon letting $t'\uparrow T$ we find that
\begin{equation}\label{eq:stopped}
\nu^t_{x,y}\ \text{is the image of}\ \Prob^{x\to y}_{\mathfrak F}\ \text{under}\ f\mapsto f_{\cdot\wedge t},\qquad r\le t<T .
\end{equation}

(i) The formula \eqref{eq:bridgedens} follows from \eqref{eq:stopped} for $t\ge r$, and hence for all $t<T$. We have $X_0=x$ and $X_T=y$ a.s., for a.e.\ $y$ by \eqref{eq:flowdis} and then for all $y$ by weak continuity.

(ii) We have $J_T(x)=J_{t,T}(\varphi_t(x))\,J_t(x)$, where $(\varphi_{t,T},J_{t,T})$ is independent of $\F^W_t$ and has the law of $(\varphi_{T-t},J_{T-t})$. Applying \eqref{eq:flowdis} for the horizons $T-t$ and $t$ to $\E[F(J_T(x))\,g(\varphi_T(x))]$, with $F$ and $g$ bounded and continuous, we obtain \eqref{eq:jacmarkov} for a.e.\ $y$. Both sides are continuous in $y$, where for the right-hand side we use the weak continuity, that of $p_{T-t}(c,\cdot)$ and Scheff\'e's lemma. Hence \eqref{eq:jacmarkov} holds for all $y$, and it extends to Borel $F\ge0$.

(iii) Let $\rho\ge0$ be continuous with compact support, let $F$ be bounded and continuous on $\R^{d\times d}$, and let $t\in(0,T)$. The measure $\int\rho(c)\,\E[F(J_{t,T}(c));\,\varphi_{t,T}(c)\in dy]\,dc$ has a density that can be computed by \eqref{eq:flowdis} for the horizon $T-t$, and also by the substitution $c=\psi_t(y)$, for which $J_{t,T}(\psi_t(y))=\partial_y\psi_t(y)^{-1}$. This shows that
\begin{equation}\label{eq:dual}
\int_{\R^d}\rho(c)\,p_{T-t}(c,y)\,\hat\E^{c\to y;T-t}[F(\Jb)]\,dc=\E\left[\rho(\psi_t(y))\,F\big(\partial_y\psi_t(y)^{-1}\big)\,|\det\partial_y\psi_t(y)|\right]
\end{equation}
for a.e.\ $y$, and then for all $y$, since both sides are continuous in $y$. The identity extends to Borel functions $\rho,F\ge0$. For $F=\mathbf 1\{\det=0\}$ the right-hand side vanishes, and hence $\Jb_2$ in (ii) is a.s.\ invertible for a.e.\ $c$. The same holds for $\Jb_1$ by \eqref{eq:flowdis}, since $J_t(x)$ is invertible, and the first claim follows from \eqref{eq:jacmarkov}. For the second claim, we apply \eqref{eq:jacmarkov} with $t=T/2$ to $\|\Jb_2\Jb_1\|^p\le\|\Jb_1\|^p\|\Jb_2\|^p$ and use the Cauchy-Schwarz inequality for the measure $p_t(x,c)\,p_t(c,y)\,dc$. Since $p_t(\cdot,y)$ and $p_t(x,\cdot)$ are bounded, $p_T(x,y)\,\hat\E^{x\to y}[\|\Jb\|^p]$ is at most $C$ times the square root of the product of $\E[\|J_t(x)\|^{2p}]$ and of the right-hand side of \eqref{eq:dual} with $\rho\equiv1$ and $F=\|\cdot\|^{2p}$, and both are bounded by \eqref{eq:backflow} and the linear equation for $J_t$.
\end{proof}

If $\sigma$ is constant, then the whole flow is a continuous functional of the path from $x$, since $\sigma W_t=\varphi_t(x)-x-\int_0^ta(\varphi_s(x))\,ds$ determines all other paths. By \eqref{eq:flowdis} and the weak continuity, this remains true under the bridges with the same functional.

\subsection{A Rice formula}\label{sec:rice}

Let $k=d$ and $h\in C^1(\R^{2d};\R^d)$. For $f\in\mathfrak F$ we define the shooting map $H_f(z)\coloneqq h(z,f_T(z))$, the set $\Rr(f)\coloneqq\{z\in\R^d:H_f(z)=0\}$ of its roots and
\begin{equation}\label{eq:lambdaflow}
\lambda(f,z)\coloneqq|\det\partial_zH_f(z)|=\left|\det\left(\partial_xh(z,f_T(z))+\partial_yh(z,f_T(z))\,\partial_zf_T(z)\right)\right|,
\end{equation}
which is continuous on $\mathfrak F\times\R^d$. We write $H\coloneqq H_\varphi$ and $\Rr\coloneqq\Rr(\varphi)$, so that the solution paths are the paths $\varphi_\cdot(z)$ with $z\in\Rr$. In particular, all roots are counted, wherever they are. A root $z$ is called nondegenerate if $\lambda(\varphi,z)>0$. By \Cref{thm:subst}, every flow solution is a.s.\ one of the solution paths. Solution paths can, however, occur with positive probability when the BVP has no solution (see the text after \Cref{prop:sharp}).

\begin{theorem}[Rice formula]\label{thm:main}
Let $k=d$ and $h\in C^1(\R^{2d};\R^d)$, and let \Cref{ass:dens} hold. Let $O\subset\R^d$ be an open set such that $\partial_yh(x,y)$ is invertible for all $(x,y)\in\M$ with $x\in O$.
\begin{enumerate}[(a)]
\item Almost surely, all roots in $O$ are nondegenerate, and every compact subset of $O$ contains finitely many of them.
\item For all measurable $G\colon\mathfrak F\times\R^d\to[0,\infty)$,
\begin{equation}\label{eq:rice}
\E\Big[\sum_{z\in\Rr\cap O}G(\varphi,z)\Big]=\int_O\ \sum_{y\in\M_x}\frac{p_T(x,y)}{|\det\partial_yh(x,y)|}\,\E^{x\to y}_{\mathfrak F}\left[\lambda(\cdot,x)\,G(\cdot,x)\right]dx .
\end{equation}
\end{enumerate}
\end{theorem}

If $\partial_yh$ is invertible on all of $\M$, one can take $O=\R^d$. Once the bridges of the flow are available, \Cref{thm:main} is an instance of the results of Armentano, Aza\"is and Le\'on \cite[Proposition~2.2 and Theorems~2.1 and~6.1]{ArmentanoAzaisLeon2023} for random fields whose conditional law given the value at one point is continuous in this value. We include a proof, which is short, because our weights depend on the whole flow and because $\partial_yh$ is only assumed to be invertible on $\M$. It rests on the following change of variables.

\begin{lemma}\label{lem:slice}
Let $S,S'\subset\R^d$ be compact sets such that $\partial_yh(x,y)$ is invertible for all $(x,y)\in\M\cap(S\times S')$. There exists $\varepsilon_0>0$ such that, for every continuous function $F\colon S\times\R^d\times\bar B_{\varepsilon_0}\to\R$ that vanishes for $y\notin S'$, the function
\begin{equation*}
\hat F(x,v)\coloneqq\sum_{y:\,h(x,y)=v}\frac{F(x,y,v)}{|\det\partial_yh(x,y)|},\qquad x\in S,\ |v|\le\varepsilon_0,
\end{equation*}
where only the points $y\in S'$ contribute, is continuous on $S\times\bar B_{\varepsilon_0}$. For $x\in S$ and bounded Borel $g$ that vanish outside $\bar B_{\varepsilon_0}$, we have $\int_{\R^d}g(h(x,y))\,F(x,y,h(x,y))\,dy=\int g(v)\,\hat F(x,v)\,dv$.
\end{lemma}

\begin{proof}
By compactness there exists $\varepsilon_0>0$ such that $\partial_yh$ is invertible on $\{(x,y)\in S\times S':|h(x,y)|\le\varepsilon_0\}$. Let $x_0\in S$ and $|v_0|\le\varepsilon_0$. The points $y\in S'$ with $h(x_0,y)=v_0$ are isolated, and we denote them by $y_1,\dots,y_N$. By the implicit function theorem, the equation $h(x,y)=v$ has for $(x,v)$ near $(x_0,v_0)$ exactly one solution $y_i(x,v)$ near $y_i$, which is continuous in $(x,v)$, and by the compactness of $S'$ there are no other solutions in $S'$. Since $F$ is continuous and vanishes for $y\notin S'$, this shows that $\hat F$ is continuous at $(x_0,v_0)$. The last claim is the area formula \cite[Theorem~3.2.3]{Federer1969}.
\end{proof}

\begin{proof}[Proof of \Cref{thm:main}]
(a) Let $(x_0,y_0)\in\M$ with $x_0\in O$. By the implicit function theorem there exist bounded open neighborhoods $U$ of $x_0$ and $U'$ of $y_0$ and a map $\eta\in C^1(U;\R^d)$ with bounded values such that, for $(x,y)\in U\times U'$, $h(x,y)=0$ if and only if $y=\eta(x)$. The random field $\varphi_T(z)-\eta(z)$, $z\in U$, has at $z$ the density $v\mapsto p_T(z,\eta(z)+v)$, which is bounded for $z\in U$ and $|v|\le1$. By \cite[Proposition~2.2]{ArmentanoAzaisLeon2023}, a.s.\ none of its zeros is degenerate. If $z\in U$ is a root of $H$ with $\varphi_T(z)\in U'$, then it is a zero of this field, whose derivative at $z$ is $J_T(z)-\partial\eta(z)=\partial_yh(z,\varphi_T(z))^{-1}\,\partial_zH(z)$. Hence $z$ is nondegenerate as a root of $H$. Countably many of the sets $U\times U'$ cover $\M\cap(O\times\R^d)$, and the first claim follows. The second one holds because nondegenerate roots are isolated.

(b) Let $\chi\colon O\to[0,1]$ and $\varrho\colon\R^d\to[0,1]$ be continuous with compact supports $S$ and $S'$, and let $\varepsilon_0$ be as in \Cref{lem:slice}. For $j\in\mathbb N$ let $\tau_j\colon[0,\infty)\to[0,1]$ be continuous functions that vanish on $[0,\frac1j]\cup[2j,\infty)$ and increase to $\mathbf 1_{(0,\infty)}$ as $j\to\infty$. We first assume that $G$ is continuous with values in $[0,1]$ and define, for $f\in\mathfrak F$ and $v\in\R^d$,
\begin{equation*}
N^G_v(f)\coloneqq\sum_{z:\,H_f(z)=v}\chi(z)\,\varrho(f_T(z))\,\tau_j(\lambda(f,z))\,G(f,z),\qquad N_v\coloneqq N^1_v .
\end{equation*}
Only points $z\in S$ with $\lambda(f,z)\ge\frac1j$ contribute to these sums. They form a compact set of isolated points, so that the sums are finite, and by the implicit function theorem $N^G_v(f)$ is continuous in $(f,v)$, as in the proof of \Cref{lem:slice}. For $M\in\mathbb N$ let $\kappa_M(s)\coloneqq\min\{1,(2-s/M)^+\}$, so that $N^G_v\kappa_M(N_v)\le2M$. The number of roots is truncated in a similar way in \cite{ArmentanoAzaisLeon2023}. Let $g$ be continuous with compact support in $B_{\varepsilon_0}$. By the area formula for the map $H$, by \eqref{eq:flowdis}, and by \Cref{lem:slice}, we obtain
\begin{align*}
&\int g(v)\,\E\left[N^G_v(\varphi)\,\kappa_M(N_v(\varphi))\right]dv\\
&\qquad=\int_O\chi(x)\,\E\left[g(H(x))\,\varrho(\varphi_T(x))\,(\lambda\,\tau_j(\lambda)\,G)(\varphi,x)\,\kappa_M(N_{H(x)}(\varphi))\right]dx\\
&\qquad=\int g(v)\int_O\chi(x)\sum_{y:\,h(x,y)=v}\frac{\varrho(y)\,p_T(x,y)}{|\det\partial_yh(x,y)|}\,F(x,y,v)\,dx\,dv,
\end{align*}
where $F(x,y,v)\coloneqq\E^{x\to y}_{\mathfrak F}[(\lambda\,\tau_j(\lambda)\,G)(\cdot,x)\,\kappa_M(N_v)]$. This function is bounded by $2j$, and it is continuous by \Cref{lem:jacbridge}. By \Cref{lem:slice} and dominated convergence, both $\E[N^G_v\kappa_M(N_v)]$ and the inner integral on the right-hand side are therefore continuous in $v\in B_{\varepsilon_0}$. Since $g$ is arbitrary, they coincide for $v=0$. We now let $M\to\infty$, then $j\to\infty$, and finally let $\chi$ and $\varrho$ increase to $1$ on $O$ and on $\R^d$. By monotone convergence and (a), we arrive at \eqref{eq:rice} for continuous $G$. For fixed $\chi$ and $\varrho$, both sides are finite measures in $G$ by \Cref{lem:jacbridge}(iii), so that the formula extends to measurable $G\ge0$.
\end{proof}

We next consider the expected number of solution paths, which also contains some information on the BVP itself. Here and below we regard functions of $(X,\Jb)\in\Cc\times\R^{d\times d}$ as functions on $\mathfrak F\times\R^d$ by means of $(f,x)\mapsto(f_\cdot(x),\partial_zf_T(x))$, so that $\lambda=|\det(\partial_xh(X_0,X_T)+\partial_yh(X_0,X_T)\Jb)|$.

\begin{corollary}[number of solution paths]\label{cor:rice}
Under the assumptions of \Cref{thm:main}, we have for all Borel sets $B\subset O$
\begin{equation}\label{eq:count}
\E\left[\#(\Rr\cap B)\right]=\int_B\sum_{y\in\M_x}\frac{p_T(x,y)}{|\det\partial_yh(x,y)|}\,\hat\E^{x\to y}[\lambda]\,dx .
\end{equation}
Now let $O=\R^d$. If $\E[\#\Rr]<1$, then the BVP has no flow solution. If the BVP has a flow solution, then there is more than one solution path with probability at most $\E[\#\Rr]-1$.
\end{corollary}

\begin{proof}
Formula \eqref{eq:count} is \eqref{eq:rice} with $G(f,x)=\mathbf 1\{x\in B\}$. If a flow solution exists, then $\#\Rr\ge1$ a.s.\ by \Cref{thm:subst}, and both claims follow from $\mathbf 1\{\#\Rr\ge2\}\le\#\Rr-1$.
\end{proof}

In the next example the expected number even determines the law of the number.

\begin{proposition}[one or three solutions]\label{cor:three}
Let $d=n=2$, $a\equiv0$, $\sigma\equiv I_2$ and $h(x,y)=x+\alpha\,(\tanh y_2,\tanh y_1)$ with $\alpha>1$. Almost surely there are exactly one or three solution paths, and there are three of them with probability $\frac12(\E[\#\Rr]-1)>0$, where
\begin{equation}\label{eq:three}
\E[\#\Rr]=\int_{\R^2}\Big|1-\frac{\alpha^2}{\cosh^2y_1\cosh^2y_2}\Big|\,\exp\Big(-\frac{|y+\alpha(\tanh y_2,\tanh y_1)|^2}{2T}\Big)\,\frac{dy}{2\pi T} .
\end{equation}
\end{proposition}

\begin{proof}
Note that $\partial_yh$ is invertible everywhere. Writing $W_T=(w_1,w_2)$, we see that $z$ is a root of $H$ if and only if $z_2=-\alpha\tanh(z_1+w_1)$ and $z_1=F(z_1)$, where $F(s)\coloneqq\alpha\tanh(\alpha\tanh(s+w_1)-w_2)$ is increasing and bounded, and that $\det\partial_zH(z)=1-F'(z_1)$ at every root. The function $\tanh$ has a negative Schwarzian derivative, and hence so has $F$. At every critical point of $F'$ we thus have $F'''<0$, which implies that $F'$ has only one critical point, that $F'(s)=1$ has at most two solutions and that $F$ has at most three fixed points. By \Cref{thm:main}(a) they are a.s.\ nondegenerate, and since $F$ is bounded, their number is then odd. This proves the first claim and the formula for the probability of three solution paths. For $W_T=0$ we have $F(0)=0$ and $F'(0)=\alpha^2>1$, so that $F(s)-s$ changes its sign three times. This remains true for $W_T$ close to $0$, and therefore the probability is positive. Finally, we obtain \eqref{eq:three} from \eqref{eq:count} with $B=\R^2$ by the substitution $x=-\alpha(\tanh y_2,\tanh y_1)$, since $\lambda=|1-|\det\partial_yh||$.
\end{proof}

For $\alpha=2$ and $T=\frac12$, a quadrature of \eqref{eq:three} yields $\E[\#\Rr]=2.344$, so that there are three solution paths with probability $0.672$.

If $G$ also depends on the other roots of $H_f$, then \eqref{eq:rice} describes several solution paths together. In terms of point processes, it identifies the Palm distribution of the solution paths, i.e.~the law of the flow seen from a typical one; see \cite{Zahle1984} for level sets of random fields. Rice formulas of higher order would instead use the joint density of the values $\varphi_T(z_1),\dots,\varphi_T(z_r)$ of the flow at several points, which does not exist for constant coefficients.

\begin{corollary}[several solution paths]\label{cor:several}
Under the assumptions of \Cref{thm:main}, let $r\ge2$, and let $F\colon\mathfrak F\times(\R^d)^r\to[0,\infty)$ be measurable. Then
\begin{multline*}
\E\Big[\sum_{z_1,\dots,z_r}F(\varphi,z_1,\dots,z_r)\Big]\\
=\int_O\sum_{y\in\M_x}\frac{p_T(x,y)}{|\det\partial_yh(x,y)|}\,\E^{x\to y}_{\mathfrak F}\Big[\lambda(f,x)\sum_{z_2,\dots,z_r}F(f,x,z_2,\dots,z_r)\Big]dx ,
\end{multline*}
where the sum on the left runs over distinct points of $\Rr\cap O$, the sum on the right over distinct points of $(\Rr(f)\cap O)\setminus\{x\}$, and $f$ denotes the flow under $\Prob^{x\to y}_{\mathfrak F}$. Let $S$ be a measurable rule that selects one point $S(A)\in A$ of every nonempty finite set $A\subset\R^d$, and let $\Rr\cap O$ be a.s.\ finite. Then the law of the selected solution path $\varphi_\cdot(S(\Rr\cap O))$ on $\{\Rr\cap O\ne\emptyset\}$ is given by \eqref{eq:rice} with $G(f,x)=\mathbf 1\{S(\Rr(f)\cap O)=x\}$ times a function of $f_\cdot(x)$.
\end{corollary}

\begin{proof}
We apply \eqref{eq:rice} with $G$ equal to the inner sum, respectively to the function in the last claim, where $\Rr(f)$ is replaced by the set $\Rr'(f)$ of the points $z\in\Rr(f)$ with $\lambda(f,z)>0$. The set $\{(f,z):z\in\Rr'(f)\}$ is Borel and has countable sections, so that $G$ is measurable by the Lusin-Novikov theorem. By \Cref{thm:main}(a) we have $\Rr'(\varphi)\cap O=\Rr\cap O$ a.s., and by \eqref{eq:rice}, applied to the indicator of $\{\Rr'(f)\cap O\ne\Rr(f)\cap O\}$, the same holds under $\Prob^{x\to y}_{\mathfrak F}$ on $\{\lambda(f,x)>0\}$ for a.e.\ $x\in O$ and all $y\in\M_x$. Note that this set is Borel, because $O$ is a countable union of compact sets.
\end{proof}

\subsection{The conditioned law and its guided equation}\label{sec:guided}

We now start \eqref{eq:sde} from a prior and identify the conditioned law. For this we impose a condition on the prior density $m$ and on $h$.

\begin{assumption}\label{ass:h}
$m$ is a continuous probability density on $\R^d$ with compact support $K_m$, and $h\in C^1(\R^{2d};\R^d)$. The matrix $\partial_yh(x,y)$ is invertible for all $(x,y)\in\M$ with $x\in K_m$, the set $\{(x,y):x\in K_m,\ |h(x,y)|\le\varepsilon\}$ is bounded for some $\varepsilon>0$, and there exists $(x,y)\in\M$ with $m(x)>0$.
\end{assumption}

Under this assumption the slice $\M_x$ is finite for $x\in K_m$. For $x\in K_m$, $t\in[0,T)$ and $z\in\R^d$, we let
\begin{equation}\label{eq:u}
u(x;t,z)\coloneqq\sum_{y\in\M_x}\frac{p_{T-t}(z,y)}{|\det\partial_yh(x,y)|},\quad w(x)\coloneqq u(x;0,x),\quad \Zn\coloneqq\int_{K_m}m(x)w(x)\,dx,
\end{equation}
set $u(x;t,z)\coloneqq0$ for $x\notin K_m$ and $q(x)\coloneqq m(x)w(x)/\Zn$, and define the probability measure $\hat Q$ on $\Cc\times\R^{d\times d}$ by
\begin{equation}\label{eq:Qhat}
\hat Q(B)\coloneqq\frac1\Zn\int_{K_m}m(x)\sum_{y\in\M_x}\frac{p_T(x,y)}{|\det\partial_yh(x,y)|}\,\hat\Prob^{x\to y}(B)\,dx .
\end{equation}
We denote by $Q$ the law of the path $X$ under $\hat Q$. That is, $X_0$ has the density $q$ under $Q$, and given $X_0=x$ the path is the bridge to the point $y\in\M_x$ chosen with probability proportional to $p_T(x,y)/|\det\partial_yh(x,y)|$. From now on we take $U=u$ and the initial density $q$ in \eqref{eq:guided}.

\begin{theorem}[conditioned law]\label{prop:tube}
Let $k=d$, and let \Cref{ass:dens,ass:h} hold.
\begin{enumerate}[(a)]
\item We have $\Zn\in(0,\infty)$ and $Q_\varepsilon\Rightarrow Q$ as $\varepsilon\downarrow0$, so that $Q$ is the conditioned law of \Cref{sec:conditioned}. For $t<T$, $Q_\varepsilon\to Q$ in total variation on $\F_t$, and
\begin{equation}\label{eq:htrans}
\left.\frac{dQ}{d\Prob_{\mu_0}}\right|_{\F_t}=\frac{u(X_0;t,X_t)}{\Zn}.
\end{equation}
\item The guided equation \eqref{eq:guided} has a weak solution, and it is unique in law. For every weak solution, $X_T\coloneqq\lim_{t\uparrow T}X_t$ exists, $h(X_0,X_T)=0$ a.s., and the law of $(X_t)_{t\in[0,T]}$ is $Q$.
\item For all measurable $\Phi\colon\Cc\times\R^{d\times d}\to[0,\infty)$,
\begin{equation}\label{eq:main}
\E\Big[\sum_{z\in\Rr,\ m(z)>0}\frac{m(z)}{|\det\partial_zH(z)|}\,\Phi\left(\varphi_\cdot(z),J_T(z)\right)\Big]=\Zn\,\E_{\hat Q}\left[\Phi\,\mathbf 1\{\lambda>0\}\right].
\end{equation}
\item Suppose that there exists $c_*>0$ such that, a.s., $H$ is a $C^1$-diffeomorphism of $\R^d$ with $|\det\partial_zH|\ge c_*$. Then $\hat Q(\lambda=0)=0$, the BVP has a unique flow solution $X^*=\varphi_\cdot(\zeta^*)$, and
\begin{equation*}
\frac{dQ}{d\Lw(X^*)}(X)=\frac{m(X_0)\,\ell(X)}{\Zn},\qquad \ell(X^*)\coloneqq\E\left[|\det\partial_zH(\zeta^*)|^{-1}\,\middle|\,X^*\right].
\end{equation*}
\end{enumerate}
\end{theorem}

\begin{proof}
(a) Let $S'$ be a compact neighborhood of the bounded set of all $y$ for which there exists $x\in K_m$ with $|h(x,y)|\le\varepsilon$, with $\varepsilon$ as in \Cref{ass:h}, and let $\varrho$ be a continuous function with support in $S'$ that equals one on this set. For bounded continuous $\Phi$ on $\Cc$, we apply \Cref{lem:slice} with $S=K_m$ and $F(x,y,v)=\varrho(y)\,p_T(x,y)\,\E^{x\to y}[\Phi]$, which is continuous by \Cref{lem:jacbridge}. For small $\varepsilon$ we obtain
\begin{equation*}
\frac{\E_{\mu_0}[\Phi\,\mathbf 1_{E_\varepsilon}]}{|B_\varepsilon|}=\frac{1}{|B_\varepsilon|}\int_{B_\varepsilon}\int_{K_m}m(x)\,\hat F(x,v)\,dx\,dv\longrightarrow\int_{K_m}m(x)\,\hat F(x,0)\,dx=\Zn\,\E_Q[\Phi].
\end{equation*}
For $\Phi\equiv1$ this shows that $\Zn<\infty$. By the implicit function theorem $\M_x$ is not empty for $x$ in a neighborhood of a point with $m(x)>0$, so that $\Zn>0$, and we conclude that $Q_\varepsilon\Rightarrow Q$. Formula \eqref{eq:htrans} is a consequence of \eqref{eq:Qhat} and \eqref{eq:bridgedens}. By the Markov property, the density of $Q_\varepsilon$ with respect to $\Prob_{\mu_0}$ on $\F_t$ is $v_\varepsilon(X_0,X_t)/\Prob_{\mu_0}(E_\varepsilon)$ with $v_\varepsilon(x,z)\coloneqq\int\mathbf 1\{|h(x,y)|\le\varepsilon\}\,p_{T-t}(z,y)\,dy$. Applying \Cref{lem:slice} once more, we see that $v_\varepsilon(x,z)/|B_\varepsilon|\to u(x;t,z)$ for $x\in K_m$. Since the densities converge a.s.\ and are all probability densities, they converge in $L^1(\Prob_{\mu_0})$ by Scheff\'e's lemma.

(b) If $w(x)>0$, then $u(x;\cdot,\cdot)$ is a finite positive combination of the functions $(t,z)\mapsto p_{T-t}(z,y)$, $y\in\M_x$, which are smooth and positive on $[0,T)\times\R^d$ and solve the backward equation. We let $X_0\sim m$ be independent of $W$ and set $X=\varphi_\cdot(X_0)$. By It\^o's formula, the process $D_t\coloneqq u(X_0;t,X_t)/\Zn$ is a nonnegative local martingale on $[0,T)$ with $\E[D_t]=1$ by \eqref{eq:htrans}, and therefore $D$ is a martingale. For $t_1<T$, Girsanov's theorem under $D_{t_1}\cdot\Prob$ yields a weak solution of \eqref{eq:guided} on $[0,t_1]$, whose path has law $Q|_{\F_{t_1}}$, and these solutions are consistent in $t_1$. For every initial value with $w(x)>0$, the drift of \eqref{eq:guided} is locally Lipschitz in $z$, uniformly on $[0,t_1]$. The law of a weak solution stopped at the exit time from a ball $B_R$ is therefore unique, and the probability of an exit before $t_1$ is $Q(\sup_{t\le t_1}|X_t|\ge R)$, which tends to zero as $R\to\infty$. This proves uniqueness in law. Under $Q$ the paths are continuous on $[0,T]$ and end in $\M_{X_0}$, which implies the statements about $X_T$.

(c) We apply \eqref{eq:rice} with $O=\{m>0\}$ to the function
\begin{equation*}
G(f,x)=m(x)\,\Phi\left(f_\cdot(x),\partial_zf_T(x)\right)\lambda(f,x)^{-1}\,\mathbf 1\{\lambda(f,x)>0\}.
\end{equation*}

(d) Let $x\in K_m$. The set $\{f\in\mathfrak F:\lambda(f,x)\ge c_*\}$ is closed and contains $\varphi$ a.s. By \eqref{eq:flowdis} it has probability one under $\Prob^{x\to y}_{\mathfrak F}$ for a.e.\ $y$, and then for all $y$ by weak continuity. Hence $\hat Q(\lambda=0)=0$. The only root $\zeta^*$ of $H$ is measurable as in the proof of \Cref{thm:uniq}, so that $X^*$ is the unique flow solution, and \eqref{eq:main} becomes $\E[\Phi(X^*)\,m(X^*_0)\,|\det\partial_zH(\zeta^*)|^{-1}]=\Zn\,\E_Q[\Phi]$ for functions $\Phi$ of the path. This is the stated density.
\end{proof}

For functions $\Phi$ of the path, \eqref{eq:main} shows that the weighted solution paths recover the conditioned law on average, except for its part on $\{\lambda=0\}$, which corresponds to no solution path. We call this part the defect. In particular,
\begin{equation}\label{eq:ineq}
\E\Big[\sum_{z\in\Rr,\ m(z)>0}\frac{m(z)}{|\det\partial_zH(z)|}\,\Phi\left(\varphi_\cdot(z)\right)\Big]\le\Zn\,\E_Q[\Phi]
\end{equation}
for all measurable $\Phi\colon\Cc\to[0,\infty)$, with equality for all $\Phi$ if and only if $\hat Q(\lambda=0)=0$. In that case $Q$ is obtained by reweighting the noise by the total weight $\Theta$ of the solution paths, which is $\Zn^{-1}$ times the sum in \eqref{eq:ineq} for $\Phi\equiv1$, and by choosing one of them with probability proportional to its weight. Note that the weights are large when two roots are close to each other. In fact, \eqref{eq:rice} with $G=m^2\lambda^{-2}\mathbf 1\{\lambda>0\}$ yields $\E[\Theta^2]\ge\Zn^{-1}\,\E_{\hat Q}[m(X_0)\lambda^{-1}\mathbf 1\{\lambda>0\}]$, which is infinite for the equation of \Cref{cor:three} if $\lambda$ vanishes at a point $x$ with $m(x)>0$. In that case, a direct simulation of the solution paths has infinite variance.

When the noise is additive, $J_T(z)$ is a functional of the path, and an identity like \eqref{eq:main} also follows from the change of variables formula with multiplicity on Wiener space \cite[Theorem~3.5.2]{UstunelZakai2000}, since the solutions are the preimages of a shift of the Wiener path whose Carleman-Fredholm determinant is a multiple of $\det\partial_zH$ \cite[Theorem~3.1 and Lemma~3.5]{NualartPardoux1991}. For multiplicative noise this route is available for $d=n=1$ if $\sigma$ has no zeros, after a change of variables \cite{DonatiMartin1991,AlabertFerranteNualart1995}, but not in general for $d\ge2$.

For linear SDEs with affine conditions, the solution is unique and all laws are explicit. The conditioned law under a flat prior is then the law of the solution, in the following sense.

\begin{proposition}[linear SDEs]\label{prop:linear}
Consider $dX_t=AX_t\,dt+B\,dW_t$ with the condition $h_0X_0+h_TX_T=c$, where $A,h_0,h_T\in\R^{d\times d}$, $B\in\R^{d\times n}$ and $c\in\R^d$. Assume that $K_T\coloneqq\int_0^Te^{sA}BB^{\top}e^{sA^{\top}}ds$, $h_T$ and $C\coloneqq h_0+h_Te^{TA}$ are invertible, and let $y_x\coloneqq h_T^{-1}(c-h_0x)$. Then the BVP has a unique solution $X^{\mathrm{op}}$, and for all measurable $\Phi\colon\Cc\to[0,\infty)$,
\begin{equation}\label{eq:linlaw}
\E\left[\Phi(X^{\mathrm{op}})\right]=|\det C|\int_{\R^d}\frac{p_T(x,y_x)}{|\det h_T|}\,\E^{x\to y_x}[\Phi]\,dx .
\end{equation}
If $\Phi$ is bounded and continuous, then
\begin{equation}\label{eq:linlimit}
\E\left[\Phi(X^{\mathrm{op}})\right]=\lim_{\varepsilon\downarrow0}\frac{\int_{\R^d}\E\left[\Phi(\varphi_\cdot(x))\,\mathbf 1\{|H(x)|\le\varepsilon\}\right]dx}{\int_{\R^d}\Prob\left(|H(x)|\le\varepsilon\right)dx} .
\end{equation}
For every continuous probability density $m$ with compact support, the conditioned law $Q$ has the density $m(X_0)/(|\det C|\,\Zn)$ with respect to the law of $X^{\mathrm{op}}$.
\end{proposition}

\begin{proof}
The transition densities are Gaussian and \Cref{ass:dens} holds. The shooting map is affine with $\partial_zH=C$. It has a single root $\zeta^*$, and by \Cref{rem:allsol} the process $X^{\mathrm{op}}\coloneqq\varphi_\cdot(\zeta^*)$ is the only solution, namely that of \cite{OconePardoux1989linear}. Hence \eqref{eq:linlaw} is \eqref{eq:rice} with $O=\R^d$ and $G(f,x)=\Phi(f_\cdot(x))$. Since $H(x)=C(x-\zeta^*)$, the substitution $v=H(x)$ shows that $|B_\varepsilon|^{-1}\int_{\R^d}\Phi(\varphi_\cdot(x))\,\mathbf 1\{|H(x)|\le\varepsilon\}\,dx$ is the average of $\Phi(\varphi_\cdot(\zeta^*+C^{-1}v))/|\det C|$ over $v\in B_\varepsilon$, which is bounded and converges to $\Phi(X^{\mathrm{op}})/|\det C|$ as $\varepsilon\downarrow0$. We take expectations, also for $\Phi\equiv1$, and obtain \eqref{eq:linlimit}. The last claim follows from \eqref{eq:Qhat} and \eqref{eq:linlaw}, because $X_0=x$ a.s.\ under $\Prob^{x\to y_x}$.
\end{proof}

In the sense of \eqref{eq:linlimit}, the law of $X^{\mathrm{op}}$ is the conditioned law under the flat prior $m\equiv1$, whereas by the last claim no prior density with compact support leads to this law. For $h_0=I_d$, $h_T=-I_d$ and $c=0$ this is the periodic process of \cite{Kwakernaak1975}, and \eqref{eq:linlaw} with $\Phi\equiv1$ reads $\int_{\R^d}p_T(x,x)\,dx=|\det(I_d-e^{TA})|^{-1}$. For $d=1$ its description as a mixture of bridges can be found in \cite[Section~5]{RoellyThieullen2002}, and its guided equation is the one of Recoules \cite{Recoules1986}.

\subsection{The defect}\label{sec:verif}

By \eqref{eq:main} there is no defect if and only if $\hat\Prob^{x\to y}(\lambda=0)=0$ for a.e.\ $x$ with $m(x)>0$ and all $y\in\M_x$. For constant coefficients, this can be read off from the function $h$.

\begin{proposition}[constant coefficients]\label{prop:const}
Let $a$ and $\sigma$ be constant with $\Sigma$ invertible, let \Cref{ass:h} hold, and let $\Delta(x,y)\coloneqq\det(\partial_xh(x,y)+\partial_yh(x,y))$. Then, for all measurable $\Phi\colon\Cc\to[0,\infty)$,
\begin{equation}\label{eq:constformula}
\begin{aligned}
&\E\Big[\sum_{z\in\Rr,\ m(z)>0}\frac{m(z)}{|\det\partial_zH(z)|}\,\Phi\left(\varphi_\cdot(z)\right)\Big]\\
&\qquad=\int_{K_m}m(x)\sum_{y\in\M_x,\ \Delta(x,y)\ne0}\frac{p_T(x,y)}{|\det\partial_yh(x,y)|}\,\E^{x\to y}[\Phi]\,dx .
\end{aligned}
\end{equation}
There is no defect if and only if the fold set $\{x:m(x)>0,\ \Delta(x,y)=0\text{ for some }y\in\M_x\}$ is a Lebesgue null set.
\end{proposition}

\begin{proof}
The flow is $\varphi_t(z)=z+ta+\sigma W_t$, so that $J_T\equiv I_d$. Under $\hat\Prob^{x\to y}$ we therefore have $\Jb=I_d$ and $\lambda=|\Delta(x,y)|$ a.s., and \eqref{eq:constformula} follows from \eqref{eq:main} and \eqref{eq:Qhat}. The defect is the part of $\hat Q$ for which $\Delta(X_0,X_T)=0$, and it vanishes if and only if the fold set is a null set, since $p_T>0$.
\end{proof}

\begin{example}[loops and folds]\label{ex:loops}
Let $a$ and $\sigma$ be constant with $\Sigma$ invertible. For the periodic condition $h(x,y)=x-y$ we have $\Delta\equiv0$, and the defect is total. The conditioned law $Q$ is the mixture over $x\sim m$ of the bridges from $x$ to $x$, although there is a.s.\ no solution path. For a partial defect, let $d=1$, $a=0$, $\sigma=1$ and $h(x,y)=x-g(y)$, where $g$ is an increasing diffeomorphism of $\R$ onto $(-2,2)$ with $g(y)=y$ for $|y|\le1$ and $g'(y)<1$ for $|y|>1$, and let $m$ be positive exactly on $(-R,R)$ for some $R\in(1,2)$. Then the fold set is $[-1,1]$, and the paths of $Q$ that start there are loops and correspond to no solution path.
\end{example}

In general, $\lambda$ depends on the Jacobian of the flow. The next theorem excludes a defect if the diffusion and this Jacobian together satisfy H\"ormander's condition. For the direction of a tangent vector instead of the Jacobian, such a condition is used in \cite{DolgopyatKaloshinKoralov2004}. Since the Jacobian can be restricted to a smaller set of matrices, for example to diagonal matrices or to matrices with a given determinant, we state this condition relative to a linear space $\mathfrak g$ of matrices. Recall that $\mathfrak L$ is the Lie algebra of vector fields defined before \Cref{prop:wider}.

\begin{theorem}[no defect]\label{thm:nonatomic}
Let $k=d$ and $h\in C^1(\R^{2d};\R^d)$, and let \Cref{ass:dens} hold. Let $\mathfrak g\subset\R^{d\times d}$ be a linear space that is closed under commutators and contains $\partial\sigma_j(z)$ and $\partial a(z)-\beta I_d$ for all $z\in\R^d$, all $j$ and some constant $\beta\in\R$. Suppose that $I_d\in\mathfrak g$, or that $d\ge2$ and $\mathfrak g=\{M:\tr M=0\}$. Let $x\in\R^d$ be a point at which
\begin{equation}\label{eq:span}
\text{the vectors}\ (v(x),\partial v(x)),\ v\in\mathfrak L,\ \text{span}\ \R^d\times\mathfrak g .
\end{equation}
Then $\hat\Prob^{x\to y}(\lambda=0)=0$ for all $y$ such that $\partial_yh(x,y)$ is invertible. For $d=1$ it suffices that \eqref{eq:span} holds at points arbitrarily close to $x$, and for constant $\sigma$ this means that $a$ is affine on no neighborhood of $x$.
\end{theorem}

\begin{proof}
Let $t=T/2$, and let $\mathcal G$ be the connected Lie group of matrices with the Lie algebra $\mathfrak g$, equipped with its Haar measure. The matrices $e^{-\beta s}J_s(z)$ solve a linear Stratonovich equation with coefficients in $\mathfrak g$, so that $J_s(z)\in e^{\beta s}\mathcal G$ for all $s$, a.s. We first show that the law of $(\varphi_t(x),e^{-\beta t}J_t(x))$ on $\R^d\times\mathcal G$ is absolutely continuous. For a vector field $v$ on $\R^d$ with $\partial v(z)\in\mathfrak g$ for all $z$, let $\tilde v(z,M)\coloneqq(v(z),\partial v(z)M)$. The process $(\varphi_s(x),e^{-\beta s}J_s(x))$ starts at $(x,I_d)$ and solves the Stratonovich equation on $\R^d\times\mathcal G$ with the diffusion fields $\tilde\sigma_j$ and the drift $\tilde a-(0,\beta M)$. Since $[\tilde v,\tilde w]=\widetilde{[v,w]}$ and the field $(0,\beta M)$ commutes with all $\tilde v$, \eqref{eq:span} is H\"ormander's condition for this equation at its starting point. By H\"ormander's theorem \cite[Theorem~2.3.2]{Nualart2006} in a chart around $(x,I_d)$, the law of the process at a small time $s$, restricted to the event that it has not left the chart before $s$, is absolutely continuous. This property is preserved up to time $t$, since the flow of the equation from $s$ to $t$ is independent of $\F^W_s$ and consists of diffeomorphisms. Letting $s\downarrow0$, we obtain the claim. For $d=1$ we apply this at the time when $\varphi_\cdot(x)$ hits a point $x'$ at which \eqref{eq:span} holds. As $x'\to x$, the probability that this happens before $t$ tends to one, since $\sigma(x)\ne0$ by the positivity of the transition density.

We now set $A=\partial_xh(x,y)$ and $B=\partial_yh(x,y)$, so that $\lambda=|\det(A+B\Jb)|$ under $\hat\Prob^{x\to y}$. By \eqref{eq:jacmarkov},
\begin{equation*}
\hat\Prob^{x\to y}(\lambda=0)=\int_{\R^d}\frac{p_t(x,c)\,p_t(c,y)}{p_T(x,y)}\iint\mathbf 1\{\det(A+B\Jb_2\Jb_1)=0\}\,d\hat\Prob^{x\to c;t}\,d\hat\Prob^{c\to y;t}\,dc .
\end{equation*}
By the first part of the proof and \eqref{eq:flowdis}, for a.e.\ $c$ the law of $e^{-\beta t}\Jb_1$ under $\hat\Prob^{x\to c;t}$ is absolutely continuous on $\mathcal G$. By \eqref{eq:dual}, applied to the indicator of the complement of $e^{\beta t}\mathcal G$, we have $\Jb_2\in e^{\beta t}\mathcal G$ a.s.\ under $\hat\Prob^{c\to y;t}$ for a.e.\ $c$, since the Jacobian of the backward flow solves an equation of the same form. It remains to show that, for $N\in\mathcal G$, the zeros of $M\mapsto\det(A+e^{\beta T}BNM)$ form a null set in $\mathcal G$. As this function is real analytic on a connected group and $N\mathcal G=\mathcal G$, it suffices to find $M\in\mathcal G$ with $\det(A+e^{\beta T}BM)\ne0$. If $I_d\in\mathfrak g$, we take $M=e^sI_d$ with $s$ large. Otherwise $\mathcal G$ is the group of matrices with determinant one, and we let $C\coloneqq e^{-\beta T}B^{-1}A$. For $C=0$ there is nothing to show. For $C\ne0$ there exist $g,g'\in\mathcal G$ such that the last diagonal entry $\gamma$ of $gCg'$ is not zero, and for $D_s\coloneqq\mathrm{diag}(s,\dots,s,s^{1-d})$ we have $\det(C+g^{-1}D_sg'^{-1})=\det(gCg'+D_s)=\gamma s^{d-1}+O(s^{d-2})$ as $s\to\infty$, which is not zero for large $s$.
\end{proof}

If the coefficients are real analytic and \eqref{eq:span} holds at one point, then it holds at almost every point, and there is no defect for any prior. For constant invertible $\sigma$ and $\mathfrak g=\R^{d\times d}$, \eqref{eq:span} holds at every point if $a$ is real analytic and the functions $1$ and $\partial_la^i$, $i,l\le d$, are linearly independent, since $\mathfrak L$ then contains all partial derivatives of $a$. For $d\ge2$ it does not suffice that $a$ is affine on no open set. Indeed, for $d=2$, $\sigma=I_2$ and $a(x)=(\sin x_1,0)$ the Jacobian of the flow has the eigenvalue $1$, and $\lambda=0$ identically for the periodic condition. 

The proof uses the alternative for $\mathfrak g$ only to find a matrix $M\in\mathcal G$ with $\det(A+e^{\beta T}BM)\ne0$. The theorem therefore remains true if $\{Mw:M\in\mathfrak g\}=\R^d$ for all $w\ne0$, since then the pairs $(w,M)$ with $|w|=1$, $M\in\mathcal G$ and $(A+e^{\beta T}BM)w=0$ form a manifold of dimension $\dim\mathcal G-1$. An example is the symplectic Lie algebra, which contains the matrices $\partial a(z)-\beta I_d$ for Langevin equations with a gradient force and uniform friction.

We now give three examples without a defect.

\begin{example}[nonlinear drift]\label{ex:nonlinear}
Let $d=n=1$, $\sigma\equiv1$ and $a(x)=\delta\sin x$ with $\delta\ne0$. Since $a$ is affine on no open interval, there is no defect for any $h$ and prior that satisfy \Cref{ass:h}. We consider $h(x,y)=x-\alpha\tanh y$ with $\alpha>1$. For small $|\delta|$ and $|W_T|$, the shooting map is close in $C^1([-\alpha,\alpha])$ to $z\mapsto z-\alpha\tanh z$, which has three nondegenerate zeros. For small $|\delta|$ there are thus at least three solution paths with positive probability.
\end{example}

\begin{example}[multiplicative noise]\label{ex:mult}
Let $d=n=2$, let $a^i$ depend only on $x_i$, and let
\begin{equation*}
\sigma(x)=\begin{pmatrix}1&s_1\\s_2&1\end{pmatrix},\qquad s_i\coloneqq\kappa\sin x_i,\quad s_i'\coloneqq\kappa\cos x_i,\quad i=1,2,\qquad0<|\kappa|<1 .
\end{equation*}
We take for $\mathfrak g$ the space of diagonal matrices. The bracket $w\coloneqq[\sigma_1,\sigma_2]$ equals $(s_1',-s_2')$, and we find that $\sigma_1-[\sigma_2,w]=(1+\kappa^2)e_1$ and $\sigma_2+[\sigma_1,w]=(1+\kappa^2)e_2$ with the standard basis $e_1,e_2$. Thus $\mathfrak L$ contains the constant fields $e_1$ and $e_2$. It also contains $\sigma_2-e_2=(s_1,0)$ and $[e_1,\sigma_2]=(s_1',0)$, whose derivatives are $\mathrm{diag}(s_1',0)$ and $\mathrm{diag}(-s_1,0)$, and the corresponding fields for the second coordinate. Since $s_i$ and $s_i'$ do not vanish simultaneously, \eqref{eq:span} holds at every point.
\end{example}

\begin{example}[damped pendulum]\label{ex:pendulum}
Consider $dX_t=V_t\,dt$, $dV_t=-(\sin X_t+\frac12V_t)\,dt+s\,dW_t$ with $s>0$. The transition density is positive by \Cref{prop:additive}, and we take $\mathfrak g=\{M:\tr M=0\}$ and $\beta=-\frac14$. Here $\mathfrak L$ contains the fields $(0,1)$ and $(1,-\frac12)$, hence $(1,0)$. Let $E\coloneqq(0,\sin x)$ and $F\coloneqq(0,\cos x)$. For the drift $a(x,v)=(v,-\sin x-\frac12v)$ we have $[(1,0),a]=-F$ and $[(1,0),F]=-E$, so that $\mathfrak L$ also contains $E$ and $F$. The first components of $[E,a]$ and $[F,a]$ are $\sin x$ and $\cos x$, and those of $[[E,a],a]$ and $[[F,a],a]$ have the $v$-derivatives $-2\cos x$ and $2\sin x$. Since $\sin x$ and $\cos x$ do not vanish simultaneously, the derivatives of these six fields span $\mathfrak g$, and \eqref{eq:span} holds at every point.
\end{example}

\subsection{Separated conditions and fewer conditions}\label{sec:separated}

For separated conditions such as Dirichlet data, $\partial_yh$ is not an invertible square matrix. Let $1\le k\le l\le d$, let $E\subset\R^d$ be an affine subspace of dimension $l$, to which we restrict the initial value, and let $P\in\R^{d\times l}$ be a matrix whose columns form an orthonormal basis of the linear space parallel to $E$. For $l=k<d$ the condition is separated. For instance, the equation $\ddot X_t=c(X_t,\dot X_t)+\dot W_t$ in $\R^k$ with the Dirichlet data $X_0=x_0$ and $X_T=x_1$ is of this type, with $d=2k$, $E=\{x_0\}\times\R^k$ and $h(x,y)=y'-x_1$, where $y'$ consists of the first $k$ coordinates of $y$. For $E=\R^d$ and $k<d$ there are fewer conditions than dimensions, and the roots form a set of dimension $d-k$. Given a matrix $A$ with $k$ rows, we let $|A|_k\coloneqq\det(AA^{\top})^{1/2}$, and we denote by $\mathcal H^j$ the $j$-dimensional Hausdorff measure, which for $j=0$ is the counting measure.

\begin{theorem}\label{prop:coarea}
Let \Cref{ass:dens} hold, and let $h\in C^1(\R^{2d};\R^k)$ be such that $\partial_yh(x,y)$ has rank $k$ for all $x\in E$ and $y\in\M_x$. For $f\in\mathfrak F$ let $\Rr(f)\coloneqq\{z\in E:h(z,f_T(z))=0\}$, and for $z\in E$ let $\lambda(f,z)\coloneqq|(\partial_xh(z,f_T(z))+\partial_yh(z,f_T(z))\,\partial_zf_T(z))P|_k$. Almost surely, the points of $\Rr=\Rr(\varphi)$ with $\lambda(\varphi,z)=0$ form a set of $\mathcal H^{l-k}$-measure zero, and for all measurable $G\colon\mathfrak F\times\R^d\to[0,\infty)$,
\begin{equation}\label{eq:coarea}
\begin{aligned}
&\E\Big[\int_{\Rr}G(\varphi,z)\,\mathcal H^{l-k}(dz)\Big]\\
&\qquad=\int_E\int_{\M_x}\frac{p_T(x,y)}{|\partial_yh(x,y)|_k}\,\E^{x\to y}_{\mathfrak F}\big[\lambda(\cdot,x)\,G(\cdot,x)\big]\,\mathcal H^{d-k}(dy)\,\mathcal H^l(dx).
\end{aligned}
\end{equation}
\end{theorem}

\begin{proof}
We follow the proof of \Cref{thm:main}, with the coarea formula \cite[Theorem~3.2.12]{Federer1969} instead of the area formula. In \Cref{lem:slice}, the sum over $\{y:h(x,y)=v\}$ is replaced by the integral of $F(x,\cdot,v)/|\partial_yh(x,\cdot)|_k$ over this set with respect to $\mathcal H^{d-k}$. By the implicit function theorem with the parameters $(x,v)$, finitely many charts cover the sets $\{y\in S':h(x,y)=v\}$, $x\in S$, $|v|\le\varepsilon_0$, and in each of them these sets are graphs of $C^1$ maps over an open subset of $\R^{d-k}$, which together with their gradients depend continuously on $(x,v)$. With a partition of unity we see that $\hat F$ is continuous. In particular, the expectation of $\mathcal H^l(\{z\in S:|H(z)|\le\varepsilon,\ \varphi_T(z)\in S'\})$ is at most $C\varepsilon^k$ for small $\varepsilon$, and as in the proof of \cite[Proposition~2.2]{ArmentanoAzaisLeon2023} this implies the claim on the points with $\lambda(\varphi,z)=0$. In the proof of (b), $N^G_v(f)$ is now the integral over $\{z\in E:H_f(z)=v\}$ of the same function with respect to $\mathcal H^{l-k}$. This function is continuous, its support is a compact subset of $\{z\in E:\lambda(f,z)\ge\frac1j\}$, and near this set the restriction of $H_f$ to $E$ is a submersion. Describing its level sets by graphs as before, we see that $N^G_v(f)$ is finite and continuous in $(f,v)$. The rest is unchanged.
\end{proof}

For $l=k$ a.s.\ all roots are nondegenerate, and the integral on the left-hand side of \eqref{eq:coarea} is a sum. With the Dirichlet data above, its terms correspond to the initial velocities of the solutions, and $\lambda$ is the modulus of the determinant of the derivative of $X_T$ with respect to the initial velocity. As in \eqref{eq:main}, the choice $G=m\,\Phi\,\lambda^{-1}\,\mathbf 1\{\lambda>0\}$ leads to an identity for weighted solution paths. There is no defect under the hypothesis of \Cref{thm:nonatomic} for $\mathfrak g=\R^{d\times d}$, because the polynomial $M\mapsto|(A+BNM)P|_k^2$ is not identically zero if $N$ is invertible and $B$ has rank $k$. There is also no defect for the damped pendulum of \Cref{ex:pendulum} with Dirichlet data, for which $\lambda$ is the modulus of an entry of $\Jb$.

\subsection{Periodic solutions}\label{sec:periodic}

Under the periodic condition the solution paths are the $T$-periodic solutions of \eqref{eq:sde} when the increments of $W$ are repeated with period $T$. This notion differs from the random periodic solutions of \cite{ZhaoZheng2009}, which are defined for all times with a two-sided noise. We first state what \Cref{thm:main,thm:nonatomic} say about this condition, where we allow a shift $c$ in view of the torus.

\begin{proposition}[periodic condition]\label{prop:periodic}
Let \Cref{ass:dens} hold, let $c\in\R^d$, and let $\mathrm{Fix}_c\coloneqq\{z\in\R^d:\varphi_T(z)=z+c\}$ and $\lambda\coloneqq|\det(I_d-\Jb)|$.
\begin{enumerate}[(i)]
\item Almost surely, every compact set contains finitely many points of $\mathrm{Fix}_c$, and $\det(I_d-J_T(z))\ne0$ for all $z\in\mathrm{Fix}_c$.
\item For all measurable $\Phi\colon\Cc\to[0,\infty)$,
\begin{align}
\E\Big[\sum_{z\in\mathrm{Fix}_c}\Phi\left(\varphi_\cdot(z)\right)\Big]&=\int_{\R^d}p_T(x,x+c)\,\hat\E^{x\to x+c}\left[\Phi\,\lambda\right]dx,\label{eq:percount}\\
\E\Big[\sum_{z\in\mathrm{Fix}_c}\frac{\Phi\left(\varphi_\cdot(z)\right)}{|\det(I_d-J_T(z))|}\Big]&=\int_{\R^d}p_T(x,x+c)\,\hat\E^{x\to x+c}\left[\Phi\,\mathbf 1\{\lambda>0\}\right]dx .\label{eq:pertrace}
\end{align}
\item If $a$ and $\sigma$ are constant, then $\mathrm{Fix}_c$ is a.s.\ empty. If \eqref{eq:span} holds for a.e.\ $x$ and some $\mathfrak g$ as in \Cref{thm:nonatomic}, then the indicator in \eqref{eq:pertrace} can be dropped.
\end{enumerate}
\end{proposition}

\begin{proof}
We apply \Cref{thm:main} with $h(x,y)=y-x-c$ and $O=\R^d$, for which $\M_x=\{x+c\}$ and $\partial_yh=I_d$. This proves (i), and the choices $G=\Phi$ and $G=\Phi\,\lambda^{-1}\mathbf 1\{\lambda>0\}$ in \eqref{eq:rice} lead to \eqref{eq:percount} and \eqref{eq:pertrace}. For constant coefficients the random vector $\varphi_T(z)-z=Ta+\sigma W_T$ does not depend on $z$ and has a density, so that it differs from $c$ a.s. The last claim follows from \Cref{thm:nonatomic}.
\end{proof}

In the rest of this section we assume that $a$ and $\sigma$ are $2\pi$-periodic in each coordinate and that \eqref{eq:sde} is uniformly elliptic. By uniqueness for the flow equation, a.s.\ $\varphi_t(z+2\pi k)=\varphi_t(z)+2\pi k$ for all $t$, $z$ and $k\in\mathbb Z^d$. Hence $\varphi_T$ induces a random diffeomorphism $\bar\varphi_T$ of the torus $\mathbb T^d$ with the Jacobian $J_T$. The set $\mathrm{Fix}(\bar\varphi_T)$ of its fixed points consists of the points $z\in[0,2\pi)^d$ with $\varphi_T(z)-z\in2\pi\mathbb Z^d$, i.e.~of the points of the sets $\mathrm{Fix}_{2\pi k}$, $k\in\mathbb Z^d$, in this cube. We denote by $\bar p_T(x,y)\coloneqq\sum_{k\in\mathbb Z^d}p_T(x,y+2\pi k)$ the transition density on the torus, and by $\bar P_Tf(x)\coloneqq\E[f(\bar\varphi_T(x))]$ the transition operator.

\begin{corollary}[trace formula]\label{cor:trace}
Almost surely, $\bar\varphi_T$ has finitely many fixed points, and all of them are nondegenerate. We have
\begin{gather}
\E\left[\#\mathrm{Fix}(\bar\varphi_T)\right]=\int_{\mathbb T^d}\sum_{k\in\mathbb Z^d}p_T(x,x+2\pi k)\,\hat\E^{x\to x+2\pi k}\left[|\det(I_d-\Jb)|\right]dx,\label{eq:tracecount}\\
\E\Big[\sum_{z\in\mathrm{Fix}(\bar\varphi_T)}|\det(I_d-J_T(z))|^{-1}\Big]\le\int_{\mathbb T^d}\bar p_T(x,x)\,dx=\tr\bar P_T,\label{eq:trace}
\end{gather}
with equality in \eqref{eq:trace} if \eqref{eq:span} holds for a.e.\ $x$ and some $\mathfrak g$ as in \Cref{thm:nonatomic}.
\end{corollary}

\begin{proof}
The first claim follows from \Cref{prop:periodic}(i), since $\varphi_T(z)-z$ is bounded for $z\in[0,2\pi]^d$. We sum \eqref{eq:percount} and \eqref{eq:pertrace} over $c\in2\pi\mathbb Z^d$, with $\Phi$ equal to the indicator of $\{X_0\in[0,2\pi)^d\}$. The first sum is \eqref{eq:tracecount}. In the second one the terms on the right-hand side are the integrals of $p_T(x,x+2\pi k)\,\hat\Prob^{x\to x+2\pi k}(\lambda>0)$ over the cube. The probabilities are at most one, and by \Cref{thm:nonatomic} they are equal to one for a.e.\ $x$ under \eqref{eq:span}. By \eqref{eq:aronson} the kernel $\bar p_T$ is continuous, and $\bar P_T$ is the square of the Hilbert-Schmidt operator $\bar P_{T/2}$. Hence it is of trace class, and its trace is the integral in \eqref{eq:trace}.
\end{proof}

The sum in \eqref{eq:trace} is itself a trace for each path of the noise. For a map $\psi$ of a compact manifold with nondegenerate fixed points, the sum of $|\det(I-\partial\psi)|^{-1}$ over the fixed points is the flat trace of the operator $f\mapsto f\circ\psi$ \cite[Section~2]{AtiyahBott1967}, i.e.~the integral over the diagonal of its kernel $\delta(y-\psi(x))$. For $\psi=\bar\varphi_T$ the mean of this kernel is $\bar p_T(x,y)$, so that \eqref{eq:trace} compares the mean of the flat trace with the trace of the mean. The two agree formally, as is used in the physics literature \cite[Section~3.4]{Ovchinnikov2016}, and by the proof of \Cref{cor:trace} they agree if and only if there is no defect. For a Lie group that acts on a compact homogeneous space, the identity is proved in \cite[Proposition~5.19]{AtiyahBott1968} for averages over a smooth measure whose support consists of elements with nondegenerate fixed points, and for random expanding maps averaged zeta functions go back to Ruelle \cite{Ruelle1989}. In both cases the weights are bounded, whereas the fixed points of $\bar\varphi_T$ are nondegenerate only a.s.

As $T\to\infty$ we have $\tr\bar P_T\to1$, since $\bar p_T(x,\cdot)$ converges uniformly to the density of the invariant law. The number of periodic solutions behaves differently, because the weights in \eqref{eq:trace} can be small. We recall $e(M)$ and the expansion factor $\mathcal E_\omega(T)$ with its mean $\mathcal E(T)$ from \eqref{eq:expansion}.

\begin{theorem}[growth of the number of periodic solutions]\label{thm:growth}
Suppose that \eqref{eq:span} holds for a.e.\ $x\in\R^d$, either with $\mathfrak g=\R^{d\times d}$, or with $\mathfrak g=\{M:\tr M=0\}$, $d\ge2$ and $\beta=0$ in \Cref{thm:nonatomic}. Then there exists $C\ge1$ such that
\begin{equation}\label{eq:growth}
C^{-1}\,\mathcal E(T)\le\E\left[\#\mathrm{Fix}(\bar\varphi_T)\right]\le C\,\mathcal E(T),\qquad T\ge2 .
\end{equation}
The limit $\chi\coloneqq\lim_{T\to\infty}\frac1T\log\E[\#\mathrm{Fix}(\bar\varphi_T)]=\lim_{T\to\infty}\frac1T\log\mathcal E(T)$ exists in $[0,\infty)$, and $\chi\ge\chi_+\coloneqq\sum_{i=1}^d\max\{\chi_i,0\}$, where $\chi_1\ge\dots\ge\chi_d$ are the Lyapunov exponents of the flow. If $\mathfrak g=\{M:\tr M=0\}$, then $\chi_1>0$, and hence $\chi>0$.
\end{theorem}

\begin{proof}
We denote by $C$ constants that do not depend on $T$, and we use the bridges of \Cref{lem:jacbridge} for different horizons. Let $\Lambda^jM$ be the matrix of the minors of order $j$ of $M$, with $\Lambda^0M=1$. Its norm is the product of the $j$ largest singular values of $M$, so that $e(M)=\max_j\|\Lambda^jM\|$, and hence $e(MN)\le e(M)\,e(N)$. We first note that
\begin{equation*}
\Upsilon(c,y)\coloneqq\sum_{k\in\mathbb Z^d}p_1(c,y+2\pi k)\,\hat\E^{c\to y+2\pi k;1}[e(\Jb)]
\end{equation*}
is bounded. Indeed, as in the proof of \Cref{lem:jacbridge}(iii), $\Upsilon(c,y)^2$ is at most the product of $\sup\bar p_{1/2}\,\E[e(J_{1/2}(c))^2]$ and of $\E[\bar p_{1/2}(c,\psi(y))\,e(\partial\psi(y)^{-1})^2\,|\det\partial\psi(y)|]$ with $\psi=\varphi_{1/2,1}^{-1}$, where we use that $\psi(y+2\pi k)=\psi(y)+2\pi k$. Both factors are bounded, since $\bar p_{1/2}$ is bounded by \eqref{eq:aronson}.

From \eqref{eq:tracecount}, \eqref{eq:jacmarkov} with $t=T-1$ and \eqref{eq:flowdis} we obtain
\begin{equation}\label{eq:Nrep}
\begin{aligned}
\E\left[\#\mathrm{Fix}(\bar\varphi_T)\right]&=\int_{\mathbb T^d}\E\left[N\big(\varphi_{T-1}(x),x;J_{T-1}(x)\big)\right]dx,\\
N(c,y;M)&\coloneqq\sum_{k\in\mathbb Z^d}p_1(c,y+2\pi k)\,\hat\E^{c\to y+2\pi k;1}\left[|\det(I_d-\Jb M)|\right].
\end{aligned}
\end{equation}
Let $\mathcal G$ be the group of all matrices with positive determinant, respectively with determinant one if $\mathfrak g=\{M:\tr M=0\}$, so that $J_t(x)\in\mathcal G$ for all $t$, a.s. We claim that $C^{-1}e(M)\le N(c,y;M)\le C\,e(M)$ for all $c,y\in\R^d$ and $M\in\mathcal G$. Since
\begin{equation*}
\det(I_d-AM)=\sum_{j=0}^d(-1)^j\,\tr\left(\Lambda^jA\,\Lambda^jM\right),
\end{equation*}
the modulus of this determinant is at most $C\,e(A)\,e(M)$, and the upper bound follows from the bound on $\Upsilon$. For the lower bound, let $\mathfrak B$ be the closure of the set of all families $(s\Lambda^jM)_{0\le j\le d}$ with $s\ge0$ and $M\in\mathcal G$. For $B=(B_j)\in\mathfrak B$, let $P_B(A)\coloneqq\sum_j(-1)^j\tr(\Lambda^jA\,B_j)$, and define $N(c,y;B)$ as in \eqref{eq:Nrep} with $|P_B(\Jb)|$ instead of the determinant. This function is homogeneous of degree one in $B$, periodic in $c$ and in $y$, and lower semicontinuous, by the weak continuity of the bridges and Fatou's lemma. Therefore it attains its minimum over all $c$, $y$ and all $B\in\mathfrak B$ with $\sum_j\|B_j\|=1$, and this minimum is positive if
\begin{equation}\label{eq:PB}
\hat\Prob^{c\to y;1}\left(P_B(\Jb)=0\right)=0\qquad\text{for all}\ c,y\in\R^d\ \text{and all}\ B\in\mathfrak B\ \text{with}\ B\ne0 .
\end{equation}
To prove \eqref{eq:PB}, we split the bridge as in the proof of \Cref{thm:nonatomic}, here at the times $\frac13$ and $\frac23$. For almost all values of the path at these times, the Jacobians of the first and of the third part belong to $\mathcal G$ a.s., and the law of the Jacobian of the second part is absolutely continuous on $\mathcal G$ by \eqref{eq:span}. If \eqref{eq:PB} fails for some $B$, there exist therefore $N_1,N_2\in\mathcal G$ such that $P_B(N_2AN_1)=0$ for all $A$ in a subset of $\mathcal G$ of positive measure, and by analyticity $P_B=0$ on $\mathcal G$. If $\mathcal G$ is open, then the polynomial $P_B$ vanishes, and we have $B=0$, because the minors of all orders are linearly independent. In the other case we have $\det A=1$ on $\mathcal G$, so that $P_B$ coincides on $\mathcal G$ with a polynomial of degree at most $d-1$. Since every polynomial that vanishes on $\mathcal G$ is divisible by $\det A-1$, this polynomial is zero, and therefore $B_j=0$ for $1\le j\le d-1$. Moreover, $\|\Lambda^1M\|\ge1=\Lambda^0M=\Lambda^dM$ for $M\in\mathcal G$, which implies that $|B_0|,|B_d|\le\|B_1\|=0$. In both cases $B=0$. This proves \eqref{eq:PB}, and with $B_j=\Lambda^jM$ we obtain the lower bound.

From \eqref{eq:Nrep} and the claim it follows that \eqref{eq:growth} holds with $\mathcal E(T-1)$ instead of $\mathcal E(T)$. We have $J_{s+1}(x)=J_{s,s+1}(\varphi_s(x))\,J_s(x)$, where, given $\F^W_s$, the first factor and its inverse have moments that are bounded uniformly in $\varphi_s(x)$. Since $e$ is submultiplicative, we see that $\E[e(J_{s+1}(x))]\le C\,\E[e(J_s(x))]$, and applying the same argument to $J_s(x)=J_{s,s+1}(\varphi_s(x))^{-1}J_{s+1}(x)$ and Jensen's inequality we obtain $\E[e(J_s(x))]\le C\,\E[e(J_{s+1}(x))]$. This proves \eqref{eq:growth}.

By the Markov property, $\mathcal S(T)\coloneqq\sup_x\E[e(J_T(x))]$ satisfies $\mathcal S(s+t)\le\mathcal S(s)\,\mathcal S(t)$, so that $\frac1T\log\mathcal S(T)$ converges. By \eqref{eq:flowdis} for the horizon one,
\begin{equation*}
\E[e(J_T(x))]\le\int_{\mathbb T^d}\Upsilon(x,c)\,\E[e(J_{T-1}(c))]\,dc\le C\,\mathcal E(T),
\end{equation*}
and hence $\mathcal E(T)\le\mathcal S(T)\le C\,\mathcal E(T)$. This shows that $\chi$ exists. By the multiplicative ergodic theorem, $\frac1T\log e(J_T(x))\to\chi_+$ a.s.\ for a.e.\ $x$, and $\chi\ge\chi_+$ follows from Jensen's inequality and Fatou's lemma.

Now let $\mathfrak g=\{M:\tr M=0\}$ and $\beta=0$. Then the flow preserves volume, and the Lyapunov exponents add up to zero. Suppose that $\chi_1=0$. By \cite[Theorem~7.5]{Baxendale1989}, for all $x$ in an open set of full measure the connected Lie group with the Lie algebra $\{\partial v(x)-\frac1d\tr(\partial v(x))I_d:v(x)=0\}$ is then compact, where $v$ runs through the Lie algebra generated by $a,\sigma_1,\dots,\sigma_n$. By \eqref{eq:span} this Lie algebra is $\mathfrak g$ for a.e.\ $x$, and the group of all matrices with determinant one is not compact. This is a contradiction, and hence $\chi_1>0$.
\end{proof}

For $d=1$ we have $\int_{\mathbb T}J_T(x)\,dx=2\pi$ and hence $1\le\mathcal E(T)\le2$, so that the mean number of periodic solutions remains bounded. In higher dimensions it grows exponentially as soon as the largest Lyapunov exponent is positive. By \eqref{eq:trace} the expected number of fixed points with $|\det(I_d-J_T(z))|\le c$ is at most $c\,\tr\bar P_T$ for every $c>0$, so that this determinant is large at most of them. An example with exponential growth for every $d\ge2$ is the volume-preserving flow with
\begin{equation}\label{eq:shear}
a(x)=A\,(\sin x_2,\sin x_3,\dots,\sin x_d,\sin x_1),\quad A\ne0,\qquad\sigma=\sigma_0I_d,\quad\sigma_0\ne0 .
\end{equation}
With the standard basis $e_1,\dots,e_d$ and indices modulo $d$, $\mathfrak L$ contains the constant fields and their brackets with $a$, and hence the fields $f(x_{i+1})\,e_i$ for all $f$ in the span of $1$, $\cos$ and $\sin$. For a given point we choose $f$ such that $f(x_{i+1})=0$ and $f'(x_{i+1})=1$. The derivative of this field is $e_i\otimes e_{i+1}$, and the brackets of fields that vanish at $x$ correspond to the commutators of their derivatives. Since the matrices $e_i\otimes e_{i+1}$, $i\le d$, generate the Lie algebra $\{M:\tr M=0\}$, condition \eqref{eq:span} holds at every point with $\mathfrak g=\{M:\tr M=0\}$.

Since $e(M)=\max_j\|\Lambda^jM\|$, the rate $\chi$ is the largest moment Lyapunov exponent of order one of the exterior powers of the flow. Moment Lyapunov exponents were studied in \cite{Arnold1984} for linear equations and in \cite[Section~2]{BaxendaleStroock1988} for stochastic flows. For isotropic volume-preserving flows on $\R^d$, the mean volume of a hypersurface grows exactly exponentially, with an explicit rate \cite{VadlamaniAdler2006}. For a volume-preserving flow in dimension two, $\chi$ is the value at $p=1$ of the exponential growth rate of the means of $|J_T(x)u|^p$ for unit vectors $u$. This rate is a convex function of $p$ that vanishes at $p=0$ and has there, under suitable conditions, the derivative $\chi_1$, so that $\chi$ is in general larger than $\chi_1$.

In the deterministic case, i.e.~for the iterates $f^j$ of a single smooth map $f$, the exponential growth rate of the integral of $e(\partial f^j)$ is the topological entropy \cite{Kozlovski1998}. The number of periodic points is in general not controlled by the entropy and can grow faster than any exponential \cite{Kaloshin2000}, whereas for prevalent maps the number of points of period $j$ is at most $\exp(C_\delta j^{1+\delta})$ for every $\delta>0$ \cite{KaloshinHunt2007}. The noise removes this difficulty. For stochastic flows, it is argued on formal grounds in \cite[Sections~3.5 and~3.6]{Ovchinnikov2016} that the mean number of periodic solutions grows at least exponentially if the sum of the traces of the averaged transfer operators on differential forms of all degrees does. We are not aware of other rigorous results on this number.

The mean over the noise in \Cref{thm:growth} could be dominated by rare noise paths. For typical noise the growth is governed by the expansion factor $\mathcal E_\omega$ for the given noise path.

\begin{theorem}[typical noise]\label{thm:typical}
\begin{enumerate}[(i)]
\item Under the assumptions of \Cref{thm:growth} there exists $C\ge1$ such that, for every $T\ge2$, a.s.
\begin{equation}\label{eq:condgrowth}
C^{-1}\mathcal E_\omega(T-1)\le\E\left[\#\mathrm{Fix}(\bar\varphi_T)\,\middle|\,\F^W_{T-1}\right]\le C\,\mathcal E_\omega(T-1).
\end{equation}
The limit $\chi_{\mathrm{typ}}\coloneqq\lim_{T\to\infty}\frac1T\log\mathcal E_\omega(T)$ exists in $L^1(\Prob)$ and is not random, and $\chi_+\le\chi_{\mathrm{typ}}\le\chi$. Along the integers $j\to\infty$, we have $\limsup_j\frac1j\log\#\mathrm{Fix}(\bar\varphi_j)\le\chi_{\mathrm{typ}}$ a.s.
\item Let $d\ge2$, suppose that \eqref{eq:span} holds at every $x\in\R^d$ with $\mathfrak g=\{M:\tr M=0\}$ and $\beta=0$, and that
\begin{equation}\label{eq:span2}
\text{the vectors}\ (v(x),v(x')),\ v\in\mathfrak L,\ \text{span}\ \R^{2d}\quad\text{whenever}\ x-x'\notin2\pi\mathbb Z^d .
\end{equation}
Then $\frac1T\log\#\mathrm{Fix}(\bar\varphi_T)\to\chi_{\mathrm{typ}}$ in probability as $T\to\infty$, and $\chi_{\mathrm{typ}}\ge\chi_+>0$. Moreover, the weighted number $\Theta_T\coloneqq\sum_{z\in\mathrm{Fix}(\bar\varphi_T)}|\det(I_d-J_T(z))|^{-1}$ converges to one in $L^1(\Prob)$.
\end{enumerate}
\end{theorem}

The proof of (ii) relies on two lemmas. For vectors $u_1,\dots,u_j\in\R^d$ let $u_1\wedge\dots\wedge u_j$ be the vector of the minors of order $j$ of the matrix with these columns, so that $\Lambda^jM(u_1\wedge\dots\wedge u_j)=Mu_1\wedge\dots\wedge Mu_j$. Let $\mathrm{dist}$ be the distance on $\mathbb T^d$.

\begin{lemma}[two points of the flow]\label{lem:twopoint}
Under the assumptions of \Cref{thm:typical}(ii) there exist $C,\rho>0$ and $q\in(0,1)$ with the following properties.
\begin{enumerate}[(i)]
\item We have $\E[|\Lambda^jJ_t(x)\,\mathbf u|^{-q}]\le Ce^{-\rho t}$ for all $t\ge0$, $x\in\R^d$, $1\le j\le d-1$ and $\mathbf u=u_1\wedge\dots\wedge u_j$ with orthonormal vectors $u_1,\dots,u_j$.
\item For $t\ge2$ and $x\ne x'$ in $\mathbb T^d$ the pair $(\bar\varphi_t(x),\bar\varphi_t(x'))$ has a density $p^{(2)}_t(x,x';\cdot)$, and with $r\coloneqq\mathrm{dist}(x,x')$ and $s\coloneqq\mathrm{dist}(y,y')>0$ we have
\begin{equation}\label{eq:twopoint}
\left|p^{(2)}_t(x,x';y,y')-(2\pi)^{-2d}\right|\le C\,e^{-\rho t}\min\left\{r^{-q}s^{q-d},\,s^{-q}r^{q-d}\right\}.
\end{equation}
\end{enumerate}
\end{lemma}

\begin{proof}
(i) Let $\mathbf u_t\coloneqq\Lambda^jJ_t(x)\mathbf u/|\Lambda^jJ_t(x)\mathbf u|$. The group of matrices with determinant one acts transitively on the manifold of all vectors $\mathbf u$ as in (i), so that by \eqref{eq:span} the process $(\bar\varphi_t(x),\mathbf u_t)$ satisfies H\"ormander's condition at every point. Hence its invariant laws have densities. By the multiplicative ergodic theorem, $\frac1t\log|\Lambda^jJ_t(x)\mathbf u|\to\gamma_j\coloneqq\chi_1+\dots+\chi_j$ a.s.\ for a.e.\ $(x,\mathbf u)$. By It\^o's formula, $\frac1t\E\log|\Lambda^jJ_t(x)\mathbf u|$ is the average over $s\in[0,t]$ of the expectation of a continuous function of $(\bar\varphi_s(x),\mathbf u_s)$. Its limit points as $t\to\infty$ are integrals of this function with respect to invariant laws. Since these laws have densities, all these integrals are equal to $\gamma_j$, and hence $\frac1t\E\log|\Lambda^jJ_t(x)\mathbf u|\to\gamma_j$, uniformly in $(x,\mathbf u)$. The Lyapunov exponents add up to zero and $\chi_1>0$ by \Cref{thm:growth}, so that $\gamma_j>0$ for $1\le j\le d-1$. Since $\E[|\Lambda^jJ_t(x)\mathbf u|^{-q}]\le1-q\,\E[\log|\Lambda^jJ_t(x)\mathbf u|]+C_tq^2$ for $q\in(0,1)$, there exist $t_0$ and $q$ for which the left-hand side with $t=t_0$ is bounded by a number smaller than one, for all $x$, $\mathbf u$ and $j$. The claim then follows from the Markov property.

(ii) We first show that
\begin{equation}\label{eq:negmom}
\E\left[\mathrm{dist}(\bar\varphi_t(x),\bar\varphi_t(x'))^{-q}\right]\le C\left(e^{-\rho t}\,\mathrm{dist}(x,x')^{-q}+1\right),\qquad t\ge0 .
\end{equation}
Such estimates are standard for the two-point motion; see \cite{BaxendaleStroock1988,DolgopyatKaloshinKoralov2004,BedrossianBlumenthalPunshonSmith2022}. By (i) there is $t_0$ with $\E[|J_{t_0}(x)u|^{-q}]\le\frac14$ for all $x$ and all unit vectors $u$. Let $D\ge1$ be a random variable that bounds $\|\partial\varphi_{t_0}\|$, $\|(\partial\varphi_{t_0})^{-1}\|$ and $\|\partial^2\varphi_{t_0}\|$ on $\R^d$. By periodicity and Sobolev's embedding theorem, it can be chosen with moments of all orders. Let $r_t\coloneqq\mathrm{dist}(\bar\varphi_t(x),\bar\varphi_t(x'))$, and let $u$ be the direction from $x$ to $x'$. Then $r_{t_0}\ge r_0/D$. If $D^2r_0\le1$, then $|\varphi_{t_0}(x')-\varphi_{t_0}(x)|\le Dr_0\le1$, so that this number is equal to $r_{t_0}$, and $r_{t_0}\ge r_0|J_{t_0}(x)u|-\frac12Dr_0^2\ge\frac12r_0|J_{t_0}(x)u|$, since $|J_{t_0}(x)u|\ge1/D$. As $\mathbf 1\{D^2r_0>1\}\le D^{2q}r_0^q$, we obtain $\E[r_{t_0}^{-q}]\le\frac12r_0^{-q}+C$, and \eqref{eq:negmom} follows by iteration.

Let $\mathcal O\coloneqq\{(x,x')\in\mathbb T^{2d}:x\ne x'\}$. By \eqref{eq:span2} and H\"ormander's theorem, the two-point motion on $\mathcal O$ has a smooth transition density $p^{(2)}_t$. We next show that $p^{(2)}_1(x,x';y,y')\le C(r+s)^{-d}$. For $x'=x+ru$ with $|u|=1$ and small $r>0$, the pair of $\varphi_t(x)$ and $w_t\coloneqq r^{-1}(\varphi_t(x+ru)-\varphi_t(x))$ starts at $(x,u)$ and solves the equation with the vector fields $(v(z),r^{-1}(v(z+rw)-v(z)))$, $v=a,\sigma_1,\dots,\sigma_n$, which converge to $(v(z),\partial v(z)w)$ as $r\downarrow0$, together with their derivatives and brackets. For $r=0$ H\"ormander's condition holds at $(x,u)$ by \eqref{eq:span}, and by compactness it holds uniformly in $x$, $u$ and small $r$. The pair is given by the flow and its derivatives in the initial value, so that its Malliavin derivatives have moments that are bounded uniformly in $r$. The same is true for the inverse of its Malliavin matrix, where we may change the fields for large $|w|$, since the reduced Malliavin matrix increases in time and can be estimated from below at the time when $w$ leaves a ball. By \cite[Proposition~2.1.5 and the proof of Theorem~2.3.3]{Nualart2006}, the density of the pair at time one and at the point $(y,w)$ is therefore at most $C(1+|y-x|)^{-2d}(1+|w|)^{-2d}$. We substitute $y'=y+rw$, sum over the lattice and use that $r^{-d}(1+s/r)^{-2d}\le(r+s)^{-d}$. If $r$ is bounded below, then $p^{(2)}_1$ is bounded by \eqref{eq:span2}, compactness and the same result.

Let $\mu$ be the normalized Lebesgue measure on $\mathcal O$, which is invariant for the two-point motion because the flow preserves volume, and let $P_t$ be the transition operator of this motion on $L^2(\mu)$. If $\|P_1f\|=\|f\|$, then for a.e.\ starting point $f$ is a.s.\ constant under the law of the two-point motion at time one, by the equality case of Jensen's inequality. This law is continuous in the starting point in total variation, and $\mathcal O$ is connected since $d\ge2$, so that $f$ is constant. If $\int f\,d\mu=0$, then $\|P_1^*P_1P_tf-P_tf\|^2\le\|P_tf\|^2-\|P_{t+1}f\|^2\to0$, so that every weak limit $g$ of $P_tf$ as $t\to\infty$ satisfies $P_1^*P_1g=g$. Hence $g$ is constant, and therefore zero. Since $p^{(2)}_1(x,x';\cdot)$ depends continuously on $(x,x')\in\mathcal O$ in $L^2(\mu)$, it follows that $P_tf$ converges to $\int f\,d\mu$ uniformly on compact subsets of $\mathcal O$ for every bounded $f$. We apply this to the indicator of a ball on which $p^{(2)}_1(\cdot\,;y,y')$ is bounded below for all $(y,y')$ in a second ball. It shows that for large $t$ the laws $P_t(x,x';\cdot)$ with $\mathrm{dist}(x,x')\ge\varepsilon$ have a common minorant. Together with \eqref{eq:negmom} this is the assumption of Harris' theorem \cite[Theorem~1.2]{HairerMattingly2011} for the function $V(x,x')\coloneqq\mathrm{dist}(x,x')^{-q}$. After decreasing $\rho$, we therefore have $|P_tf(x,x')-\int f\,d\mu|\le Ce^{-\rho t}\,V(x,x')\sup(|f|/V)$ for all measurable $f$. Since $(r+s)^{-d}\le r^{-q}s^{q-d}$, we can apply this to $f=p^{(2)}_1(\cdot\,;y,y')$ with $\sup(|f|/V)\le Cs^{q-d}$ and $\int f\,d\mu=(2\pi)^{-2d}$, and we obtain the first bound in \eqref{eq:twopoint}. As the flow preserves volume, $p^{(2)}_t(x,x';y,y')$ is also the density at $(x,x')$ of the images of $y$ and $y'$ under $\bar\varphi_t^{-1}$. This map has the law of the flow with the coefficients $-a$ and $-\sigma$, for which our assumptions hold as well, and the second bound follows. By Jensen's inequality $q$ can be decreased, so that one $q$ works for both flows.
\end{proof}

The second lemma concerns a linear boundary value problem in discrete time, and it replaces a hyperbolicity assumption.

\begin{lemma}[products of matrices]\label{lem:products}
Let $A_1,\dots,A_n\in\R^{d\times d}$ have determinant one, let $J\coloneqq A_n\cdots A_1$, and let $L\ge1$ be such that $\prod_{i=1}^ne(A_i)\le L\,e(J)$. Let $Jv_i=s_iu_i$, where $s_1\ge\dots\ge s_d$ are the singular values of $J$ and $(v_i)$ and $(u_i)$ are orthonormal bases of $\R^d$, and let $1\le j\le d-1$ be such that $s_j\ge1\ge s_{j+1}$. Then for all $\beta\in\R^d$ and $\xi_1,\dots,\xi_n\in\R^d$ there is exactly one solution $(w_0,\dots,w_n)$ of
\begin{equation}\label{eq:discbvp}
w_i=A_iw_{i-1}+\xi_i,\quad1\le i\le n,\qquad u_i\cdot w_n=\beta_i,\quad i\le j,\qquad v_i\cdot w_0=\beta_i,\quad i>j ,
\end{equation}
and $\max_i|w_i|\le C(L\,|\beta|+L^2\max_i|\xi_i|)$, where $C$ depends only on $d$ and $n$. If $\xi_1=\dots=\xi_n=0$, then $|w_0|\le|\beta|$ and $|w_n|\le|\beta|$.
\end{lemma}

\begin{proof}
For $\xi_1=\dots=\xi_n=0$ the only solution is $w_i=A_i\cdots A_1w_0$ with $w_0=\sum_{i\le j}\beta_is_i^{-1}v_i+\sum_{i>j}\beta_iv_i$, and $w_n=\sum_{i\le j}\beta_iu_i+\sum_{i>j}\beta_is_iu_i$. This proves uniqueness and the last claim. For a symmetric matrix $Q'\ge I_d$ and a matrix $A$ with determinant one, we have
\begin{equation*}
\det(I_d+A^{\top}Q'A)=\det Q'\,\det(Q'^{-1}+AA^{\top})\le\det Q'\,\det(I_d+AA^{\top})\le2^de(A)^2\det Q' .
\end{equation*}
By induction, the matrix $Q\coloneqq\sum_{i=0}^n(A_i\cdots A_1)^{\top}(A_i\cdots A_1)$ has a determinant of at most $2^{dn}\prod_ie(A_i)^2\le2^{dn}L^2e(J)^2$. Let $R\coloneqq I_d+J^{\top}J$. Then $Q\ge R$ and $\det R\ge e(J)^2$, so that the eigenvalues of $R^{-1/2}QR^{-1/2}$ are at least one and their product is at most $2^{dn}L^2$. Hence $Q\le2^{dn}L^2R$, which means that
\begin{equation}\label{eq:middle}
\max_i|A_i\cdots A_1v|\le2^{dn/2}L\,(|v|+|Jv|),\qquad v\in\R^d,
\end{equation}
and this proves the bound for $\xi_1=\dots=\xi_n=0$. By linearity it remains to consider $\beta=0$ and $\xi_i=0$ for all $i\ne k$. Let $M\coloneqq A_k\cdots A_1$ and $N\coloneqq A_n\cdots A_{k+1}$. Since $e$ is submultiplicative, the assumption holds with the same $L$ for the factors of $M$ and of $N$, and $e(M)\,e(N)\le L\,e(J)$. Let $Q_-\coloneqq I_d+(MM^{\top})^{-1}$ and $Q_+\coloneqq I_d+N^{\top}N$. Then $\det Q_-\le2^de(M^{-1})^2=2^de(M)^2$ and $\det Q_+\le2^de(N)^2$, whereas $\det(Q_-+Q_+)=\det(M^{\top}(Q_-+Q_+)M)\ge\det(I_d+J^{\top}J)\ge e(J)^2$. Hence $\det(Q_-^{-1}+Q_+^{-1})=\det(Q_-+Q_+)/(\det Q_-\det Q_+)\ge4^{-d}L^{-2}$. As the eigenvalues of $Q_-^{-1}+Q_+^{-1}$ are at most two, they are at least $8^{-d}L^{-2}$. With $\eta\coloneqq(Q_-^{-1}+Q_+^{-1})^{-1}\xi_k$ and $\xi^{\pm}\coloneqq Q_{\pm}^{-1}\eta$ we therefore have $\xi_k=\xi^-+\xi^+$ and
\begin{equation*}
|\xi^-|^2+|M^{-1}\xi^-|^2+|\xi^+|^2+|N\xi^+|^2=\xi^-\cdot Q_-\xi^-+\xi^+\cdot Q_+\xi^+=\xi_k\cdot\eta\le8^dL^2|\xi_k|^2 .
\end{equation*}
We set $w_i\coloneqq-A_i\cdots A_1M^{-1}\xi^-$ for $i<k$ and $w_i\coloneqq A_i\cdots A_{k+1}\xi^+$ for $i\ge k$. These vectors solve the recursion, and by \eqref{eq:middle} for the factors of $M$ and of $N$ they are bounded by $CL^2|\xi_k|$. Their boundary values are bounded by $CL|\xi_k|$, and we subtract the solution with the same boundary values and $\xi_1=\dots=\xi_n=0$.
\end{proof}

\begin{proof}[Proof of \Cref{thm:typical}]
(i) Let $\psi\coloneqq\varphi_{T-1}$, which is independent of $\varphi_{T-1,T}$. With $c=\psi(z)$, a point $z$ is a fixed point of $\bar\varphi_T$ if and only if $\varphi_{T-1,T}(c)-\psi^{-1}(c)\in2\pi\mathbb Z^d$. We apply \eqref{eq:count} for fixed $\psi$ and the horizon one to $h(c,y)=y-\psi^{-1}(c)-2\pi k$, $k\in\mathbb Z^d$, and to the set $\psi([0,2\pi)^d)$, and substitute $c=\psi(x)$. Since $|\det(\Jb-M^{-1})|\,|\det M|=|\det(I_d-\Jb M)|$ for $M=J_{T-1}(x)$, we obtain
\begin{equation*}
\E\left[\#\mathrm{Fix}(\bar\varphi_T)\,\middle|\,\F^W_{T-1}\right]=\int_{\mathbb T^d}N\big(\varphi_{T-1}(x),x;J_{T-1}(x)\big)\,dx
\end{equation*}
with the function $N$ of \eqref{eq:Nrep}, and \eqref{eq:condgrowth} follows from the bounds for $N$ in the proof of \Cref{thm:growth}.

For $j\in\mathbb N$ let $Y_j\coloneqq\frac1j\log\mathcal E_\omega(j)\ge0$. These variables are uniformly integrable, since $\Prob(Y_j\ge u)\le e^{-uj}\mathcal E(j)$ and $\mathcal E(j)^{1/j}$ is bounded. For $\ell\in\mathbb N$ we divide $[0,j]$ into $m\coloneqq\lfloor j/(\ell+1)\rfloor$ intervals of length $\ell$, each of which is followed by an interval of length one, and a remainder. The expansion factors $\mathcal E_1,\dots,\mathcal E_m$ of the flow over the intervals of length $\ell$ are independent and have the law of $\mathcal E_\omega(\ell)$. Since $e$ is submultiplicative and the function $\Upsilon$ in the proof of \Cref{thm:growth} is bounded, the conditional expectation of $\mathcal E_\omega(j)$ given the noise on these intervals is at most $C_\ell\,C^m\prod_{i=1}^m\mathcal E_i$, where $C$ does not depend on $\ell$. By Markov's inequality, the Borel-Cantelli lemma and the law of large numbers, we have a.s.
\begin{equation*}
\limsup_{j\to\infty}Y_j\le\frac{\log C+\ell\,\E[Y_\ell]}{\ell+1},\qquad\ell\in\mathbb N .
\end{equation*}
By uniform integrability it follows that $\limsup_j\E[Y_j]\le\liminf_\ell\E[Y_\ell]$. Hence $\chi_{\mathrm{typ}}=\lim_j\E[Y_j]$ exists, we have $\limsup_jY_j\le\chi_{\mathrm{typ}}$ a.s., and $\E|Y_j-\chi_{\mathrm{typ}}|=2\,\E[(Y_j-\chi_{\mathrm{typ}})^+]-\E[Y_j-\chi_{\mathrm{typ}}]\to0$. This extends to real $T$, since $|\log\mathcal E_\omega(T)-\log\mathcal E_\omega(\lfloor T\rfloor)|$ is at most the supremum of $\log e(M)+\log e(M^{-1})$ over the Jacobian matrices $M$ of $\varphi_{\lfloor T\rfloor,T}$, whose expectation is bounded. By the multiplicative ergodic theorem and Fubini's theorem, a.s.\ $\frac1j\log e(J_j(x))\to\chi_+$ for a.e.\ $x$, and Jensen's inequality and Fatou's lemma yield $\chi_{\mathrm{typ}}\ge\chi_+$. Jensen's inequality also implies that $\chi_{\mathrm{typ}}\le\chi$. By \eqref{eq:condgrowth}, $\Prob(\#\mathrm{Fix}(\bar\varphi_j)\ge e^{\varepsilon j}\mathcal E_\omega(j-1))$ is summable over $j$ for every $\varepsilon>0$, and the last claim follows from the Borel-Cantelli lemma.

(ii) We have $\det J_t\equiv1$, so that the flow preserves the Lebesgue measure, and $\chi_+\ge\chi_1>0$ by \Cref{thm:growth}. Let $\rho$ and $q$ be as in \Cref{lem:twopoint}, let $C$ and $c_1,c_2,\dots$ be positive constants that do not depend on $T$, where $C$ may change from line to line, and let $o(1)$ stand for deterministic quantities that tend to zero as $T\to\infty$. We consider $S=0$ or $S=(1-\delta)T$ with fixed $\delta\in(0,\frac12)$, and let $t\coloneqq T-S$ and $\psi\coloneqq\varphi_S$. For a fixed point $z$ of $\bar\varphi_T$ let $\lambda(z)\coloneqq|\det(I_d-J_T(z))|$. Let $g\ge0$ be a random function on $\mathbb T^d$ that is $\F^W_S$-measurable, lower semicontinuous, and satisfies $g(x)\le e(\partial\psi(x))$ for all $x$. As in (i), with $\varphi_{S,T}$ instead of $\varphi_{T-1,T}$, we have
\begin{equation}\label{eq:condtrace}
\E\Big[\sum_{z\in\mathrm{Fix}(\bar\varphi_T)}\frac{g(z)}{\lambda(z)}\,\Big|\,\F^W_S\Big]=\int_{\mathbb T^d}g(x)\,\bar p_t(\psi(x),x)\,dx=\frac{1+o(1)}{(2\pi)^d}\int_{\mathbb T^d}g\,dx ,
\end{equation}
since there is no defect by \Cref{thm:nonatomic} and $\bar p_t\to(2\pi)^{-d}$ uniformly as $t\to\infty$.

We first remove the fixed points with a small determinant and exceptional paths of the noise from this sum. This is necessary, because the second moment of $\Theta_T$ itself can be infinite, as in \Cref{sec:guided}. Let $\varepsilon_1\coloneqq\rho t/(2qT)$, which does not depend on $T$. In the notation of the proof of \Cref{thm:growth}, let $\varpi(\eta)$ for $\eta>0$ be the supremum of $\sum_kp_1(c,y+2\pi k)\,\hat\Prob^{c\to y+2\pi k;1}(|P_B(\Jb)|\le\eta)$ over $c,y\in\R^d$ and $B\in\mathfrak B$ with $\sum_j\|B_j\|=1$. By the weak continuity of the bridges these sums are upper semicontinuous in $(c,y,B)$, by \eqref{eq:PB} they decrease to zero as $\eta\downarrow0$, and hence $\varpi(\eta)\to0$ by compactness. As in \eqref{eq:Nrep}, and since $\sum_j\|\Lambda^jM\|\ge e(M)$, the part of the sum in \eqref{eq:condtrace} with $\lambda(z)<e^{\varepsilon_1T}e(\partial\psi(z))$ has at most the conditional expectation
\begin{equation*}
\int_{\mathbb T^d}g(x)\left(\varpi(\eta)+C\,\Prob\left(e(J_{S,T-1}(\psi(x))M)<\eta^{-1}e^{\varepsilon_1T}e(M)\right)\big|_{M=\partial\psi(x)}\right)dx .
\end{equation*}
For a matrix $M$ with determinant one there are $1\le j\le d-1$ and orthonormal vectors $v_i$ and $u_i$ with $Mv_i=s_iu_i$ for $i\le j$ and $s_1\cdots s_j=e(M)$. Hence $e(BM)\ge|\Lambda^j(BM)(v_1\wedge\dots\wedge v_j)|=e(M)\,|\Lambda^jB(u_1\wedge\dots\wedge u_j)|$ for every matrix $B$, and by \Cref{lem:twopoint}(i) the last probability is at most $C\eta^{-q}e^{q\varepsilon_1T-\rho t}$. Letting $T\to\infty$ and then $\eta\downarrow0$, we see that this part is $o(1)\int g\,dx$. Next, let $\Omega_T$ be the event that the derivatives of order one and two of $\varphi_{S,T-1}$ are at most $e^{c_1T}$ and those of $\varphi_{T-1,T}$ at most $e^T$. We divide $[S,T-1]$ into at most $T$ intervals of equal length at most one. The product of the suprema of $1+\|\partial\varphi_{s,s'}\|+\|\partial^2\varphi_{s,s'}\|$ over these intervals $[s,s']$ consists of independent factors with bounded moments, and its square multiplied by $T+1$ bounds the derivatives of $\varphi_{S,T-1}$. Hence $\Prob(\Omega_T)\to1$ if $c_1$ is large. The complement of $\Omega_T$ is the union of an event in $\F^W_{T-1}$ and an event that depends only on the noise after time $T-1$. Since $\bar p_1$ and $\bar p_{t-1}$ are bounded, we see by conditioning on $\F^W_{T-1}$, respectively on the noise outside $[S,T-1]$, that the part of the sum in \eqref{eq:condtrace} on the complement of $\Omega_T$ has at most the conditional expectation $C\,\Prob(\Omega_T^c)\int g\,dx=o(1)\int g\,dx$. Altogether,
\begin{equation}\label{eq:thetag}
\Theta_g\coloneqq\mathbf 1_{\Omega_T}\sum_{\lambda(z)\ge e^{\varepsilon_1T}e(\partial\psi(z))}\frac{g(z)}{\lambda(z)}\qquad\text{satisfies}\qquad\E\left[\Theta_g\,\middle|\,\F^W_S\right]=\frac{1+o(1)}{(2\pi)^d}\int_{\mathbb T^d}g\,dx .
\end{equation}

We now bound the second moment of $\Theta_g$ on the event that the derivatives of order one and two of $\psi$ are at most $e^{c_1T}$. On $\Omega_T$ we then have $1+\|J_T\|+\|\partial^2\varphi_T\|\le K_T\coloneqq e^{c_2T}$. Let $z\ne z'$ be fixed points with $\lambda(z)\ge1$, represented such that $|z-z'|=\mathrm{dist}(z,z')$. If $\varphi_T(z)-z=\varphi_T(z')-z'$, then $\lambda(z)K_T^{1-d}|z'-z|\le|(J_T(z)-I_d)(z'-z)|\le\frac12K_T|z'-z|^2$, and otherwise $2\pi\le K_T|z'-z|$. In both cases $\mathrm{dist}(z,z')\ge s_T\coloneqq e^{-c_3T}$. All fixed points are nondegenerate, so that $\sum_zg(z)/\lambda(z)$ is at most the lower limit as $\varepsilon\downarrow0$ of $|B_\varepsilon|^{-1}$ times the integral of $g$ over $\{x\in\mathbb T^d:\mathrm{dist}(\bar\varphi_T(x),x)<\varepsilon\}$. Arguing in the same way for pairs of points, and using Fatou's lemma and $g(z)/\lambda(z)\le e^{-\varepsilon_1T}$ for the points in \eqref{eq:thetag}, we obtain for $\mathcal D_T\coloneqq\{(x,x')\in\mathbb T^{2d}:\mathrm{dist}(x,x')\ge s_T/2\}$
\begin{equation*}
\E\left[\Theta_g^2\,\middle|\,\F^W_S\right]\le e^{-\varepsilon_1T}\,\E\left[\Theta_g\,\middle|\,\F^W_S\right]+\iint_{\mathcal D_T}g(x)\,g(x')\,p^{(2)}_t(\psi(x),\psi(x');x,x')\,dx\,dx' .
\end{equation*}
By \Cref{lem:twopoint}(ii) the double integral is at most $(2\pi)^{-2d}(\int g\,dx)^2+Ce^{-\rho t}I(g)$, where $I(g)$ denotes the integral over $\mathcal D_T$ of $g(x)\,g(x')$ times $\min\{r^{-q}s^{q-d},s^{-q}r^{q-d}\}$, with $r=\mathrm{dist}(\psi(x),\psi(x'))$ and $s=\mathrm{dist}(x,x')$. For $S=0$ and $g\equiv1$ we have $r=s$ and $I(g)\le CT$. Then $\E[\Theta_g]\to1$ and $\limsup_T\E[\Theta_g^2]\le1$, and hence $\Theta_g\to1$ in $L^2(\Prob)$. Since $\E|\Theta_T-\Theta_g|\to0$ by \eqref{eq:condtrace} and \eqref{eq:thetag}, this proves that $\Theta_T\to1$ in $L^1(\Prob)$.

We turn to the number of fixed points. By \eqref{eq:condgrowth} and (i), it is at most $e^{(\chi_{\mathrm{typ}}+\varepsilon)T}$ with probability tending to one for every $\varepsilon>0$. For the lower bound let $S=(1-\delta)T$. We choose first $\varepsilon_2>0$ with $2d\varepsilon_2<\min\{\varepsilon_1,\rho\delta\}$, then $n\in\mathbb N$ with $4c_1<n\varepsilon_2$ and finally $\varepsilon_3\in(0,\varepsilon_2/16)$, and set $r_0\coloneqq e^{-\varepsilon_2T}$ and $L\coloneqq e^{\varepsilon_3T}$. Let $t_i\coloneqq iS/n$ and $A_i(x)\coloneqq J_{t_{i-1},t_i}(\varphi_{t_{i-1}}(x))$ for $1\le i\le n$, and let $\mathcal G\coloneqq\{x\in\mathbb T^d:\prod_ie(A_i(x))\le L\,e(\partial\psi(x))\}$. We use the argument of (i) with an interval of length one at the end of each interval $[t_{i-1},t_i]$, and see that with probability tending to one the integral of $\prod_ie(A_i(x))$ over $\mathbb T^d$ is at most $e^{((1-\delta)\chi_{\mathrm{typ}}+\varepsilon_3/4)T}$, whereas that of $e(\partial\psi)$ is at least $e^{((1-\delta)\chi_{\mathrm{typ}}-\varepsilon_3/4)T}$. The integral of $e(\partial\psi)$ over the complement of $\mathcal G$ is then at most $L^{-1/2}(2\pi)^d\mathcal E_\omega(S)$. We consider only paths of the noise for which this is true, for which the derivatives of order one and two of $\psi$ are at most $e^{c_1T}$, and for which those of all maps $\varphi_{t_{i-1},t_i}$ are at most $e^{c_1T/n}$. If $c_1$ is large, the probability of these paths tends to one.

Let $x\in\mathcal G$, and let $u_i$, $v_i$ and $j$ be as in \Cref{lem:products} for the matrices $A_i(x)$, whose product is $\partial\psi(x)$. For $y\in\R^d$ let $w_i\coloneqq\varphi_{t_i}(y)-\varphi_{t_i}(x)$, and let $G_x(y)$ be the vector $\beta$ with $\beta_i=u_i\cdot w_n$ for $i\le j$ and $\beta_i=v_i\cdot w_0$ for $i>j$. The vectors $w_i$ solve \eqref{eq:discbvp} with $|\xi_i|\le e^{c_1T/n}|w_{i-1}|^2$, and for two points $y$ and $y'$ the difference of the corresponding vectors $\xi_i$ is at most $e^{c_1T/n}(|w_{i-1}|+|w'_{i-1}|)\,|w_{i-1}-w'_{i-1}|$. Note that $L^3e^{c_1T/n}r_0\to0$. By \Cref{lem:products} and the contraction principle there exists a constant $c>0$, depending only on $d$ and $n$, such that for large $T$ and for every $\beta$ with $|\beta|<r_1\coloneqq cL^{-1}r_0$ there is exactly one $y$ with $G_x(y)=\beta$ and $\max_i|w_i|<r_0$. We denote the open set of these points by $\mathcal U(x)$. The map $G_x$ is injective on the set $\mathcal V(x)$ of all $y$ with $\max_i|w_i|\le2r_0$, and for $y\in\mathcal V(x)$ we have
\begin{equation}\label{eq:boxdet}
e(\partial\psi(y))\le2^d\,|\det\partial G_x(y)| .
\end{equation}
Indeed, the derivatives $\dot w_i$ of $w_i$ in the direction of a boundary value $\dot\beta$ solve \eqref{eq:discbvp} with $|\xi_i|\le2r_0e^{c_1T/n}|\dot w_{i-1}|$, so that $\dot w_0=E\dot\beta$ and $\dot w_n=F\dot\beta$ with matrices $E$ and $F$ of norm at most two for large $T$. Then $\partial G_x(y)=E^{-1}$ and $\partial\psi(y)=FE^{-1}$, and \eqref{eq:boxdet} follows from $\|\Lambda^i(FE^{-1})\|\le2^i\|\Lambda^iE^{-1}\|=2^i\|\Lambda^{d-i}E\|/|\det E|\le2^d/|\det E|$, $0\le i\le d$.

We apply the first part of the proof to $g\coloneqq|\det\partial G_x|\,\mathbf 1_{\mathcal U(x)}$. The integral of $g$ is the volume of the ball $B_{r_1}$. Since $|\det\partial G_x(y)|$ is the modulus of the minor $(u_1\wedge\dots\wedge u_j)\cdot\Lambda^j\partial\psi(y)(v_1\wedge\dots\wedge v_j)$, we have $g\le e(\partial\psi)$. Let $y,y'\in\mathcal U(x)$, and let $b$ and $b'$ be the norms of the vectors that consist of the first $j$ and of the last $d-j$ coordinates of $G_x(y)-G_x(y')$. Then $\mathrm{dist}(\psi(y),\psi(y'))\ge b$ and $\mathrm{dist}(y,y')\ge b'$, and \Cref{lem:products} yields $|y-y'|\le CL\max\{b,b'\}$. Hence the minimum in $I(g)$ is at most $\max\{b,b'\}^{q-d}\min\{b,b'\}^{-q}$. We substitute $\beta=G_x(y)$ and $\beta'=G_x(y')$ and use that $q<1\le j\le d-1$, and we find that $I(g)\le CT\,r_1^d$. By the Cauchy-Schwarz inequality, the conditional probability given $\F^W_S$ that $\mathcal U(x)$ contains a fixed point of $\bar\varphi_T$ is at least
\begin{equation*}
\frac{\E[\Theta_g\mid\F^W_S]^2}{\E[\Theta_g^2\mid\F^W_S]}\ge1-o(1)-C\left(e^{-\varepsilon_1T}+Te^{-\rho\delta T}\right)r_1^{-d}=1-o(1),
\end{equation*}
uniformly in $x\in\mathcal G$. Let $\mathcal G'$ be the set of all $x\in\mathcal G$ for which $\mathcal U(x)$ contains a fixed point of $\bar\varphi_T$. By Markov's inequality, the integral of $e(\partial\psi)$ over $\mathcal G'$ is at least $\frac12(2\pi)^d\mathcal E_\omega(S)$ with probability tending to one. For $z\in\mathrm{Fix}(\bar\varphi_T)$ let $\mathcal W_z$ be the set of all $x\in\mathcal G$ with $z\in\mathcal U(x)$. If $x\in\mathcal W_z$, then $\mathcal W_z\subset\mathcal V(x)$ by the triangle inequality, and $G_x$ maps $\mathcal W_z$ into the ball $B_{4r_0}$. By \eqref{eq:boxdet} and the injectivity of $G_x$, the integral of $e(\partial\psi)$ over $\mathcal W_z$ is at most $2^d|B_{4r_0}|\le1$ for large $T$. As the sets $\mathcal W_z$ cover $\mathcal G'$, we conclude that $\#\mathrm{Fix}(\bar\varphi_T)\ge\frac12(2\pi)^d\mathcal E_\omega(S)$ with probability tending to one. Since $\frac1T\log\mathcal E_\omega(S)\to(1-\delta)\chi_{\mathrm{typ}}$ in probability and $\delta$ is arbitrary, (ii) follows.
\end{proof}

For the flow \eqref{eq:shear}, condition \eqref{eq:span2} holds as well. Indeed, let $x_{i+1}-x_{i+1}'\notin2\pi\mathbb Z$. Then the vectors $(1,1)$, $(\cos x_{i+1},\cos x_{i+1}')$ and $(\sin x_{i+1},\sin x_{i+1}')$ span $\R^2$, so that the values of the fields $f(x_{i+1})\,e_i\in\mathfrak L$ at $x$ and $x'$ yield all pairs of multiples of $e_i$. If $g$ is a linear combination of $\cos$ and $\sin$ with $g'(x_i)\ne0$ and $g'(x_i')\ne0$, then the brackets of these fields with $g(x_i)\,e_{i-1}$ are the fields $g'(x_i)f(x_{i+1})\,e_{i-1}$, up to a multiple of $e_i$, and yield all pairs of multiples of $e_{i-1}$. Continuing in this way we obtain all of $\R^{2d}$. The numbers $\chi_+$, $\chi_{\mathrm{typ}}$ and $\chi$ differ in general, and in \Cref{sec:numerics} we compute them for this flow with $d=2$.

Related results are known for compositions of random maps. If the maps are of class $C^\infty$, the exponential growth rate of the volumes of smooth submanifolds is a.s.\ the topological entropy \cite[Section~3]{KiferYomdin1988}, which for a single map is also the growth rate of the integral of $e(\partial f^j)$. For expanding maps, zeta functions for a fixed sequence of maps are studied in \cite{NakanoSuzuki2026}.

\subsection{Failure of uniqueness}\label{sec:nonunique}

For affine conditions $h_0X_0+h_TX_T=c$ and a large class of SDEs with multiplicative noise, we now use the Rice formula to show that there can be several solution paths, however small $T$ is. We assume that $h_0+h_T$ is invertible, which excludes the periodic condition.

\begin{proposition}[more than one solution]\label{prop:nonunique}
Let \eqref{eq:sde} be uniformly elliptic with coefficients that are $2\pi$-periodic in each coordinate, and let $h(x,y)=h_0x+h_Ty-c$, where $h_0\ne0$ and $h_T$ and $h_0+h_T$ are invertible. Let $\mathfrak g=\R^{d\times d}$, or let $d\ge2$, $\mathfrak g=\{M:\tr M=0\}$ and $\partial\sigma_j(z)\in\mathfrak g$ for all $z$ and $j$. Suppose that, for every $x\in\R^d$, the vectors $(v(x),\partial v(x))$ span $\R^d\times\mathfrak g$, where $v$ runs through the Lie algebra generated by $\sigma_1,\dots,\sigma_n$ alone, and for $d=1$ that $h_0h_T<0$. Then, for every $T>0$, the number of solution paths is a.s.\ finite and odd, and it is at least three with positive probability. In particular, the BVP has at least two different flow solutions.
\end{proposition}

\begin{proof}
We have $H(z)=(h_0+h_T)z+h_T(\varphi_T(z)-z)-c$, where $\varphi_T(z)-z$ is periodic and therefore bounded. Hence the roots of $H$ belong to a compact set, and they are a.s.\ nondegenerate by \Cref{thm:main}(a) with $O=\R^d$. By the homotopy invariance of the Brouwer degree, the signs of $\det\partial_zH$ at the roots add up to the sign $s_0$ of $\det(h_0+h_T)$. Their number is thus finite and odd, and it is at least three if there is a root with the sign $-s_0$. By \eqref{eq:rice} with $G(f,z)=\mathbf 1\{s_0\det\partial_zH_f(z)<0\}$, the expected number of such roots is positive if, for all $x,y\in\R^d$ and both signs $\varsigma=\pm1$,
\begin{equation}\label{eq:bothsigns}
\hat\Prob^{x\to y}\left(\varsigma\det(C+\Jb)>0\right)>0,\qquad C\coloneqq h_T^{-1}h_0 .
\end{equation}
The open set $U\coloneqq\{M:\varsigma\det(C+M)>0\}$ contains positive numbers if $d=1$, since then $C<0$, and for $d\ge2$ it contains matrices of every determinant $\delta>0$. Indeed, let $g$, $g'$, $\gamma$ and $D_s$ be as at the end of the proof of \Cref{thm:nonatomic}, which applies to every matrix $C\ne0$. The matrix $\delta^{1/d}g^{-1}D_sg'^{-1}$ has the determinant $\delta$, and $\det(C+\delta^{1/d}g^{-1}D_sg'^{-1})=\gamma(\delta^{1/d}s)^{d-1}+O(s^{d-2})$ as $s\to\infty$. The sign of $\gamma$ changes if we multiply the first and the last row of $g$ by $-1$, which does not change $\det g$.

Let $t=T/2$, let $\mathcal G$ be the group of matrices with positive determinant, respectively with determinant one if $\mathfrak g=\{M:\tr M=0\}$, and let $M_1$ be the Jacobian at $x$ of the flow of $\dot z=a(z)$ at time $t$. By the support theorem \cite[Theorem~9.4]{FrizHairer2020}, applied after a localization, since the equation for $J$ is linear, the support of the law of $(\varphi_t(x),J_t(x))$ contains $\R^d\times\mathcal GM_1$. To see this, we follow the drift alone up to a time close to $t$ and then use large controls, for which the drift is negligible. By assumption the fields $(\sigma_j(z),\partial\sigma_j(z)M)$ and their brackets span the tangent space of $\R^d\times\mathcal GM_1$ at each of its points, and by Chow's theorem the controls lead to every point of this connected set.

By weak continuity we have $\det\Jb\ge0$ a.s.\ under $\hat\Prob^{c\to y;t}$, and $\det\Jb\ne0$ by \Cref{lem:jacbridge}(iii). We fix $c_0\in\R^d$ and a matrix $N_0$ with $\det N_0>0$ in the support of the law of $\Jb$ under $\hat\Prob^{c_0\to y;t}$. There exist $M_0\in\mathcal GM_1$ with $N_0M_0\in U$ and open neighborhoods $V$ of $N_0$ and $V'$ of $M_0$ such that $NM\in U$ for $N\in V$ and $M\in V'$. The probability $\hat\Prob^{c\to y;t}(\Jb\in V)$ is lower semicontinuous in $c$ and positive at $c_0$, and hence at least some $\eta_0>0$ on a ball $B_\rho(c_0)$. By \eqref{eq:jacmarkov} and \eqref{eq:flowdis}, $\hat\Prob^{x\to y}(\Jb\in U)$ is therefore at least
\begin{equation*}
\eta_0\,\inf_{c\in B_\rho(c_0)}\frac{p_t(c,y)}{p_T(x,y)}\;\Prob\left(\varphi_t(x)\in B_\rho(c_0),\ J_t(x)\in V'\right)>0,
\end{equation*}
which proves \eqref{eq:bothsigns}. The smallest and the largest root in the lexicographic order are measurable as in the proof of \Cref{thm:exist}, and by \Cref{thm:subst} they define two flow solutions, which differ with positive probability.
\end{proof}

An example with $d=2$ and $n=4$ is $\sigma(x)=(e_1,\,e_2,\,\kappa\sin x_2\,e_1,\,\kappa\sin x_1\,e_2)$ with $\kappa\ne0$, the standard basis $e_1,e_2$ and any smooth periodic drift. The assumptions hold with $\mathfrak g=\{M:\tr M=0\}$, since the Lie algebra generated by $\sigma_1,\dots,\sigma_4$ contains the fields of the example after \Cref{thm:growth}. For constant $\sigma$ we have $\|J_T(z)-I_d\|\le e^{T\sup\|\partial a\|}-1$, and by \Cref{thm:uniq} the solution is unique for small $T$. For multiplicative noise, on the other hand, several solutions can occur on arbitrarily short time intervals. This does not contradict the uniqueness for short times in \cite{LejayMarty2023}, where the time depends upon the driving path. For $d=1$ the assumption $h_0h_T<0$ cannot be dropped, since for $h_0h_T>0$ the solution is unique for every $T$ by \Cref{thm:uniq}.

\subsection{Equilibria of an elastic line}\label{sec:line}

We apply \Cref{prop:coarea} to a question from statistical physics. Let $c_1,\dots,c_r>0$, and consider an elastic line $u\colon[0,T]\to\R$ with free ends in a random potential $V$ and under a constant force $f\in\R$. Its energy is $\int_0^T(\frac12\dot u_t^2-fu_t)\,dt+\int_0^TV(dt,u_t)$ with $V(dt,x)\coloneqq\sum_{k=1}^rc_k(\cos(kx)\,dW^{2k-1}_t+\sin(kx)\,dW^{2k}_t)$. The potential is white in $t$, and in $x$ it is stationary with the covariance function $R(x)=\sum_kc_k^2\cos(kx)$. The equilibria are the critical points of the energy, i.e.~the solutions of the SDE
\begin{equation}\label{eq:line}
du_t=v_t\,dt,\qquad dv_t=-f\,dt+\sum_{k=1}^rk\,c_k\left(\cos(ku_t)\,dW^{2k}_t-\sin(ku_t)\,dW^{2k-1}_t\right)
\end{equation}
with $v_0=v_T=0$, and we count them modulo $2\pi$. We call an equilibrium stable if the second variation of the energy is positive definite. In \cite{FyodorovLeDoussalRossoTexier2018} a Rice formula shows that the mean number of all equilibria grows at the rate $C\,R''''(0)^{1/3}-f^2/(2|R''(0)|)$ with $C\approx0.46$. The same is derived there for the stable equilibria with a constant $C_{\mathrm{st}}$ that is left open. Both rates yield bounds on the depinning threshold, i.e.~the force above which a long line has no equilibrium.

\begin{proposition}[elastic line]\label{prop:line}
Let $\mathcal N$ and $\mathcal N_{\mathrm{st}}$ be the numbers of all and of the stable equilibria, let $\zeta$ be the solution of $\ddot\zeta_t=R''''(0)^{1/2}\,\zeta_t\,\dot B_t$ with $\zeta_0=1$ and $\dot\zeta_0=0$ for a one-dimensional Brownian motion $B$, and set $\kappa_T\coloneqq(2\pi/(|R''(0)|\,T))^{1/2}\,e^{-f^2T/(2|R''(0)|)}$.
\begin{enumerate}[(i)]
\item We have $\E[\mathcal N]=\kappa_T\,\E[|\dot\zeta_T|]$ and $\E[\mathcal N_{\mathrm{st}}]=\kappa_T\,\E[\dot\zeta_T\,\mathbf 1\{\dot\zeta_T>0,\ \zeta>0\text{ on }[0,T]\}]$.
\item Let $-C_{\mathrm{st}}$ be the smallest eigenvalue of the operator $-\frac12\partial_z^2+\frac12z^4-2z$ on $L^2(\R)$. There exists $c>0$ such that $\E[\mathcal N_{\mathrm{st}}]=(c+o(1))\,\kappa_T\exp(C_{\mathrm{st}}R''''(0)^{1/3}T)$ as $T\to\infty$.
\item Almost surely, there is an equilibrium if and only if there is a stable one. If $f^2>2C_{\mathrm{st}}|R''(0)|R''''(0)^{1/3}$, the probability that there is an equilibrium thus tends to zero exponentially as $T\to\infty$.
\end{enumerate}
\end{proposition}

\begin{proof}
(i) Since $u$ is continuously differentiable, the integrals in \eqref{eq:line} are defined path by path through integration by parts, and the solution is determined by $(u_s,v_s)$ for any $s$. For $v_0=0$ let $\zeta_t\coloneqq\partial u_t/\partial u_0$. Then $v_t=-ft+M_t$ and $d\dot\zeta_t=\zeta_t\,dN_t$, where $M$ and $N$ are continuous martingales with $d\langle M\rangle_t=|R''(0)|\,dt$, $d\langle N\rangle_t=R''''(0)\,dt$ and $d\langle M,N\rangle_t=0$, and thus independent multiples of Brownian motions. For fixed initial values $(u,v)$ is Gaussian, and \Cref{ass:dens} holds. We apply \Cref{prop:coarea} with $E=\R\times\{0\}$ and $h((u,v),(u',v'))=v'$, for which $\lambda=|\dot\zeta_T|$. Hence a.s.\ $\dot\zeta_T\ne0$ at all equilibria. We choose functions $G$ of $\zeta$ that are multiplied by $\mathbf 1\{0\le u_0<2\pi\}$. Since $\zeta$ depends only on $N$ and $(u,v)$ only on $M$, the law of $\zeta$ is the same under all bridges by \eqref{eq:flowdis} and weak continuity. The integral of $p_T((u,0),(u',0))$ over $u\in[0,2\pi)$ and $u'\in\R$ is $2\pi$ times the density of $M_T-fT$ at zero, i.e.~$\kappa_T$, and the first formula follows. The second variation is $q(\eta)=\int_0^T\dot\eta_t^2\,dt+\int_0^T\eta_t^2\,dN_t$ for $\eta\in H^1(0,T)$. If $\zeta>0$ on $[0,T]$, then $q(\eta)=\int_0^T(\dot\eta_t-\dot\zeta_t\eta_t/\zeta_t)^2dt+\eta_T^2\,\dot\zeta_T/\zeta_T$ by integration by parts, and if $\zeta_s=0$ for some $s\le T$, then $q(\zeta\mathbf 1_{[0,s]})=0$. Therefore an equilibrium is stable if and only if $\zeta>0$ on $[0,T]$ and $\dot\zeta_T>0$, and we obtain the second formula.

(ii) By a linear change of time we may assume that $R''''(0)=1$. The process $z\coloneqq\dot\zeta/\zeta$ solves $dz=dB-z^2dt$ with $z_0=0$ up to the first zero $\tau$ of $\zeta$, at which it explodes, and $\zeta_t=\exp(\int_0^tz_s\,ds)$ for $t<\tau$. By Girsanov's theorem and It\^o's formula for $B^3$ we obtain, with $A_T\coloneqq\int_0^T(2B_t-\frac12B_t^4)\,dt$,
\begin{equation*}
\E\Big[z_T^+e^{\int_0^Tz_t\,dt}\,\mathbf 1\{\tau>T\}\Big]=\E\Big[B_T^+e^{A_T-B_T^3/3}\Big]=\int_0^\infty k_T(0,z)\,z\,e^{-z^3/3}\,dz,
\end{equation*}
where the left-hand side is the last expectation in (i), and $k_T$ is the kernel of $e^{-T\mathsf H}$ for the operator $\mathsf H$ in (ii) by the Feynman-Kac formula. This operator has a discrete spectrum, and its smallest eigenvalue is simple and has a positive normalized eigenfunction $\psi$. Hence $e^{-C_{\mathrm{st}}T}k_T(0,\cdot)\to\psi(0)\,\psi$ in $L^2(\R)$ as $T\to\infty$, and the claim follows.

(iii) Let $u^*$ be an equilibrium, and let $\Pi u\coloneqq\max\{u^*-2\pi,\min\{u,u^*\}\}$. We replace $V(dt,x)$ for $x>u^*_t$ and for $x<u^*_t-2\pi$ by its linearization in $x$ at $u^*_t$ and at $u^*_t-2\pi$, respectively. Since $u^*$ and $u^*-2\pi$ solve \eqref{eq:line}, the modified energy of $u\in H^1(0,T)$ is that of $\Pi u$ plus $\frac12\int_0^T|\frac d{dt}(u-\Pi u)|^2dt$ by integration by parts. By compactness it has a minimizer $\bar u$ with $u^*-2\pi\le\bar u\le u^*$, which is then also an equilibrium for $V$. If $\bar u$ touches $u^*$, then the derivatives agree at this time as well, so that $\bar u=u^*$. In this case, and similarly for $u^*-2\pi$, we have $q(\eta)\ge0$ for all $\eta$ with one sign, and hence for all $\eta$ because $q(\eta)=q(|\eta|)$. Otherwise $\bar u$ is a local minimizer of the energy, and again $q\ge0$. If $q(\eta)=0$ for some $\eta\ne0$, then $\eta$ is a multiple of $\zeta$ and $\dot\zeta_T=0$, which we excluded in (i). Thus $\bar u$ is stable. The last claim follows from (ii) and Markov's inequality.
\end{proof}

For $f=0$ there is always a stable equilibrium, since the energy attains its minimum. Numerically we find $C_{\mathrm{st}}\approx0.3567$. In units of $(|R''(0)|R''''(0)^{1/3})^{1/2}$, the depinning threshold is therefore at most $(2C_{\mathrm{st}})^{1/2}\approx0.845$. The bound of \cite{FyodorovLeDoussalRossoTexier2018} from the number of all equilibria is $(2C)^{1/2}\approx0.963$, and the simulations there suggest a value of about $0.59$. For forces between $0.845$ and $0.963$, the mean number of equilibria grows exponentially with $T$, although there is no equilibrium with probability tending to one. The mean number of solutions can thus be dominated by rare paths of the noise.

\section{Simulation by guided proposals}\label{sec:sim}

By \Cref{thm:main,prop:tube}, expected sums over the solution paths and expectations under the conditioned law are integrals over bridges, whose laws involve the transition density. As in \cite{SchauerVdMvZ2017} for a fixed endpoint, we replace this density by explicit kernels and correct by a likelihood ratio; see also \cite{BeskosCrisanJasraKantasRuzayqat2021}. The kernels in these works are Gaussian, and for multiplicative noise the likelihood ratio can then have infinite variance (\Cref{prop:infinite}). We construct kernels for which it is bounded, and in \Cref{sec:standard} we compare them with the proposals of Delyon and Hu \cite{DelyonHu2006} and of Durham and Gallant \cite{DurhamGallant2002}. For additive noise, which may be degenerate, the bridges of a linear SDE can serve as proposals (\Cref{prop:additive}). Until then we assume that \eqref{eq:sde} is uniformly elliptic.

\subsection{Guided flows}\label{sec:proposals}

For $y\in\R^d$ let $V^y\in C^2(\R^d;[0,\infty))$ and $\Gamma^y\in C^2(\R^d)$, with $V^y(z)$ and $\Gamma^y(z)$ Borel in $(y,z)$. We assume that $\Gamma^y(y)=0$, that $\Gamma^y$ is bounded together with its derivatives up to order two, uniformly in $y$, and that there exist constants $C\ge c>0$ such that, for all $y,z\in\R^d$,
\begin{equation}\label{eq:V}
\begin{gathered}
c|z-y|^2\le V^y(z)\le C|z-y|^2,\qquad|\nabla V^y(z)|\le C|z-y|,\\
\|\nabla^2V^y(z)-\Sigma(y)^{-1}\|\le C\min\{1,|z-y|\},
\end{gathered}
\end{equation}
\begin{equation}\label{eq:eik}
\tfrac12\nabla V^y(z)^{\top}\,\Sigma(z)\,\nabla V^y(z)\le V^y(z).
\end{equation}
For $t\in[0,T)$ and $z\in\R^d$ we define the kernels
\begin{equation*}
\tilde p^{\,y}(t,z)\coloneqq\left(2\pi(T-t)\right)^{-d/2}\left(\det\Sigma(y)\right)^{-1/2}\exp\left(-\frac{V^y(z)}{T-t}+\Gamma^y(z)\right).
\end{equation*}
One can take $\Gamma^y=0$, and a better choice is given in \Cref{lem:kernels}(iii). The inequality \eqref{eq:eik} means that $(2V^y)^{1/2}$ is Lipschitz with constant one for the distance $d_\Sigma$ of the Riemannian metric $\Sigma^{-1}$, so that $V^y\le\frac12d_\Sigma(\cdot,y)^2$. Since $p_{T-t}(z,y)$ behaves like $\exp(-d_\Sigma(z,y)^2/(2(T-t)))$ on the exponential scale as $t\uparrow T$, the kernel then decays no faster than the transition density that it replaces. We set $v^y(t,z)\coloneqq\nabla_z\log\tilde p^{\,y}(t,z)=-\nabla V^y(z)/(T-t)+\nabla\Gamma^y(z)$ and $\Xi^y\coloneqq(\partial_t+\Lop)\tilde p^{\,y}/\tilde p^{\,y}$, with $\Lop$ acting on $z$. That is,
\begin{equation}\label{eq:Xi}
\begin{aligned}
\Xi^y(t,z)={}&\frac{\frac12\nabla V^{y\top}\Sigma\nabla V^y-V^y}{(T-t)^2}+\frac{d-\tr(\Sigma\nabla^2V^y)-2(b+\Sigma\nabla\Gamma^y)\cdot\nabla V^y}{2(T-t)}\\
&+\Lop\Gamma^y+\tfrac12\nabla\Gamma^{y\top}\Sigma\nabla\Gamma^y,
\end{aligned}
\end{equation}
where the right-hand side is evaluated at $z$. By \eqref{eq:V} the two numerators are bounded by $C|z-y|^3$ and $C|z-y|$, respectively, by \eqref{eq:eik} the first one is not positive, and the terms in the second line are bounded. Hence, with $C$ independent of $y$,
\begin{equation}\label{eq:Xibound}
|\Xi^y(t,z)|\le C\,\frac{|z-y|^3}{(T-t)^2}+C\,\frac{|z-y|}{T-t}+C,\qquad\Xi^y(t,z)\le C\,\frac{|z-y|}{T-t}+C.
\end{equation}

For $x,y\in\R^d$, the guided bridge from $x$ to $y$ is the solution of the It\^o equation
\begin{equation*}
dX_t=\left[b(X_t)+\Sigma(X_t)\,v^y(t,X_t)\right]dt+\sigma(X_t)\,dW_t,\quad t\in[0,T),\qquad X_0=x .
\end{equation*}
Its coefficients are locally Lipschitz in $z$ and of linear growth, uniformly on $[0,t_1]$ for $t_1<T$, so that it has a unique strong solution. This process solves the It\^o form of \eqref{eq:sde} driven by $\bar W\coloneqq W+\int_0^\cdot\sigma(X_s)^{\top}v^y(s,X_s)\,ds$. The \emph{guided flow} $\bar\varphi$ is the flow of the latter equation on $[0,T)$, i.e.
\begin{equation}\label{eq:gflow}
d\bar\varphi_t(z)=b(\bar\varphi_t(z))\,dt+\sigma(\bar\varphi_t(z))\left[dW_t+\sigma(X_t)^{\top}v^y(t,X_t)\,dt\right],\quad\bar\varphi_0(z)=z .
\end{equation}
In particular $\bar\varphi_\cdot(x)=X$, and $\partial_z\bar\varphi_t(x)$ solves the linear equation that one obtains by differentiating \eqref{eq:gflow}. We write $\E^\circ_{x,y}$ for the expectation and let
\begin{equation*}
\Psi_t\coloneqq\exp\left(\int_0^t\Xi^y(s,X_s)\,ds\right),\quad t<T,\qquad\Psi\coloneqq\liminf_{t\uparrow T}\Psi_t .
\end{equation*}

\begin{theorem}[guided flows]\label{thm:guided}
Assume \eqref{eq:V} and \eqref{eq:eik}, and let $x,y\in\R^d$.
\begin{enumerate}[(i)]
\item Almost surely on $\{\Psi>0\}$, the stopped flows $\bar\varphi_{\cdot\wedge t}$ converge in $\mathfrak F$ as $t\uparrow T$. We denote the limit again by $\bar\varphi$. For all measurable $G\colon\mathfrak F\to[0,\infty)$,
\begin{equation}\label{eq:flowlr}
p_T(x,y)\,\E^{x\to y}_{\mathfrak F}[G]=\tilde p^{\,y}(0,x)\,\E^\circ_{x,y}\left[G(\bar\varphi)\,\Psi\right],
\end{equation}
where the product is taken to be zero on $\{\Psi=0\}$.
\item For every $r\ge1$ there exist constants $C_r,c_r>0$, which do not depend on $x$ and $y$, such that $\tilde p^{\,y}(0,x)\,\E^\circ_{x,y}[\Psi^r]\le C_r\,e^{-c_r|x-y|^2}$.
\item Suppose that there exists $c_0>0$ such that, for all $y,z\in\R^d$,
\begin{equation}\label{eq:eikstrict}
\tfrac12\nabla V^y(z)^{\top}\,\Sigma(z)\,\nabla V^y(z)\le\left(1-c_0\min\{1,|z-y|^2\}\right)V^y(z).
\end{equation}
Then $\Psi_t\le\exp(C(T+T^{1/3}))$ for all $t<T$, with a constant $C$ that depends neither on $x$ and $y$ nor on $\omega$.
\end{enumerate}
\end{theorem}

\begin{proof}
We first relate the guided flow to the flow $\varphi$ of \eqref{eq:sde}. Let $\xi_t\coloneqq\varphi_t(x)$ and
\begin{equation*}
D_t\coloneqq\frac{\tilde p^{\,y}(t,\xi_t)}{\tilde p^{\,y}(0,x)}\,\exp\left(-\int_0^t\Xi^y(s,\xi_s)\,ds\right),\qquad t<T .
\end{equation*}
By It\^o's formula, $D$ is the stochastic exponential of the process $\int_0^\cdot v^y(s,\xi_s)^{\top}\sigma(\xi_s)\,dW_s$. Since $v^y$ has linear growth in $z$, uniformly on $[0,t]$ for $t<T$, $D$ is a martingale on $[0,T)$, and it follows from Girsanov's theorem that $(\xi,W)$ has under $D_t\cdot\Prob$ the law of $(X,\bar W)$ on $[0,t]$. As the flow is a functional of the driving path, we obtain, for all Borel functions $F\ge0$ on $\mathfrak F$,
\begin{equation}\label{eq:key}
\tilde p^{\,y}(0,x)\,\E^\circ_{x,y}\left[F(\bar\varphi_{\cdot\wedge t})\,\Psi_t\right]=\E\left[F(\varphi_{\cdot\wedge t})\,\tilde p^{\,y}(t,\varphi_t(x))\right],\qquad t<T .
\end{equation}

(ii) We apply \eqref{eq:key} to $F=\Psi_t^{r-1}$, regarded as a function of the path started at $x$. By \eqref{eq:Xibound} and Jensen's inequality for the probability measure $(4T(T-s))^{-1/2}ds$ on $[0,T]$, we have
\begin{equation*}
\exp\left((r-1)\int_0^t\Xi^y(s,\xi_s)\,ds\right)\le C\int_0^T\exp\left(\frac{C\,|\xi_s-y|}{(T-s)^{1/2}}\,\mathbf 1\{s\le t\}\right)\frac{ds}{(4T(T-s))^{1/2}} .
\end{equation*}
We now use twice that the convolution of two Gaussian kernels is Gaussian. By the Markov property, \eqref{eq:aronson} and \eqref{eq:V}, the conditional expectation of $\tilde p^{\,y}(t,\xi_t)$ given $\F^W_s$ is at most $C(T-s)^{-d/2}\exp(-c|\xi_s-y|^2/(T-s))$ for $s\le t$, and its product with the exponential in the last integral has a bound of the same form, with other constants. By \eqref{eq:aronson} again, the expectation of this bound does not exceed $C\exp(-c|x-y|^2)$. For $s>t$ we use the first bound at time $0$ instead. This shows that $\tilde p^{\,y}(0,x)\,\E^\circ_{x,y}[\Psi_t^r]\le C_re^{-c_r|x-y|^2}$ for all $t<T$, and (ii) follows from Fatou's lemma.

(i) By the bound that we proved for $\Psi_t$, there exist $t_k\uparrow T$ and $\Psi^*\ge0$ such that $\Psi_{t_k}\to\Psi^*$ weakly in $L^2$. Let $T/2\le s<T$, and let $F$ be bounded and continuous on $\mathfrak F$. By \eqref{eq:V} and since $\Gamma^y(y)=0$, the measures $\tilde p^{\,y}(t,z)\,dz$ converge weakly to the Dirac measure at $y$ as $t\uparrow T$, and therefore the conditional expectation of $\tilde p^{\,y}(t,\xi_t)$ given $\F^W_s$ converges boundedly to $p_{T-s}(\xi_s,y)$. We apply \eqref{eq:key} at the times $t_k$ to the function $f\mapsto F(f_{\cdot\wedge s})$ and let $k\to\infty$. Together with \eqref{eq:stopped} this yields
\begin{equation*}
\tilde p^{\,y}(0,x)\,\E^\circ_{x,y}\left[F(\bar\varphi_{\cdot\wedge s})\,\Psi^*\right]=\E\left[F(\varphi_{\cdot\wedge s})\,p_{T-s}(\varphi_s(x),y)\right]=p_T(x,y)\,\E^{x\to y}_{\mathfrak F}\left[F(f_{\cdot\wedge s})\right].
\end{equation*}
Thus, under the probability measure with density $(\tilde p^{\,y}(0,x)/p_T(x,y))\,\Psi^*$, the process $(\bar\varphi_{\cdot\wedge s})_{s<T}$ has the law of $(f_{\cdot\wedge s})_{s<T}$ under $\Prob^{x\to y}_{\mathfrak F}$. Since $f_{\cdot\wedge s}\to f$ in $\mathfrak F$ as $s\uparrow T$, the flows $\bar\varphi_{\cdot\wedge s}$ converge a.s.\ on $\{\Psi^*>0\}$, and \eqref{eq:flowlr} holds with $\Psi^*$ instead of $\Psi$.

It remains to show that $\Psi^*=\Psi$ a.s. For the bridge $\Prob^{x\to y}$, which is the law of $f_\cdot(x)$ under $\Prob^{x\to y}_{\mathfrak F}$, we have $\E^{x\to y}[|X_s-y|^p]\le C(T-s)^{p/2}$ for $p\ge1$ by \eqref{eq:aronson}, and hence $\E^{x\to y}[\int_0^T|\Xi^y(s,X_s)|\,ds]<\infty$ by \eqref{eq:Xibound}. Consequently, a.s.\ on $\{\Psi^*>0\}$, $\Psi_t$ converges to $\Psi\in(0,\infty)$, and $\Psi=\Psi^*$ there because $(\Psi_{t_k})$ is bounded in $L^2$. On the other hand, $\E^\circ_{x,y}[\Psi_{t_k}\mathbf 1\{\Psi^*=0\}]\to0$, and Fatou's lemma shows that $\Psi=0$ a.s.\ on $\{\Psi^*=0\}$.

(iii) By \eqref{eq:eikstrict} and \eqref{eq:V}, we have $\Xi^y(t,z)\le-cc_0\min\{\rho^2,\rho^4\}/(T-t)^2+C\rho/(T-t)+C$ with $\rho=|z-y|$. Maximizing over $\rho\ge0$, we see that $\Xi^y(t,z)\le C(1+(T-t)^{-2/3})$ with another constant $C$, and the claim follows by integration over $[0,T]$.
\end{proof}

For Gaussian kernels and functionals of the path from $x$ alone, \eqref{eq:flowlr} is \cite[Theorem~1]{SchauerVdMvZ2017}. The bound in (iii) also holds on time grids. Let $0=t_0<\dots<t_N=T$, and let $(X_{t_i})$ be the result of any discretization of the guided bridge. If we replace $\Psi$ by the left-point weight $\exp(\sum_{i<N}(t_{i+1}-t_i)\,\Xi^y(t_i,X_{t_i}))$, then the bound is preserved, because our bound for $\Xi^y$ increases in $t$. The guided bridges can therefore also be used for rejection sampling, but the bound can be large. For the examples (E1) and (E2) of \Cref{sec:numerics} and $64$ random endpoints $y$, its logarithm, i.e.~the integral over $[0,T]$ of the supremum of $\Xi^y$ over $z$, has the medians $1.7$ and $2.6$ and the maxima $12.4$ and $14.6$. For elliptic diffusions with state-dependent noise, exact rejection methods based on a parametrix expansion are proposed in \cite{BlanchetJinLiu2026}.

\begin{lemma}[choice of the kernels]\label{lem:kernels}
\begin{enumerate}[(i)]
\item If $\sigma$ is constant, then \eqref{eq:V} holds for $V^y(z)=\frac12(z-y)^{\top}\Sigma^{-1}(z-y)$, and there is equality in \eqref{eq:eik}.
\item In general, let $U^y(z)\coloneqq\frac12(z-y)^{\top}\Sigma(\bar z)^{-1}(z-y)$ with $\bar z\coloneqq y+\frac12(1+|z-y|^2)^{-1/2}(z-y)$. For every $c_2>0$ and all sufficiently large $c_1$, the functions $V^y\coloneqq U^y(1+c_2U^y)/(1+(c_1+c_2)U^y)$ satisfy \eqref{eq:V} and \eqref{eq:eikstrict}.
\item Let $V^y$ be as in (ii), with \eqref{eq:eikstrict}, and let $\Gamma^y(z)\coloneqq(1+|\gamma^y|^2|z-y|^2)^{-1/2}\,\gamma^y\cdot(z-y)$ with $\gamma^y\coloneqq\Sigma(y)^{-1}(\frac12\,\mathrm{div}\,\Sigma(y)-b(y))-\frac14\nabla\log\det\Sigma(y)$, where $(\mathrm{div}\,\Sigma)_i\coloneqq\sum_l\partial_l\Sigma_{li}$. Then $|\Gamma^y|\le1$, the second numerator in \eqref{eq:Xi} is bounded by $C\min\{|z-y|,|z-y|^2\}$, and in \Cref{thm:guided}(iii) we have $\Psi_t\le e^{CT}$ for all $t<T$.
\end{enumerate}
\end{lemma}

\begin{proof}
Part (i) is immediate. For (ii), we write $e=z-y$ and $\Lambda=\Sigma^{-1}$, and drop the index $y$. Since the derivatives of $\bar z$ of order $j$ in $z$ are bounded by $C(1+|e|)^{-j}$ for $j=1,2$, $U$ satisfies \eqref{eq:V}. For $|e|\le1$ we have $\bar z=y+\frac12e+O(|e|^3)$, and therefore
\begin{equation*}
\partial_iU(z)=(\Lambda(\bar z)e)_i+\tfrac14e^{\top}\partial_i\Lambda(\bar z)e+O(|e|^4),\qquad\Sigma(z)=\Sigma(\bar z)+\tfrac12\sum_{i=1}^de_i\,\partial_i\Sigma(\bar z)+O(|e|^2).
\end{equation*}
Since $\partial_i\Sigma=-\Sigma\,(\partial_i\Lambda)\,\Sigma$, the terms of third order in $\frac12\nabla U^{\top}\Sigma\nabla U$ cancel, and this function equals $U+O(|e|^4)$. For $|e|\ge1$ it is $O(|e|^2)$. Hence there exists $c_3$ such that $\frac12\nabla U^{\top}\Sigma\nabla U\le(1+c_3\min\{1,|e|^2\})\,U$. We have $V=\phi(U)$ with $\phi(s)=s/(1+\beta(s))$ and $\beta(s)=c_1s/(1+c_2s)$. Since $0\le s\beta'(s)\le\beta(s)$, it follows that $s\,\phi'(s)^2/\phi(s)=(1+\beta-s\beta')^2/(1+\beta)^3\le1/(1+\beta(s))$, and we obtain
\begin{equation}\label{eq:rule}
\tfrac12\nabla V^{\top}\Sigma\nabla V=\phi'(U)^2\,\tfrac12\nabla U^{\top}\Sigma\nabla U\le\frac{1+c_3\min\{1,|e|^2\}}{1+\beta(U)}\,V .
\end{equation}
As $U\ge c|e|^2$ for some $c>0$, we have $\beta(U)\ge c\,c_1(1+c\,c_2)^{-1}\min\{1,|e|^2\}$, and \eqref{eq:eikstrict} holds if $c\,c_1>c_3(1+c\,c_2)$. Finally, $V$ inherits \eqref{eq:V} from $U$, because $\phi(s)\ge c_2s/(c_1+c_2)$, $\phi'(0)=1$, and $\phi'(s)$, $\phi''(s)$ and $s\phi''(s)$ are bounded.

For (iii), let $|e|\le1$. We have $V=\frac12e^{\top}\Lambda(y)e+\frac14\sum_ke_k\,e^{\top}\partial_k\Lambda(y)e+O(|e|^4)$, where the derivatives of order two of the remainder are $O(|e|^2)$. Since $\tr(\Sigma\,\partial_k\Lambda)=-\partial_k\log\det\Sigma$ and $\sum_l(\Sigma\,\partial_l\Lambda)_{lj}=-(\Lambda\,\mathrm{div}\,\Sigma)_j$, we obtain at the point $z$
\begin{align*}
\tr(\Sigma\nabla^2V)&=d+\left(\tfrac12\nabla\log\det\Sigma-\Lambda\,\mathrm{div}\,\Sigma\right)(y)\cdot e+O(|e|^2),\\
(b+\Sigma\nabla\Gamma)\cdot\nabla V&=\left(\Lambda(y)b(y)+\gamma\right)\cdot e+O(|e|^2).
\end{align*}
By the choice of $\gamma$ the terms of first order in the second numerator cancel. For $|e|\ge1$ this numerator is $O(|e|)$ by \eqref{eq:V}. With $\rho=|e|$ and $\tau=T-t$, it follows that $\Xi^y\le-cc_0\min\{\rho^2,\rho^4\}/\tau^2+C\min\{\rho,\rho^2\}/\tau+C$, which is bounded.
\end{proof}

For $z$ close to $y$ the point $\bar z$ is close to their midpoint, and it is this choice that removes the terms of third order. The bound $|\Gamma^y|\le1$ matters if the noise is nearly degenerate, because $|\gamma^y|$ is then large, and a large factor $e^{\Gamma^y}$ would lead to rare but very large weights. In practice, one fixes a small $c_2$ and finds by a search over $y$ and $z$ the smallest $c_1$ for which \eqref{eq:eik} holds.

\subsection{Gaussian kernels}\label{sec:gauss}

The guided proposals of \cite{SchauerVdMvZ2017} use the transition densities of linear SDEs whose diffusion matrix agrees with $\Sigma(y)$ at time $T$. Then \eqref{eq:eik} fails in general. The next result shows that moments of the weights are infinite if, on average along some line, $\Sigma$ is larger than $\Sigma(y)$ in a suitable direction.

\begin{proposition}[Gaussian kernels]\label{prop:infinite}
Let $y\in\R^d$, and let $\tilde p^{\,y}(t,z)$ be the transition density from $(t,z)$ to $(T,y)$ of a linear equation $d\tilde X_t=(\tilde B(t)\tilde X_t+\tilde\beta(t))\,dt+\tilde\sigma(t)\,dW_t$ with $C^1$ coefficients on $[0,T]$, such that $\tilde\sigma\tilde\sigma^{\top}$ is positive definite on $[0,T]$ and equal to $\Sigma(y)$ at time $T$. Define $v^y$, $\Xi^y$, $\Psi$ and $\E^\circ_{x,y}$ with this kernel as in \Cref{sec:proposals}. Let $z_0,e\in\R^d$ with $|e|=1$ be such that the limits
\begin{equation*}
\bar\Sigma\coloneqq\lim_{L\to\infty}\frac1L\int_0^L\Sigma(z_0+ue)\,du,\qquad\bar\nu\coloneqq\lim_{L\to\infty}\frac1L\int_0^Le^{\top}\Sigma(z_0+ue)^{-1}e\,du
\end{equation*}
exist. If $r\ge1$ and $(r-1)\,e^{\top}\Sigma(y)^{-1}(\bar\Sigma-\Sigma(y))\Sigma(y)^{-1}e>\frac14\bar\nu$, then $\E^\circ_{x,y}[\Psi^r]=\infty$ for all $x\in\R^d$.
\end{proposition}

\begin{proof}
Let $\Phi(T,t)$ be the fundamental matrix of the linear equation, let $\mu_t(z)$ be the mean of $\tilde X_T$ given $\tilde X_t=z$, and let $K_t\coloneqq\int_t^T\Phi(T,s)\tilde\sigma\tilde\sigma^{\top}(s)\Phi(T,s)^{\top}ds$. Then $v^y(t,z)=\Phi(T,t)^{\top}K_t^{-1}(y-\mu_t(z))$ and
\begin{equation*}
\Xi^y=(b-\tilde B(t)z-\tilde\beta(t))\cdot v^y+\tfrac12\tr\left[(\Sigma-\tilde\sigma\tilde\sigma^{\top}(t))(v^yv^{y\top}+\partial_zv^y)\right].
\end{equation*}
The proof of \eqref{eq:key} applies to this kernel. By \cite[Theorems~1 and~2]{SchauerVdMvZ2017} and the formula for the density on $\F_t$ in their proof, $\E^\circ_{x,y}[\Psi\mid\F_t]=\Psi_t\,p_{T-t}(X_t,y)/\tilde p^{\,y}(t,X_t)$ for $t<T$. Using Jensen's inequality and \eqref{eq:key}, we find that $\tilde p^{\,y}(0,x)\,\E^\circ_{x,y}[\Psi^r]\ge\E^x[e^A]$ with
\begin{equation*}
A\coloneqq(r-1)\int_0^t\Xi^y(s,X_s)\,ds+r\log p_{T-t}(X_t,y)-(r-1)\log\tilde p^{\,y}(t,X_t).
\end{equation*}
Let $\delta\in(0,T)$, let $\zeta\ge0$ be a piecewise linear function with compact support in $(T-\delta,T)$ that is constant on no interval on which it is positive, and let $t<T$ be such that $\zeta=0$ on $[t,T)$. For $R>0$ and $\kappa\ge1$ let $\Prob'$ be the law of the solution of
\begin{equation*}
dX_s=\left[b(X_s)+R\,\dot\zeta(s)e-\kappa Y_s\right]ds+\sigma(X_s)\,dW_s,\quad X_0=x,\qquad Y_s\coloneqq X_s-z_0-R\,\zeta(s)e .
\end{equation*}
By the Gibbs variational principle, with $\Sigma^{-1}$ evaluated at $X_s$,
\begin{equation*}
\log\E^x[e^A]\ge\E'[A]-\frac12\,\E'\left[\int_0^t\big(R\dot\zeta e-\kappa Y_s\big)^{\top}\Sigma^{-1}\big(R\dot\zeta e-\kappa Y_s\big)ds\right].
\end{equation*}
Since $b$ and $\sigma$ are bounded, $\E'[|Y_s|^2]\le C(\kappa^{-1}+e^{-2\kappa s}|x-z_0|^2)$ with a constant that does not depend on $R$. We divide by $R^2$ and let first $R\to\infty$ and then $\kappa\to\infty$. The last two terms of $\E'[A]$ do not contribute, since $\zeta(t)=0$ and by \eqref{eq:aronson}. As $s\uparrow T$ we have $\Phi(T,s)\to I_d$ and $(T-s)^{-1}K_s\to\Sigma(y)$, so that $v^y(s,X_s)$ is asymptotic to $-R\,\zeta(s)\,(\Sigma(y)^{-1}e+O(T-s))/(T-s)$ as $R\to\infty$. On $\{\zeta>0\}$ the point $z_0+R\,\zeta(s)e$ runs through a half-line with a speed proportional to $R$. Therefore the functions of $\Sigma$ in the last two displays can be replaced by their averages, and the contribution of $Y_s$ to their arguments vanishes as $\kappa\to\infty$. We conclude that the lower limit of $R^{-2}\log\E^x[e^A]$ is at least
\begin{equation*}
\frac12\left((r-1)\,q-C\delta\right)\int_0^T\frac{\zeta(s)^2}{(T-s)^2}\,ds-\frac{\bar\nu}2\int_0^T\dot\zeta(s)^2\,ds
\end{equation*}
with $q\coloneqq e^{\top}\Sigma(y)^{-1}(\bar\Sigma-\Sigma(y))\Sigma(y)^{-1}e$. The constant $\frac14$ in Hardy's inequality $\int_0^T\dot\zeta^2ds\ge\frac14\int_0^T\zeta^2(T-s)^{-2}ds$ is optimal, by scaling also for functions with support in $(T-\delta,T)$. If $(r-1)q>\frac14\bar\nu$, we can thus choose first $\delta$ and then $\zeta$ such that the last expression is positive, and hence $\E^x[e^A]=\infty$.
\end{proof}

For $d=1$ and $\Sigma=\theta\,\Sigma(y)$ on a half-line, where $\theta>1$, the condition reads $(r-1)(\theta-1)\theta>\frac14$. Thus $\Psi$ has infinite variance if the noise coefficient is ten percent larger away from the endpoint. If the coefficients are $2\pi$-periodic, then $\bar\Sigma$ is the mean of $\Sigma$ over the torus for every direction $e$ with rationally independent coordinates, and if $\Sigma$ is not constant, some moments of $\Psi$ are infinite for $y$ in an open set. For $10^5$ uniformly distributed endpoints $y$ on the torus and directions $e$ of this kind, we find numerically that $\Psi$ has infinite variance for at least $68$ percent of the endpoints in (E1) of \Cref{sec:numerics}, and for more than $99$ percent in (E2).

\subsection{Estimators}\label{sec:estimators}

Let $k=d$, and let $h$ and $O$ be as in \Cref{thm:main}. For $x\in O$ let $\tilde w(x)\coloneqq\sum_{y\in\M_x}\tilde p^{\,y}(0,x)/|\det\partial_yh(x,y)|$, which we assume to be finite, and let $q^\circ$ be a probability density on $O$ that is positive where $\tilde w$ is. The proposal $\Prob^\circ$, with expectation $\E^\circ$, first draws $X_0\sim q^\circ(x)\,dx$. If $\tilde w(X_0)>0$, it then draws the endpoint $Y\in\M_{X_0}$ with probability $\tilde p^{\,Y}(0,X_0)/(|\det\partial_yh(X_0,Y)|\,\tilde w(X_0))$ and runs the guided flow $\bar\varphi$ from $X_0$ to $Y$, with the weight $\Psi$. Otherwise we set $\Psi\coloneqq0$. No transition density and no roots of $H$ are needed.

\begin{corollary}[estimators]\label{cor:estimator}
Assume \eqref{eq:V} and \eqref{eq:eik}. For all measurable $G\colon\mathfrak F\times\R^d\to[0,\infty)$,
\begin{align}
\int_O\sum_{y\in\M_x}\frac{p_T(x,y)}{|\det\partial_yh(x,y)|}\,\E^{x\to y}_{\mathfrak F}\left[G(\cdot,x)\right]dx&=\E^\circ\left[\frac{\tilde w(X_0)}{q^\circ(X_0)}\,\Psi\,G(\bar\varphi,X_0)\right],\label{eq:lr}\\
\E\Big[\sum_{z\in\Rr\cap O}G(\varphi,z)\Big]&=\E^\circ\left[\frac{\tilde w(X_0)}{q^\circ(X_0)}\,\Psi\,\lambda(\bar\varphi,X_0)\,G(\bar\varphi,X_0)\right].\label{eq:estimator}
\end{align}
Suppose that $G$ is bounded, that $q^\circ$ is bounded below by a positive constant on the bounded set $O$, that $\partial_xh$ and $\partial_yh$ are bounded on $\M\cap(O\times\R^d)$, and that, for every $c>0$, the sum of $e^{-c|x-y|^2}/|\det\partial_yh(x,y)|$ over $y\in\M_x$ is bounded for $x\in O$. Then the random variables on the right have finite moments of all orders, and under \eqref{eq:eikstrict} the first one is bounded.
\end{corollary}

\begin{proof}
The first identity is \eqref{eq:flowlr}, integrated over $x$, and the second one follows from the first one and \eqref{eq:rice}. Under the additional assumptions $\tilde w$ is bounded. Hence, for $r\ge1$, the $r$-th moment of the first random variable is at most a constant times the integral over $x\in O$ of the sum of $\tilde p^{\,y}(0,x)\,\E^\circ_{x,y}[\Psi^r]/|\det\partial_yh(x,y)|$ over $y\in\M_x$, which is finite by \Cref{thm:guided}(ii). For the second random variable $\Psi$ is replaced by $\lambda\Psi$ in this expression. We apply \eqref{eq:flowlr} twice, together with the Cauchy-Schwarz inequality for $\E^{x\to y}_{\mathfrak F}$, and obtain
\begin{equation*}
\tilde p^{\,y}(0,x)\,\E^\circ_{x,y}\left[\lambda(\bar\varphi,x)^r\,\Psi^r\right]\le\left(p_T(x,y)\,\E^{x\to y}_{\mathfrak F}\left[\lambda(\cdot,x)^{2r}\right]\right)^{1/2}\left(\tilde p^{\,y}(0,x)\,\E^\circ_{x,y}\left[\Psi^{2r-1}\right]\right)^{1/2}.
\end{equation*}
For $x\in O$ and $y\in\M_x$, the first factor is bounded by the proof of \Cref{lem:jacbridge}(iii), whose constants are uniform in $x$ and $y$ under uniform ellipticity, and the second one is at most $Ce^{-c|x-y|^2}$ by \Cref{thm:guided}(ii).
\end{proof}

The additional assumptions hold for $O=\{m>0\}$ under \Cref{ass:h}. For periodic solutions on the torus we take $O=(0,2\pi)^d$ and $h^i(x,y)=2\sin(\frac12(y_i-x_i))$ for $i=1,\dots,d$. Then $\M_x=x+2\pi\mathbb Z^d$ and $|\det\partial_yh|=1$ on $\M$, so that they hold with countably many endpoints. For $G=m\,\Phi$ the left-hand side of \eqref{eq:lr} is $\Zn\,\E_{\hat Q}[\Phi]$. Averages over independent samples of $\Prob^\circ$ are therefore unbiased estimators with finite variance of $\Zn$, of the expected number of solution paths and of other expected sums over them, up to the time discretization error, which we do not analyze here. With left-point weights and the Euler scheme, their variance is finite on every time grid, since the weights are bounded and the discretized Jacobian has moments of all orders. Note that all solutions $y$ of $h(x,y)=0$ are needed for every sampled value of $x$. They are explicit in our examples, whereas in general they have to be computed by a search for roots in dimension $d$, in which the flow does not appear. A defect plays no role in \eqref{eq:estimator}, because $\lambda$ vanishes on the paths that correspond to no solution path.

For additive noise one can also allow drifts of linear growth and degenerate noise. The proposals can then be the bridges of a linear SDE, as in \cite[Theorem~2]{DelyonHu2006} for a fixed endpoint, and their weights contain no singular integral. Guided proposals for degenerate noise are studied in \cite{BierkensVdMeulenSchauer2020}. We add a bound on the moments of the weights, and we also condition on a linear function $LX_T$ of the endpoint, as is needed for Dirichlet data.

\begin{proposition}[additive noise]\label{prop:additive}
Let $a(x)=Bx+\sigma g(x)$, where $\sigma$ is constant, $B\in\R^{d\times d}$ and $g\in C^\infty_b(\R^d;\R^n)$, and assume that the matrix $(\sigma,B\sigma,\dots,B^{d-1}\sigma)$ has rank $d$. Then \Cref{ass:dens} holds. Let $L\in\R^{l\times d}$ with $1\le l\le d$ and $LL^{\top}=I_l$, and let $\tilde X$ be the solution of the linear SDE $d\tilde X_t=B\tilde X_t\,dt+\sigma\,dW_t$. For $x\in\R^d$ and $y\in\R^l$ we denote by $\tilde p^{\,y}(t,z)$ the density at $y$ of $L\tilde X_T$ given $\tilde X_t=z$, and by $\tilde\E^{x,y}$ the expectation for $\tilde X_0=x$ given $L\tilde X_T=y$. Then, for all measurable $\Phi\colon\Cc\to[0,\infty)$,
\begin{equation}\label{eq:psiadd}
\begin{gathered}
\int_{\{y'\in\R^d:\,Ly'=y\}}p_T(x,y')\,\E^{x\to y'}[\Phi]\,\mathcal H^{d-l}(dy')=\tilde p^{\,y}(0,x)\,\tilde\E^{x,y}\left[\Phi(\tilde X)\,\mathcal D\right],\\
\mathcal D\coloneqq\exp\left(\int_0^Tg(\tilde X_t)^{\top}dW_t-\frac12\int_0^T|g(\tilde X_t)|^2dt\right),
\end{gathered}
\end{equation}
and for every $r\ge1$ there exists $C_r>0$ such that $\tilde\E^{x,y}[\mathcal D^r]\le C_r\exp(C_r|y-Le^{TB}x|)$ for all $x$ and $y$. The same holds with $\tilde X$ replaced by the guided process $dX_t=[a(X_t)+\Sigma\,v^y(t,X_t)]\,dt+\sigma\,dW_t$ with $X_0=x$, where $v^y\coloneqq\nabla_z\log\tilde p^{\,y}$, and with $\mathcal D$ replaced by $\Psi\coloneqq\exp(\int_0^Tg(X_t)^{\top}\sigma^{\top}v^y(t,X_t)\,dt)$.
\end{proposition}

\begin{proof}
For $\tau>0$ the matrix $K_\tau\coloneqq\int_0^\tau e^{sB}\Sigma\,e^{sB^{\top}}ds$ is invertible by the rank condition. Let $\tilde\Prob^{x,y}$ be the law of $(\tilde X,W)$ for $\tilde X_0=x$ given $L\tilde X_T=y$, and let $N_t\coloneqq\sigma^{\top}v^y(t,\tilde X_t)$. Under $\tilde\Prob^{x,y}$ we have $W=\widetilde W+\int_0^\cdot N_s\,ds$ with a Brownian motion $\widetilde W$. With $\tau=T-t$ we have $v^y(t,z)=e^{\tau B^{\top}}L^{\top}(LK_\tau L^{\top})^{-1}(y-Le^{\tau B}z)$. The martingale $Le^{\tau B}\tilde X_t$ is Gaussian with covariance $L(K_T-K_\tau)L^{\top}$, and given its final value $y$ the vector $y-Le^{\tau B}\tilde X_t$ has the mean $LK_\tau L^{\top}(LK_TL^{\top})^{-1}(y-Le^{TB}x)$ and a covariance that is at most $LK_\tau L^{\top}$. Hence $N_t$ is Gaussian under $\tilde\Prob^{x,y}$, the norm of its mean is at most $C|y-Le^{TB}x|$, and the trace of its covariance is at most $\tr((LK_\tau L^{\top})^{-1}Le^{\tau B}\Sigma e^{\tau B^{\top}}L^{\top})=\frac{d}{d\tau}\log\det(LK_\tau L^{\top})\le C/\tau$, since $\det(LK_\tau L^{\top})$ is analytic in $\tau$ and positive for $\tau>0$. As in the proof of \Cref{thm:guided}(ii), we conclude from Jensen's inequality that, for every $r\ge1$, the expectation of $\exp(r\int_0^T|N_t|\,dt)$ under $\tilde\Prob^{x,y}$ is at most $C_r\exp(C_r|y-Le^{TB}x|)$. We have $\mathcal D=\mathcal D_0\Psi_0$ with
\begin{equation*}
\mathcal D_0\coloneqq\exp\left(\int_0^Tg(\tilde X_t)^{\top}d\widetilde W_t-\frac12\int_0^T|g(\tilde X_t)|^2dt\right),\qquad\Psi_0\coloneqq\exp\left(\int_0^Tg(\tilde X_t)^{\top}N_t\,dt\right).
\end{equation*}
Since $g$ is bounded, all moments of $\mathcal D_0$ and $\Psi_0$, and by the Cauchy-Schwarz inequality also those of $\mathcal D$ and $\mathcal D_0\Psi_0^r$, have bounds of this form.

By Girsanov's theorem we have $\E^x[\Phi]=\E[\Phi(\tilde X)\,\mathcal D]$ for $\tilde X_0=x$. Disintegrating both sides with respect to the value of $LX_T$, we obtain \eqref{eq:psiadd} for a.e.\ $y$. By the rank condition, the brackets of the columns of $\sigma$ with $a$ span $\R^d$, so that $p_T$ is smooth by \Cref{prop:wider}(ii). Under $\tilde\Prob^{x,y}$ the process $(\tilde X,W)$ is Gaussian and depends on $y$ only through its mean, which is affine in $y$. With the bounds on the moments, this shows that $\tilde\E^{x,y}[\Phi(\tilde X)\,\mathcal D]$ is continuous in $y$ for bounded continuous $\Phi$. For $L=I_d$ and $\Phi\equiv1$ both sides of \eqref{eq:psiadd} are thus continuous in $y$. Hence $p_T$ is positive. Since $T$ is arbitrary, \Cref{ass:dens} holds. By \Cref{lem:jacbridge} we then obtain \eqref{eq:psiadd} for $L=I_d$ and all $y$ in the same way, first for bounded continuous $\Phi$. For general $L$ and all $y$ it follows by integration over the set $\{Ly'=y\}$, because $\mathcal D$ does not depend on the choice of $L$. Finally, by Girsanov's theorem $\mathcal D_0$ is the density of the law of the guided process with respect to that of $\tilde X$ under $\tilde\Prob^{x,y}$. This proves the claims about this process.
\end{proof}

Let $\tilde\varphi$ be the flow of \eqref{eq:sde} with $\sigma W_t$ replaced by $\tilde X_t-x-\int_0^ta(\tilde X_s)\,ds$, so that $\tilde\varphi_\cdot(x)=\tilde X$. It is a functional of the path $\tilde X$, and therefore \eqref{eq:psiadd} extends to functionals of the flow. For $L=I_d$ we can thus draw the endpoint with the densities $\tilde p^{\,y}$ of \Cref{prop:additive} and use the bridge of the linear SDE as the proposal, which is a Gaussian process and can be sampled exactly on a time grid. Then \eqref{eq:lr} and \eqref{eq:estimator} hold with $\tilde\varphi$ and $\mathcal D$ instead of $\bar\varphi$ and $\Psi$. For the Dirichlet data $X_0\in E=\{x_0\}\times\R^{d/2}$ and $LX_T=x_1$ of \Cref{sec:separated}, where $L$ selects the first $d/2$ coordinates, we obtain from \eqref{eq:coarea} in the same way
\begin{equation}\label{eq:dirichletest}
\E\Big[\sum_{z\in\Rr}G(\varphi,z)\Big]=\int_E\tilde p^{\,x_1}(0,x)\,\tilde\E^{x,x_1}\left[\mathcal D\,\lambda(\tilde\varphi,x)\,G(\tilde\varphi,x)\right]\mathcal H^{d/2}(dx) .
\end{equation}
The variance of these estimators is finite also for unbounded initial values if the density $q^\circ$ has suitable tails. Indeed, the Jacobian of the flow is bounded here. If $G$, $\partial_xh$ and $\partial_yh$ are bounded, it therefore suffices by the bound on the moments of $\mathcal D$ that $\tilde w^2/q^\circ$ decays like a Gaussian function, up to a factor that grows at most exponentially.

\subsection{Comparison with other proposals}\label{sec:standard}

Let \eqref{eq:sde} be uniformly elliptic. For multiplicative noise, Delyon and Hu \cite{DelyonHu2006} study proposals in which the path is pulled to its endpoint by the drift $(y-X_t)/(T-t)$, with or without the original drift $b$, and the noise coefficient of \eqref{eq:sde} is kept. On a time grid with steps of length $\delta$, the version without $b$ is the modified diffusion bridge (MDB) of Durham and Gallant \cite{DurhamGallant2002}, if the variance of each step is multiplied by $(T-t-\delta)/(T-t)$. In dimension one and for functions $\Sigma$ that are constant outside a bounded interval, the version with $b$ is the guided bridge of \Cref{thm:guided} with $\Gamma^y=0$ and $V^y(z)=\int_y^z(u-y)\,\Sigma(u)^{-1}du$, where the constants in \eqref{eq:V} may depend on $y$. If $\Sigma$ does not decrease with the distance from $y$, then \eqref{eq:eik} holds, and all moments of the likelihood ratio are finite, also in the example after \Cref{prop:infinite}. In general, however, there is a similar obstruction as for Gaussian kernels.

\begin{proposition}[proposals with the noise coefficient of the equation]\label{prop:standard}
Let $x,y\in\R^d$ and $\theta\in\{0,1\}$, and let $\Prob^{\mathrm s}$, with expectation $\E^{\mathrm s}$, be the law on $\Cc$ of the solution of $dX_t=[\theta\,b(X_t)+(y-X_t)/(T-t)]\,dt+\sigma(X_t)\,dW_t$, $t<T$, with $X_0=x$ and $X_T=y$. Let $r>1$, and let $\mathcal W\ge0$ be a measurable function on $\Cc$ with $\E^{\mathrm s}[F\,\mathcal W]=\E^{x\to y}[F]$ for all measurable $F\ge0$. If $(r-1)\,(z-y)^{\top}\Sigma(z)^{-1}(z-y)>r\,d_\Sigma(z,y)^2$ for some $z\in\R^d$, then $\E^{\mathrm s}[\mathcal W^r]=\infty$.
\end{proposition}

\begin{proof}
Let $q\coloneqq(z-y)^{\top}\Sigma(z)^{-1}(z-y)$ and $\ell\coloneqq\Sigma(z)^{-1}(y-z)$. For $\delta\in(0,1)$, $t_0\in(0,T)$ and small $s>0$, we consider the event $A\coloneqq\{|X_t-z|\le\delta\text{ for all }t\in[t_0,T-s]\}$, and we denote by $C$ constants that do not depend on $\delta$ and $s$. By \eqref{eq:bridgedens} we have $\Prob^{x\to y}(A)=\E^x[\mathbf 1_A\,p_s(X_{T-s},y)]/p_T(x,y)$. The probability $\Prob^x(A)$ is bounded below by a positive number that does not depend on $s$, and it follows from Varadhan's estimate for the transition density \cite{Varadhan1967} that $\liminf_{s\downarrow0}s\log\Prob^{x\to y}(A)\ge-\frac12(d_\Sigma(z,y)+C\delta)^2$. Under $\Prob^{\mathrm s}$ let $N_t\coloneqq\int_{t_0}^t(T-u)^{-1}\ell^{\top}\sigma(X_u)\,dW_u$. We insert the equation for $X$ and integrate by parts, and find that on $A$
\begin{equation*}
\Big|N_{T-s}+\frac qs\Big|\le C\,\frac\delta s+C\,|\log s|,\qquad\langle N\rangle_{T-s}\le\frac{q+C\delta}s,
\end{equation*}
for small $s$, since $\ell^{\top}(y-X_u)=q+O(\delta)$ and $\ell^{\top}\Sigma(X_u)\ell=q+O(\delta)$ on this event. By the exponential inequality for martingales, $\limsup_{s\downarrow0}s\log\Prob^{\mathrm s}(A)\le-(q-C\delta)^2/(2(q+C\delta))$ for small $\delta$. If $\E^{\mathrm s}[\mathcal W^r]<\infty$, then H\"older's inequality yields $\Prob^{x\to y}(A)\le\E^{\mathrm s}[\mathcal W^r]^{1/r}\,\Prob^{\mathrm s}(A)^{1-1/r}$. We take logarithms, multiply by $s$ and let $s\downarrow0$ and $\delta\downarrow0$. Hence $d_\Sigma(z,y)^2\ge(1-\frac1r)\,q$.
\end{proof}

For $d=1$ and $\sigma(x)=1+\kappa\sin x$ with $0<\kappa<1$, the quotient of $(z-y)^2/\Sigma(z)$ and $d_\Sigma(z,y)^2$ converges to $(1+\kappa)/(1-\kappa)$ if $z\to\infty$ along the points with $\sin z=-1$. The weights therefore have infinite variance for all $x$ and $y$ if $\kappa>\frac13$. The same holds in the examples (E1) and (E2) of \Cref{sec:numerics} with $\kappa=\frac12$, because $\sigma(z)$ acts on the direction of the line $\{z_2=\pi-z_1\}$, respectively $\{z_1=z_2=z_3\}$, as the number $1-\kappa\sin z_1$, respectively $1+\kappa\sin z_1$. The proof shows that this is caused by paths that stay near a point $z$ until shortly before the time $T$. They are rare, and a simulation does not always reveal them. In these examples the variance is also infinite for the MDB on every uniform grid with at least four steps. For $d=1$ this is true if $\Sigma$ is periodic and its minimum $\Sigma_-$ and its maximum $\Sigma_+$ satisfy $\Sigma_+/\Sigma_->\frac12(3+\sqrt{13})\approx3.3$. To see this, one considers paths whose last three grid points before $T$ are near a fixed point, near $y+R$ and near $y+R\,\Sigma_+/(2\Sigma_-)$, with $\Sigma$ close to $\Sigma_+$, $\Sigma_-$ and $\Sigma_+$ at these points, and lets $R\to\infty$. For constant noise and smooth bounded drifts, on the other hand, Stramer and Yan \cite{StramerYan2007} show that the variance is bounded uniformly in the number of steps, and they conjecture that their analysis extends to other equations under regularity conditions. By our examples, smoothness and uniform ellipticity are not sufficient.

One can combine a good variance in typical cases with the bound in \Cref{thm:guided}(iii) by the defensive mixtures of Hesterberg \cite{Hesterberg1995}. Let $\alpha\in(0,1)$, and let $w_1$ and $w_2$ be the likelihood ratios of a target law with respect to two proposals. If we use the first proposal with probability $\alpha$ and the second one otherwise, then the likelihood ratio with respect to this mixture is
\begin{equation}\label{eq:mixture}
\Big(\frac\alpha{w_1}+\frac{1-\alpha}{w_2}\Big)^{-1}\le\min\Big\{\frac{w_1}\alpha,\frac{w_2}{1-\alpha}\Big\}.
\end{equation}
It is bounded if $w_2$ is bounded, also on a time grid with left-point weights. In \Cref{sec:numerics} we apply this to the MDB and to the guided flow with the kernels of \Cref{lem:kernels}.

\subsection{Numerical results}\label{sec:numerics}

We compare the estimators with a direct simulation of the solution paths in the following examples.
\begin{enumerate}[(E1)]
\item $dX^i_t=\sin X^i_t\,dt+dW^i_t+\kappa\sin X^{i+1}_t\circ dW^{i+1}_t$, where $i$ is taken modulo $d$, for $d=2$ and $\kappa=\frac12$, with the periodic condition on the torus and $T=1$.
\item The same equation for $d=3$.
\item The elastic line of \Cref{sec:line} for $R(x)=\cos x$, $f=0$ and $T=8$.
\end{enumerate}
In (E1) and (E2) there is no defect, since we checked by an exact computation of brackets that \eqref{eq:span} holds with $\mathfrak g=\R^{d\times d}$ at some points, and hence almost everywhere, because the coefficients are analytic. We use the kernels of \Cref{lem:kernels}(iii) with $c_1=\frac14$ and $c_2=0.02$. A numerical search over $y$ and $z$ shows that \eqref{eq:eik} holds for $c_1\ge0.196$, and that \eqref{eq:eikstrict} holds for our choice with $c_0=0.05$. We take the mixture \eqref{eq:mixture} with $\alpha=\frac12$ of the MDB and the guided process, both with the Euler scheme on a uniform grid and with the reduced variance of the steps that we described for the MDB. The initial value is uniformly distributed on the torus, and the endpoint is drawn from the lattice points $X_0+2\pi k$ with $k\in\{-1,0,1\}^d$, for the MDB with the probabilities given by the Gaussian densities with covariance matrix $T\,\Sigma(X_0)$. With the left-point weights of \Cref{sec:proposals} the likelihood ratio is bounded on every grid. In (E3) no proposal is needed, because it suffices to simulate $\zeta$ by \Cref{prop:line}. We replace the line by a chain of particles, for which the formulas remain exact.

\begin{table}[ht]
\centering
\caption{Estimates of the constant \eqref{eq:constant} and of the expected number of solution paths by weighted bridges and by direct simulation, with standard errors in the last digits, and computing times in milliseconds for the expected number with a relative root mean square error of one percent, including the bias of the time discretization.}\label{tab:numerics}
\begin{tabular}{@{}lcccccc@{}}
\hline
& \multicolumn{2}{c}{Constant} & \multicolumn{2}{c}{Expected number} & \multicolumn{2}{c}{Time in ms}\\
Example & reference & bridges & bridges & direct & bridges & direct\\
\hline
(E1) torus, $d=2$ & 4.2611 & 4.2612(10) & 1.6798(6) & 1.6794(19) & 246 & 1210\\
(E2) torus, $d=3$ & 8.7537 & 8.7551(27) & 2.2098(10) & 2.2117(50) & 1280 & 18200\\
(E3) elastic line & 0.8862 & exact & 16.621(7) & 16.64(3) & 788 & 16100\\
\hline
\end{tabular}
\end{table}

We estimate the expected number of all solution paths by \eqref{eq:estimator} with $G=1$, and by \eqref{eq:lr} with $G=1$ the constant
\begin{equation}\label{eq:constant}
\int_O\sum_{y\in\M_x}\frac{p_T(x,y)}{|\det\partial_yh(x,y)|}\,dx ,
\end{equation}
which for the periodic condition is the trace of the transition operator. We computed its reference values by a Galerkin method for the Kolmogorov equation, and in (E3) the corresponding constant is $\kappa_T=(2\pi/T)^{1/2}$. The results for the bridges in \Cref{tab:numerics} are based on $10^7$ samples and $1000$ time steps, and in (E3) on $10^8$ samples and $800$ time steps. In the direct simulation we find all roots of the shooting map from its values and derivatives on a grid of initial values, for at least $10^5$ paths of the noise, and in a test for (E1) and (E2) finer grids led to the same number of roots for every path. The two methods agree within the statistical errors. In (E3) we also obtain the expected number of stable equilibria, namely $4.782(6)$ by \Cref{prop:line} and $4.781(7)$ by the direct simulation. The computing times are those on one core of an Intel Xeon Gold 6130 processor with $2.1$ GHz, for the best among several numbers of time steps and of initial values. The bridges are faster by factors between $5$ and $20$, but the direct simulation yields the whole law of the number and not only its mean. For the constant \eqref{eq:constant} it is not an alternative if the weights of the solution paths have infinite variance; see \Cref{sec:guided}. All simulations were done in C++ with fixed seeds, and the programs for all numerical results of this article are available at {\hypersetup{urlcolor=blue}\url{https://github.com/ruzayqat/bvp_sde}}.

For additive noise we tested the bridges of \Cref{prop:additive} in the same way. For the equation of \Cref{ex:nonlinear} with $\delta=1$, $\alpha=2$ and $T=\frac12$, for the same equation on the circle with the periodic condition and $T=1$, and for the periodic solutions of the damped pendulum of \Cref{ex:pendulum} with $s=1$ and $T=2$, they yield the expected numbers $2.6658(7)$, $1.3248(3)$ and $1.7036(9)$. The direct simulation yields $2.6660(2)$, $1.3249(3)$ and $1.7052(7)$, and it is slower by the factors $1.4$, $27$ and $1.8$.

We next compare the mixture with other proposals. For $20$ time steps, the variance of the weights divided by the square of their mean is $0.58$ for the constant and $1.25$ for the expected number in (E1), and $0.96$ and $2.34$ in (E2). Quotients of Euler densities as weights lead to similar variances and to a smaller bias, but we have no proof that their variance is finite. The empirical values for the MDB alone are $0.71$ and $1.28$ in (E1), and $1.12$ and $2.29$ in (E2), although its variance is infinite by \Cref{sec:standard}. The paths that cause this are too rare to be seen here, and the MDB is about three times as fast as the mixture, since each of its steps is cheaper. For Gaussian kernels, on the other hand, the empirical variance does not stabilize, in agreement with \Cref{prop:infinite}. In (E2) with $1000$ time steps, for instance, it is $9.3$, $13.6$ and $156$ times the square of the mean for $10^6$, $10^7$ and $10^8$ samples. The mixture also has an advantage if the noise is nearly degenerate. For $d=2$, $\kappa=0.8$, $T=2$, $c_1=0.9$ and $c_2=0.005$, and for quotients of Euler densities as weights, the variance for the constant is between $8$ and $16$ times the square of the mean in $20$ batches of $10^7$ samples with $50$ to $800$ time steps, whereas for the MDB it is between $24$ and $2438$ times. The left-point weights are not useful in this case, because the logarithm of their bound exceeds $800$ for some endpoints. We did not compare with the forward-reverse method of \cite{BayerSchoenmakers2014} and with the residual bridges of \cite{WhitakerGolightlyBoysSherlock2017} and \cite{MalorySherlock2016}; for the former see the comparison with guided proposals in \cite{VdMeulenSchauer2017}.

Finally, we illustrate \Cref{thm:growth,thm:typical} with the volume-preserving flow \eqref{eq:shear} for $d=2$, $A=2$ and $\sigma_0=1$. Here only the last part of the path, of length $\frac12$, is guided. From $10^8$ samples we obtain for $T=1$, $2$, $4$ and $8$ the expected numbers $3.57$, $4.06$, $9.15$ and $73.2$ of periodic solutions, with statistical errors below one percent, while the values of $\mathcal E(T)$ are $2.19$, $4.09$, $12.3$ and $105$. The rate $\chi$, computed from the Kolmogorov equation for the point $\bar\varphi_t(x)$ and the direction of a tangent vector, is $0.536$, and for the Lyapunov exponent we obtain $\chi_+=\chi_1=0.270(1)$. The mean of $\log\mathcal E_\omega(t)$, computed from $400$ paths of the noise and $1024^2$ initial points, grows between $t=8$ and $t=16$ at the rate $0.531(1)$, which is our estimate of $\chi_{\mathrm{typ}}$. In this example the typical rate is therefore close to $\chi$ and about twice as large as $\chi_+$. A direct simulation of all periodic solutions for $T=4$ and $6400$ paths of the noise yields the mean number $9.15(3)$, and in at least $90$ percent of the cases there are between $6$ and $14$ of them. The variance of the weights increases quickly with $T$, so that long periods require other proposals.

\section*{Statement on AI use}
Large language models (Claude, Anthropic) were used under author direction for manuscript editing, for assistance with the replication code, and for literature, reference, and internal-consistency checking. All scientific ideas, derivations, and conclusions are the authors' own; the authors verified all results, proofs, and references and take full responsibility for the content of this article.

\small
\bibliographystyle{abbrv}
\bibliography{references}

\end{document}